\documentclass[12pt]{amsart}
\usepackage{lmodern}
\usepackage[T1]{fontenc}
\usepackage{amssymb,amsmath,amsthm,mathtools}
\usepackage{enumitem}
\usepackage[margin=3cm]{geometry}
\usepackage{graphicx}
\usepackage{booktabs}
\usepackage{tabularx}
\usepackage{array}
\usepackage{float}
\usepackage[section]{placeins}
\usepackage{bm}
\usepackage{xcolor}
\usepackage[colorlinks = true, linkcolor = blue, citecolor=red]{hyperref}

\theoremstyle{plain}
\newtheorem{theorem}{Theorem}[section]
\newtheorem{lemma}[theorem]{Lemma}
\newtheorem{corollary}[theorem]{Corollary}
\newtheorem{proposition}[theorem]{Proposition}

\theoremstyle{definition}
\newtheorem{definition}[theorem]{Definition}
\newtheorem{remark}[theorem]{Remark}

\numberwithin{equation}{section}
\newcommand{\im}[1]{\mathbf{ i_{#1}}}
\newcommand{\ims}[1]{\mathbf{ i_{#1}^2}}
\newcommand{\jm}[1]{\mathbf{ j_{#1}}}
\newcommand{\be}[1]{\mathbf{e_{#1}}}
\newcommand{\bec}[1]{\mathbf{\overline{e}_{#1}}}
\newcommand{\bep}[1]{\bm{\varepsilon_{#1}}}
\newcommand{\um}[1]{\mathbf{u_{#1}}}
\newcommand{\ums}[1]{\mathbf{u_{#1}^2}}

\newcommand{\vm}[1]{\mathbf{v_{#1}}}
\newcommand{\vms}[1]{\mathbf{v_{#1}^2}}
\newcommand{\ib}[1]{\mathbf{i}^{#1}}

\newcommand{\mC}{\mathbb{C}}

\newcommand{\mZ}{\mathbb{Z}}
\newcommand{\mR}{\mathbb{R}}
\newcommand{\mT}{\mathbb{T}}
\newcommand{\mM}{\mathbb{M}}
\newcommand{\mI}{\mathbb{I}}
\newcommand{\mS}{\mathbb{S}}
\newcommand{\Ftwo}{\mathbb{F}_2}

\newcommand{\cM}{\mathcal{M}}
\newcommand{\cK}{\mathcal{K}}
\newcommand{\cT}{\mathcal{T}}
\newcommand{\cB}{\mathcal{B}}
\newcommand{\cC}{\mathcal{C}}
\newcommand{\cE}{\mathcal{E}}
\newcommand{\cR}{\mathcal{R}}
\newcommand{\iter}{\mathrm{It}}

\DeclareMathOperator{\spn}{span}
\newcommand{\conj}[1]{\overline{#1}}

\begin{document}

\title[Principal 3D slices of multicomplex Mandelbar sets]{Characterization of the Principal 3D Slices Related to the Multicomplex Mandelbar Sets}

\author{Pierre-Olivier Paris\'e}
\address{Département de mathématiques et d'informatique, Université du Québec à Trois-Rivières, Trois-Rivières, QC, G8Z 4M3, Canada}
\email{pierre-olivier.parise@uqtr.ca}
\thanks{The author is supported by an NSERC discovery grant with {\#}RGPIN-2026-04740 and {\#}DGECR-2026-00390.}

\begin{abstract}
For every order $n\geq 2$ and each of the $2^n$ conjugations $\ddagger_q$ of the multicomplex algebra $\mM\mC(n)$, obtained by composing the multicomplex conjugates $\dagger_1,\dots,\dagger_n$, we study the Mandelbar set of the parameters $c$ for which the orbit of $0$ under $\zeta\mapsto(\zeta^{\ddagger_q})^2+c$ is bounded. We give a complete characterization of the dynamical equivalence classes of the principal 3D slices of these sets. For a fixed conjugation, the number of classes only depends on whether the conjugation is the identity, the conjugation reversing all the generators, or another one: the first two give $3$, $8$ and $9$ classes for $n=2$, $n=3$ and $n\geq4$, while every other conjugation gives $4$, $23$, $34$ and $35$ classes for $n=2$, $n=3$, $n=4$ and $n\geq5$. When all the conjugations are taken together, the principal 3D slices form exactly $10$, $31$ and $35$ classes for $n=2$, $n=3$ and $n\geq4$. In particular, the $28$ tricomplex representatives obtained by Demir, Ersoy and \"Ozt\"urk are pairwise dynamically inequivalent, and four classes appear only from $n=4$ on. We also visualize the $35$ classes.
\end{abstract}



\maketitle

\section{Introduction}\label{sec:intro}

The Mandelbrot set is the set of parameters $c\in\mC$ for which the orbit of $0$ under $z\mapsto z^2+c$ stays bounded \cite{Milnor2006}. Its antiholomorphic counterpart is the Mandelbar set, or tricorn. It is defined in the same way with $z\mapsto\conj{z}^2+c$ \cite{Crowe1989}. The defining maps differ only by precomposition with complex conjugation, yet the two parameter sets have very different geometries. The tricorn is connected \cite{Nakane1993} but not path connected \cite{HubbardSchleicher2014}, and the boundary of each of its hyperbolic components of odd period consists of parabolic arcs and their cusp endpoints \cite{NakaneSchleicher2003,MNS2017}.

Multicomplex numbers give a natural way to iterate quadratic polynomials in higher dimensions \cite{Segre1892,Price1991}. Rochon introduced the bicomplex Mandelbrot set and its 3D slice, the Tetrabrot \cite{Rochon2000}, and proved a bicomplex Fatou--Julia theorem \cite{Rochon2003}. Garant-Pelletier and Rochon extended this to all multicomplex spaces \cite{GarantPelletierRochon2009}. The tricomplex case was studied in \cite{PariseRochon2015,PRR2017,PariseRochon2017}, and distance estimation formulas for ray tracing were obtained in \cite{MartineauRochon2005,BPR2019}. A three-dimensional subspace spanned by three canonical units is called a principal 3D subspace. Garant-Pelletier and Rochon \cite{GarantPelletierRochon2009} introduced an equivalence relation between the corresponding principal 3D slices of the tricomplex Mandelbrot set, to identify the slices with the same dynamics. Brouillette and Rochon \cite{BrouilletteRochon2019} refined the definition of this dynamical equivalence and extended it to the multicomplex Multibrot sets, defined with $\zeta\mapsto\zeta^p+c$ for $p\geq2$. For $p=2$, they showed that the principal 3D slices of every multicomplex Mandelbrot set reduce to eight tricomplex representatives, up to an affine map in one exceptional case. One of them, the Airbrot, is a regular octahedron, as shown in \cite{GarantPelletierRochon2009}, where it is called the Perplexbrot. Valli\`eres and Rochon \cite{VallieresRochon2022} proved that another one, the Firebrot, is a regular tetrahedron. Charles and the author \cite{CharlesParise2026} classified the principal 3D slices of the multicomplex filled-in Julia sets.

The algebra $\mM\mC(n)$ of multicomplex numbers has many involutions \cite{DPV2022}. The simplest ones are the $2^n$ \emph{conjugations} obtained by composing the multicomplex conjugates $\dagger_1,\dots,\dagger_n$, where $\dagger_k$ changes the sign of the $k$-th generator $\im{k}$ \cite{RochonTremblay2004,CourchesneTremblay2025}. Following Courchesne and Tremblay \cite{CourchesneTremblay2025b}, we index these compositions by binary numbers and write them $\ddagger_q$, $0\leq q<2^n$: the $k$-th binary digit of $q$ tells whether $\dagger_k$ is applied. Replacing $\zeta^2$ by $(\zeta^{\ddagger_q})^2$ gives multicomplex analogues of the tricorn. Demir, Ersoy and \"Ozt\"urk studied the three bicomplex conjugations \cite{DEO2026a} and the seven tricomplex conjugations \cite{DEO2026b} different from the identity. Rochon and the author also studied the bicomplex Mandelbar sets in \cite{Parise2026}, where a distance estimate is obtained and used to render their 3D slices by ray marching. In the tricomplex case they found that the conjugation reversing all three generators gives four independent tricorn iterations, while the other six give two coupled systems each. They also showed that the $56\cdot 7=392$ pairs formed by a principal 3D subspace and a conjugation determine at most $28$ isometry classes of slices. They did not assert that their $28$ representatives are mutually inequivalent, and they proposed the case $n\geq 4$ as a natural continuation \cite[Section~6]{DEO2026b}.

The main goal of this paper is to characterize the principal 3D slices of the multicomplex Mandelbar sets for \emph{every} order $n$ and \emph{every} conjugation $\ddagger_q$, in the quadratic case. For $0\leq q<2^n$, we denote by $\cM_n^{\ddagger_q}$ the set of parameters $c\in\mM\mC(n)$ for which the orbit of $0$ under $\zeta\mapsto(\zeta^{\ddagger_q})^2+c$ is bounded. We call it the multicomplex Mandelbar set associated with $\ddagger_q$. The identity $\ddagger_0$ is included, so the multicomplex Mandelbrot set $\cM_n^{\ddagger_0}$ is a special case. A principal 3D slice of $\cM_n^{\ddagger_q}$ is its intersection with a principal 3D subspace. We extend the dynamical equivalence of \cite{BrouilletteRochon2019,CharlesParise2026} to these slices and determine all the equivalence classes. We first fix the conjugation $\ddagger_q$ and compare the principal 3D slices of the single set $\cM_n^{\ddagger_q}$. Our first main result reads as follows.

\begin{theorem}\label{thm:fixed}
Let $n\geq2$ and $0\leq q<2^n$. Up to dynamical equivalence, the following hold.
\begin{enumerate}[label=(\arabic*),leftmargin=*]
\item If $q=0$ or $q=2^n-1$, the principal 3D slices of $\cM_n^{\ddagger_q}$ form exactly $3$ classes when $n=2$, $8$ classes when $n=3$, and $9$ classes when $n\geq4$.
\item If $0<q<2^n-1$, the principal 3D slices of $\cM_n^{\ddagger_q}$ form exactly $4$ classes when $n=2$, $23$ classes when $n=3$, $34$ classes when $n=4$, and $35$ classes when $n\geq5$.
\end{enumerate}
\end{theorem}

Thus the number of classes only depends on whether the conjugation is $\ddagger_0$, $\Lambda_n=\ddagger_{2^n-1}$ or another one. For the identity $\ddagger_0$, part (1) is a dynamical form of the result of Brouillette and Rochon recalled above. Two slices of $\cM_n^{\ddagger_0}$ are equivalent exactly when their subspaces belong to the same family, that is, when the two subspaces agree on whether $1$ is one of their units, whether the product of their units is $\pm1$, and how many of them are imaginary (Definition~\ref{def:family}). For $n\geq4$, the eight tricomplex families of \cite{BrouilletteRochon2019} are completed by a ninth family, which consists of the subspaces spanned by three hyperbolic units whose product is not $\pm1$. Its Mandelbrot slice ($q=0$) is the regular octahedron of \cite[Lemma~5]{BrouilletteRochon2019}. It is similar to the Airbrot \cite[Theorem~5]{BrouilletteRochon2019}, but it is not dynamically equivalent to it. The conjugation $\Lambda_n$ behaves like $\ddagger_0$, because it changes the sign of every imaginary unit and fixes every hyperbolic unit. All the conjugations of part (2) give the same classes, because they are exchanged by automorphisms of $\mM\mC(n)$ that permute the units up to sign.

We then compare all the conjugations at once, as Demir, Ersoy and \"Ozt\"urk did in the tricomplex case. Slices of different Mandelbar sets, even of different orders, may be dynamically equivalent, so the classes given by the various conjugations overlap. Our second main result counts the classes when all the conjugations of a given order are taken together.

\begin{theorem}\label{thm:all}
Up to dynamical equivalence, the following hold when all the conjugations of a given order are considered together.
\begin{enumerate}[label=(\arabic*),leftmargin=*]
\item The principal 3D slices of the four bicomplex Mandelbar sets $\cM_2^{\ddagger_q}$, $0\leq q\leq3$, form exactly $10$ classes.
\item The principal 3D slices of the eight tricomplex Mandelbar sets $\cM_3^{\ddagger_q}$, $0\leq q\leq7$, form exactly $31$ classes. Those of the seven sets with $q\neq0$ form exactly $28$ classes.
\item Let $n\geq4$. The principal 3D slices of the $2^n$ Mandelbar sets $\cM_n^{\ddagger_q}$, $0\leq q<2^n$, form exactly $35$ classes. Each of these slices is equivalent to a principal 3D slice of a tricomplex Mandelbar set, except for the slices of four classes, which are equivalent to principal 3D slices of quadricomplex Mandelbar sets.
\end{enumerate}
\end{theorem}

Part (3) is the Mandelbar counterpart of the result of Brouillette and Rochon: the principal 3D slices of every multicomplex Mandelbar set can be obtained from the tricomplex ones, except for the four classes of the ninth family, which needs three hyperbolic units whose product is not $\pm1$, and hence $n\geq4$. For $n=2$, Theorems~\ref{thm:fixed} and~\ref{thm:all} complement the study of the bicomplex Mandelbar sets in \cite{DEO2026a,Parise2026} with a classification of their principal 3D slices. Part (2) settles the dynamical version of the question raised by the classification of \cite{DEO2026b}: the $28$ representative slices of Demir, Ersoy and \"Ozt\"urk lie in $28$ distinct dynamical equivalence classes, and their grouping of the $392$ pairs is exactly the partition into these classes (Corollary~\ref{cor:DEO}). This does not decide whether these $28$ slices are pairwise non-isometric as subsets of $\mR^3$. Dynamically inequivalent slices can be similar, as the regular octahedra of Remark~\ref{rem:isometry} show, and our results do not decide whether they can be isometric.

The proofs of Theorems~\ref{thm:fixed} and~\ref{thm:all} rest on three results. First, instead of a fixed idempotent basis, we work with the $2^n$ characters $\varphi_r$ of $\mM\mC(n)$, that is, the real-algebra homomorphisms $\mM\mC(n)\to\mC$. In the binary notation, the conjugation $\ddagger_q$ simply permutes them by $r\mapsto r\oplus q$, where $\oplus$ is the bitwise exclusive or, and the Mandelbar iteration takes the same simple form for every $q$ (Theorem~\ref{thm:components}). Hence each Mandelbar set is, up to a linear similarity, a product of Mandelbrot sets when $q=0$, of tricorns when $q=2^n-1$, and of $2^{n-2}$ copies of the connectedness locus $\cB$ of the biquadratic family $(z^2+b)^2+a$ otherwise (Corollary~\ref{cor:products}). These results extend the idempotent decompositions of \cite{GarantPelletierRochon2009,BrouilletteRochon2019} to all the conjugations, and they recover those of \cite{DEO2026b} for $n=3$. Second, every dynamical equivalence is an algebra isomorphism that intertwines the conjugations, multiplied by a cube root of unity $\xi$ compatible with the target conjugation $\ddagger_{q'}$, that is, $\xi^3=1$ and $\xi^{\ddagger_{q'}}=\xi^2$ (Theorem~\ref{thm:structure}). This explains, for instance, the three-fold symmetry of the tricorn (Remark~\ref{rem:structure}(2)). Between principal 3D slices, only $\xi=1$ can occur, and every equivalence acts on the coordinates by a signed permutation (Theorem~\ref{thm:rigidity}). Third, two principal 3D slices, possibly of different orders, are equivalent if and only if their subspaces belong to the same family and, among the three units of each slice, the two conjugations change the sign of the same number of imaginary units and of the same number of hyperbolic units (Theorem~\ref{thm:criterion}). The second and third results, which extend \cite[Lemma~4]{BrouilletteRochon2019} and the classification of \cite{BrouilletteRochon2019} to all the conjugations, and the counts of Theorems~\ref{thm:fixed} and~\ref{thm:all} are the main new contributions of this paper.

Theorem~\ref{thm:all} follows from Theorem~\ref{thm:criterion} by counting, family by family, the possible numbers of units whose sign is changed. For Theorem~\ref{thm:fixed}, a conjugation other than $\ddagger_0$ and $\Lambda_n$ misses a class only when its slices have Mandelbrot or tricorn dynamics, in the sense of Definition~\ref{def:types}, and their three units generate either all of $\mM\mC(n)$ or the whole subalgebra spanned by $1$ and the hyperbolic units. In both cases, $\ddagger_0$ and $\Lambda_n$ are the only conjugations that act on the generated algebra as the identity or as $\Lambda_n$. Since three units generate an algebra of dimension at most $8$, this only happens when $n\leq4$.

All $35$ classes are illustrated in Section~\ref{sec:figures}, with the ray-marching algorithm of \cite{Parise2026}.

Section~\ref{sec:prelim} recalls the multicomplex numbers, their conjugations in the binary notation of Courchesne and Tremblay, and their characters. Sections~\ref{sec:mandelbar} and~\ref{sec:equivalence} describe the Mandelbar sets and the dynamical equivalences, Section~\ref{sec:classification} proves Theorems~\ref{thm:all} and~\ref{thm:fixed}, Section~\ref{sec:figures} shows one representative of each class, and Section~\ref{sec:conclusion} summarizes our results.

\section{Preliminaries}\label{sec:prelim}

\subsection{Multicomplex numbers}
We follow the presentation of \cite{DPV2022,CharlesParise2026}. Let $\mM\mC(0):=\mR$ and, for $n\geq 1$,
\[
\mM\mC(n):=\{\eta=\eta_1+\eta_2\im{n}:\ \eta_1,\eta_2\in\mM\mC(n-1)\},
\]
where $\im{n}$ is a new imaginary unit with $\ims{n}=-1$ that commutes with $\mM\mC(n-1)$ \cite{Price1991}. Thus $\mM\mC(1)$ is a copy of $\mC$ and $\mM\mC(2)$ is the algebra of bicomplex numbers. The generators $\im{1},\dots,\im{n}$ commute and satisfy $\ims{k}=-1$.

Let $\Ftwo=\{0,1\}$ be the field with two elements. Following \cite{DPV2022}, for $\vec b=(b_1,\dots,b_n)^\top\in\Ftwo^n$ we write
\[
\ib{\vec b}:=\im{1}^{b_1}\im{2}^{b_2}\cdots\im{n}^{b_n}.
\]
The set $\mI(n)=\{\ib{\vec b}:\ \vec b\in\Ftwo^n\}$ of these $2^n$ \emph{canonical units} is a real basis of $\mM\mC(n)$, and every $\eta\in\mM\mC(n)$ has the canonical real representation
\[
\eta=\sum_{\vec b\in\Ftwo^n}x_{\vec b}\,\ib{\vec b},\qquad x_{\vec b}\in\mR .
\]
In this paper, a unit always means a canonical unit, that is, an element of $\mI(n)$. Since the generators commute and square to $-1$,
\begin{equation}\label{eq:unitproduct}
\ib{\vec a}\,\ib{\vec b}=(-1)^{\vec a^\top\vec b}\,\ib{\vec a\oplus\vec b}\qquad(\vec a,\vec b\in\Ftwo^n),
\end{equation}
where $\vec a\oplus\vec b$ is the sum in $\Ftwo^n$ and $\vec a^\top\vec b=\sum_{k=1}^na_kb_k$ is computed modulo $2$ \cite{DPV2022}. We write $|\vec b|=b_1+\dots+b_n\in\{0,1,\dots,n\}$ for the number of nonzero entries of $\vec b$, computed in $\mZ$. In particular $(\ib{\vec b})^2=(-1)^{|\vec b|}$. As in \cite{CharlesParise2026}, a unit $\um{}\in\mI(n)$ is called \emph{imaginary} if $\ums{}=-1$, that is, if $|\vec b|$ is odd, and \emph{hyperbolic} if $\ums{}=1$ and $\um{}\neq1$. For $n=3$ we use the hyperbolic units
\[
\jm{1}=\im{1}\im{2},\qquad \jm{2}=\im{1}\im{3},\qquad \jm{3}=\im{2}\im{3}
\]
of \cite{CharlesParise2026,DEO2026b}. Since we also work in $\mM\mC(n)$ with $n\geq 4$, the symbol $\im{4}$ always denotes the fourth generator, and not the product $\im{1}\im{2}\im{3}$ as in \cite{DEO2026b}.

We use the Euclidean norm $\Vert\eta\Vert_n=\big(\sum_{\vec b}x_{\vec b}^2\big)^{1/2}$ of \cite{CharlesParise2026}, which is also the norm used in \cite{BrouilletteRochon2019,DEO2026b}.

\subsection{Conjugations in binary notation}
For $1\leq k\leq n$, the multicomplex conjugate $\dagger_k$ is the real-algebra automorphism of $\mM\mC(n)$ that changes the sign of $\im{k}$ and fixes the other generators. We also set $\dagger_0:=\mathrm{id}$, and we write $\eta^{\dagger_k}$ for the image of $\eta$ \cite{RochonTremblay2004,CourchesneTremblay2025}. Courchesne and Tremblay \cite{CourchesneTremblay2025b} enumerate all the compositions of these conjugates with a binary representation. To use it, we identify an integer $q\in\{0,1,\dots,2^n-1\}$ with the vector $\vec q=(q_1,\dots,q_n)^\top\in\Ftwo^n$ of its binary digits,
\[
q=\sum_{k=1}^nq_k\,2^{k-1}.
\]
Under this identification, the sum $\oplus$ of $\Ftwo^n$ is the bitwise exclusive or of integers, and the integer $2^n-1$ corresponds to the vector $\vec1=(1,\dots,1)^\top$. We use the same identification for every index of a conjugation $\ddagger_r$ or of a character $\varphi_r$ (Lemma~\ref{lem:characters}): a subscript $r$ stands for the vector $\vec r$ of its binary digits, and $\vec1$ keeps its arrow in subscripts, as in $\varphi_{r\oplus\vec1}$.

\begin{definition}\label{def:conjugation}
For $q\in\{0,1,\dots,2^n-1\}$, the \emph{conjugation} $\ddagger_q$ of $\mM\mC(n)$ is
\[
\ddagger_q:=\dagger_1^{q_1}\circ\dagger_2^{q_2}\circ\dots\circ\dagger_n^{q_n},\qquad\text{where }\dagger_k^0:=\dagger_0=\mathrm{id}.
\]
We write $\eta^{\ddagger_q}$ for the image of $\eta$, and $\Lambda_n:=\ddagger_{2^n-1}=\dagger_1\circ\dots\circ\dagger_n$ as in \cite{CourchesneTremblay2025}.
\end{definition}

Thus $\ddagger_q$ changes the sign of the generators $\im{k}$ with $q_k=1$. For instance, $\ddagger_6=\dagger_2\circ\dagger_3$ in $\mM\mC(3)$, since $6=0\cdot1+1\cdot2+1\cdot4$. Since $\ddagger_q$ is multiplicative,
\begin{equation}\label{eq:conjunit}
(\ib{\vec b})^{\ddagger_q}=(-1)^{\vec q^\top\vec b}\,\ib{\vec b}\qquad(\vec b\in\Ftwo^n).
\end{equation}
The $2^n$ conjugations form a group isomorphic to $\Ftwo^n$, because $\ddagger_q\circ\ddagger_{q'}=\ddagger_{q\oplus q'}$ \cite{CourchesneTremblay2025,CourchesneTremblay2025b}. Each of them is an isometry, and $\ddagger_0$ is the identity. Among the $\mI(n)$-preserving involutions classified in \cite{DPV2022}, they are exactly those that map every generator $\im{k}$ to $\pm\im{k}$. For $n=1$, $\ddagger_1=\dagger_1$ is the complex conjugation. For $n=2$, the conjugations $\ddagger_1$, $\ddagger_2$ and $\ddagger_3=\Lambda_2$ are the three bicomplex conjugations. They are denoted $\dagger_1$, $\dagger_2$ and $\dagger_3$ in \cite{RochonTremblay2004}, so that $\dagger_3=\dagger_1\circ\dagger_2$ in the bicomplex literature, whereas here $\dagger_3$ changes the sign of $\im{3}$. They are denoted $\sigma_1$, $\sigma_2$ and $\sigma_3$ in \cite{DPV2022}, and the involutions of the bicomplex numbers are studied in \cite{Parise2022}. For $n=3$ we recover the seven tricomplex conjugations of \cite{DEO2026b}: their conjugation $\dagger_S$, which changes the sign of the generators $\im{s}$ with $s\in S$, is $\ddagger_q$ with $q=\sum_{s\in S}2^{s-1}$.

\subsection{Characters and the idempotent representation}

All the algebra homomorphisms considered in this paper are unital, that is, they map $1$ to $1$.

\begin{lemma}\label{lem:characters}
For every $\vec r\in\Ftwo^n$ there is a unique real-algebra homomorphism $\varphi_r:\mM\mC(n)\to\mC$ with $\varphi_r(\im{k})=(-1)^{r_k}\,i$ for $1\leq k\leq n$. It satisfies $\varphi_r(\ib{\vec b})=i^{|\vec b|}(-1)^{\vec r^\top\vec b}$, and
\begin{enumerate}[label=(\alph*),leftmargin=*]
\item $\conj{\varphi_r(\eta)}=\varphi_{r\oplus\vec1}(\eta)$ for all $\eta\in\mM\mC(n)$;
\item $\sum_{\vec r\in\Ftwo^n}|\varphi_r(\eta)|^2=2^n\Vert\eta\Vert_n^2$ for all $\eta\in\mM\mC(n)$;
\item the map $\Phi(\eta)=(\varphi_r(\eta))_{\vec r\in\Ftwo^n,\,r_1=0}$, which keeps one character from each conjugate pair $\{\varphi_r,\varphi_{r\oplus\vec1}\}$, is a real-algebra isomorphism from $\mM\mC(n)$ onto $\mC^{2^{n-1}}$ with componentwise operations, and $\Vert\eta\Vert_n^2=2^{1-n}\sum_{\vec r\in\Ftwo^n,\,r_1=0}|\varphi_r(\eta)|^2$.
\end{enumerate}
\end{lemma}

\begin{proof}
Let $\varphi_r:\mM\mC(n)\to\mC$ be the real-linear map defined on the basis $\mI(n)$ by $\varphi_r(\ib{\vec b})=i^{|\vec b|}(-1)^{\vec r^\top\vec b}$. We first show that $\varphi_r$ is multiplicative. Since $\varphi_r$ is real-linear and the product is real-bilinear, it is enough to check that $\varphi_r(\ib{\vec a}\ib{\vec b})=\varphi_r(\ib{\vec a})\varphi_r(\ib{\vec b})$ for $\vec a,\vec b\in\Ftwo^n$. Let $m$ be the number of indices $k$ with $a_k=b_k=1$. Then $|\vec a\oplus\vec b|=|\vec a|+|\vec b|-2m$, and $\vec a^\top\vec b=m$ modulo $2$. Also $\vec r^\top(\vec a\oplus\vec b)=\vec r^\top\vec a+\vec r^\top\vec b$ modulo $2$. By \eqref{eq:unitproduct},
\[
\varphi_r(\ib{\vec a}\ib{\vec b})=(-1)^m\,i^{|\vec a|+|\vec b|-2m}\,(-1)^{\vec r^\top\vec a}(-1)^{\vec r^\top\vec b}=i^{|\vec a|}(-1)^{\vec r^\top\vec a}\cdot i^{|\vec b|}(-1)^{\vec r^\top\vec b},
\]
because $(-1)^m\,i^{-2m}=1$. This is $\varphi_r(\ib{\vec a})\varphi_r(\ib{\vec b})$. Since $\varphi_r(1)=1$, the map $\varphi_r$ is a real-algebra homomorphism. Taking for $\vec b$ the $k$-th vector of the canonical basis of $\Ftwo^n$ gives $\varphi_r(\im{k})=(-1)^{r_k}\,i$. Conversely, a real-algebra homomorphism $\psi$ with $\psi(\im{k})=(-1)^{r_k}\,i$ for every $k$ satisfies $\psi(\ib{\vec b})=\prod_k\psi(\im{k})^{b_k}=i^{|\vec b|}(-1)^{\vec r^\top\vec b}$, so $\psi=\varphi_r$.

(a) Both sides are real-linear in $\eta$, so we check the identity on the units. Since $\conj{i^{|\vec b|}}=(-1)^{|\vec b|}\,i^{|\vec b|}$ and $|\vec b|=\vec1^\top\vec b$ modulo $2$, we have $\conj{\varphi_r(\ib{\vec b})}=i^{|\vec b|}(-1)^{(\vec r\oplus\vec1)^\top\vec b}=\varphi_{r\oplus\vec1}(\ib{\vec b})$.

(b) Let $\vec d\in\Ftwo^n$. If $\vec d=\vec0$, then $\sum_{\vec r}(-1)^{\vec r^\top\vec d}=2^n$. If $d_k=1$ for some $k$, changing the $k$-th entry of $\vec r$ changes the sign of $(-1)^{\vec r^\top\vec d}$, so the terms of the sum cancel in pairs and $\sum_{\vec r}(-1)^{\vec r^\top\vec d}=0$. Now write $\eta=\sum_{\vec b}x_{\vec b}\ib{\vec b}$. Then
\[
\sum_{\vec r}|\varphi_r(\eta)|^2=\sum_{\vec a,\vec b}x_{\vec a}x_{\vec b}\, i^{|\vec a|}\conj{i^{|\vec b|}}\sum_{\vec r}(-1)^{\vec r^\top(\vec a\oplus\vec b)}=2^n\sum_{\vec b}x_{\vec b}^2,
\]
because only the terms with $\vec a=\vec b$ remain.

(c) Each component of $\Phi$ is a real-algebra homomorphism, so $\Phi$ is one. By (a), $|\varphi_{r\oplus\vec1}(\eta)|=|\varphi_r(\eta)|$, and $\vec r\mapsto\vec r\oplus\vec1$ exchanges the characters with $r_1=0$ and those with $r_1=1$. Hence (b) gives the norm identity, and $\Phi$ is injective. Both spaces have real dimension $2^n$, so $\Phi$ is bijective.
\end{proof}

Conversely, every real-algebra homomorphism $\psi:\mM\mC(n)\to\mC$ is one of the maps $\varphi_r$. Indeed, $\psi(\im{k})^2=\psi(\ims{k})=-1$, so $\psi(\im{k})=\pm i$ for every $k$, and the uniqueness statement of Lemma~\ref{lem:characters} applies. We call the maps $\varphi_r$ the \emph{characters} of $\mM\mC(n)$.

The map $\Phi$ is the idempotent representation of $\mM\mC(n)$ \cite{GarantPelletierRochon2009,BrouilletteRochon2019,DPV2022,CourchesneTremblay2025}. To see this, recall the idempotents
\[
\be{k}=\frac{1+\im{k-1}\im{k}}{2},\qquad \bec{k}=\frac{1-\im{k-1}\im{k}}{2}\qquad(2\leq k\leq n),
\]
and the set $\cE_n$ of the $2^{n-1}$ products $\gamma_2\gamma_3\cdots\gamma_n$ with $\gamma_k\in\{\be{k},\bec{k}\}$ \cite{DPV2022,CharlesParise2026}. Since $\varphi_r(\im{k-1}\im{k})=-(-1)^{r_{k-1}+r_k}$, we have $\varphi_r(\be{k})=1$ if $r_{k-1}\neq r_k$ and $\varphi_r(\bec{k})=1$ if $r_{k-1}=r_k$, the other value being $0$. Hence, for each $\vec r$ with $r_1=0$, exactly one idempotent $\bep{}\in\cE_n$ satisfies $\varphi_r(\bep{})=1$. We denote it by $\bep{r}$. Moreover $\varphi_{r'}(\bep{r})=0$ for the other $\vec r\,'$ with $r'_1=0$. Identifying $\mM\mC(1)$ with $\mC$ through $\im{1}\mapsto i$, the idempotent representation $\eta=\sum_{\bep{}\in\cE_n}\eta_{\bep{}}\bep{}$ of \cite{DPV2022} therefore reads
\[
\eta=\sum_{\vec r\in\Ftwo^n,\,r_1=0}\varphi_r(\eta)\,\bep{r},\qquad\text{that is,}\qquad \eta_{\bep{r}}=\varphi_r(\eta).
\]
We shall mostly work with all $2^n$ characters $\varphi_r$. The redundancy $\varphi_{r\oplus\vec1}=\conj{\varphi_r}$ makes all formulas uniform.

\begin{lemma}\label{lem:conjchar}
For all $\vec r,\vec q\in\Ftwo^n$ and $\eta\in\mM\mC(n)$, we have $\varphi_r(\eta^{\ddagger_q})=\varphi_{r\oplus q}(\eta)$. In particular, $\varphi_r(\eta^{\Lambda_n})=\conj{\varphi_r(\eta)}$.
\end{lemma}

\begin{proof}
Both sides are real-algebra homomorphisms of $\eta$. On a generator, $\varphi_r(\im{k}^{\ddagger_q})=(-1)^{q_k}(-1)^{r_k}\, i=\varphi_{r\oplus q}(\im{k})$. The last statement follows from Lemma~\ref{lem:characters}(a).
\end{proof}

In words, the conjugation $\ddagger_q$ acts on the characters as the translation $\vec r\mapsto\vec r\oplus\vec q$ of $\Ftwo^n$. This is where the binary notation of \cite{CourchesneTremblay2025b} is most efficient: products of units \eqref{eq:unitproduct}, compositions of conjugations and the action of the conjugations on the characters are all described by the same operation $\oplus$.

\section{Multicomplex Mandelbar sets}\label{sec:mandelbar}

\begin{definition}\label{def:mandelbar}
Let $n\geq1$ and $q\in\{0,1,\dots,2^n-1\}$. For $c\in\mM\mC(n)$ let $f_{q,c}(\zeta)=(\zeta^{\ddagger_q})^2+c$, and let $f_{q,c}^m$ be its $m$-th iterate, with $f^0_{q,c}=\mathrm{id}$. The \emph{multicomplex Mandelbar set} associated with $\ddagger_q$ is
\[
\cM_n^{\ddagger_q}=\big\{c\in\mM\mC(n):\ \text{the sequence }(f_{q,c}^m(0))_{m\geq1}\text{ is bounded}\big\}.
\]
\end{definition}

For $q=0$ this is the multicomplex Mandelbrot set of degree $2$ \cite{GarantPelletierRochon2009,BrouilletteRochon2019}, the parameter-space counterpart of the multicomplex filled-in Julia sets $\cK^2_{n,c}$ of \cite{CharlesParise2026}. For $n=1$, $\cM_1^{\ddagger_0}$ is the Mandelbrot set, denoted $\cM_1^2$ in \cite{CharlesParise2026}, and $\cM_1^{\ddagger_1}$ is the tricorn. For $n=2,3$ we get the sets of \cite{DEO2026a,DEO2026b}.

The coupled systems of \cite{DEO2026b} lead to the following set.

\begin{definition}\label{def:B}
Let $\cB$ be the set of pairs $(a,b)\in\mC^2$ for which the sequence defined by
\begin{equation}\label{eq:coupled}
\alpha_0=\beta_0=0,\qquad \alpha_{m+1}=\beta_m^2+a,\qquad \beta_{m+1}=\alpha_m^2+b
\end{equation}
is bounded.
\end{definition}

Substituting the second recurrence in the first gives $\alpha_{m+2}=g_{a,b}(\alpha_m)$ with $g_{a,b}(z)=(z^2+b)^2+a$. Demir, Ersoy and \"Ozt\"urk observed that $\cB$ is the connectedness locus of this biquadratic family \cite[Corollary~2]{DEO2026b}. Indeed, the critical points of $g_{a,b}$ are $0$ and the two roots of $z^2=-b$, which are mapped to $a$. Since $\alpha_{2m}=g_{a,b}^m(0)$ and $\alpha_{2m+1}=g_{a,b}^m(a)$, the sequence $(\alpha_m)$ is bounded if and only if all the critical orbits of $g_{a,b}$ are bounded, and then $(\beta_m)$ is also bounded by \eqref{eq:coupled}. By the connectedness criterion for polynomial Julia sets \cite[Theorem~9.5]{Milnor2006}, this holds if and only if the Julia set of $g_{a,b}$ is connected. Alternated quadratic iterations are studied in \cite{DancaRomeraPastor2009}, and the real connectedness locus of a biquadratic family in \cite{SunYin2007}.

\begin{lemma}\label{lem:B}
The set $\cB$ has the following properties.
\begin{enumerate}[label=(\alph*),leftmargin=*]
\item $(a,b)\in\cB$ if and only if $(b,a)\in\cB$, if and only if $(\conj{a},\conj{b})\in\cB$, if and only if $(\varpi a,\varpi^2 b)\in\cB$, where $\varpi=e^{2\pi i/3}$.
\item $(a,a)\in\cB$ if and only if $a\in\cM_1^{\ddagger_0}$, and $(a,\conj{a})\in\cB$ if and only if $a\in\cM_1^{\ddagger_1}$.
\item Let $C=\max\{|a|,|b|\}$ and $R_m=\max\{|\alpha_m|,|\beta_m|\}$. If $R_{m_0}>\max\{2,C\}$ for some $m_0$, then $R_m\to\infty$. In particular $\cB\subseteq\overline{B(0,2)}\times\overline{B(0,2)}$, where $B(0,2)=\{z\in\mC:\ |z|<2\}$, and $\cB$ is compact.
\end{enumerate}
\end{lemma}

\begin{proof}
(a) Swapping $a$ and $b$ swaps the two sequences, and conjugating $a$ and $b$ conjugates them. If $(\alpha_m,\beta_m)$ is the orbit for $(a,b)$, then $(\varpi\alpha_m,\varpi^2\beta_m)$ is the orbit for $(\varpi a,\varpi^2b)$, since $(\varpi^2\beta_m)^2=\varpi\beta_m^2$ and $(\varpi\alpha_m)^2=\varpi^2\alpha_m^2$. The moduli are unchanged.

(b) If $a=b$, induction gives $\alpha_m=\beta_m$ and $\alpha_{m+1}=\alpha_m^2+a$. If $b=\conj{a}$, induction gives $\beta_m=\conj{\alpha_m}$ and $\alpha_{m+1}=\conj{\alpha_m}^{\,2}+a$.

(c) If $|\alpha_m|=R_m$, then $|\beta_{m+1}|\geq R_m^2-|b|$, and similarly if $|\beta_m|=R_m$. Hence $R_{m+1}\geq R_m^2-C$. If $R_m\geq R_{m_0}>\max\{2,C\}$, then $R_{m+1}\geq R_m(R_m-1)\geq(R_{m_0}-1)R_m$, and $R_{m_0}-1>1$. By induction $R_{m_0+k}\geq (R_{m_0}-1)^k R_{m_0}\to\infty$. We now show that $\cB\subseteq\overline{B(0,2)}\times\overline{B(0,2)}$, that is, that every pair $(a,b)$ with $C>2$ escapes. Since $\alpha_1=a$ and $\beta_1=b$, we have $R_1=C=\max\{2,C\}$ and $R_2\geq C^2-C=C(C-1)>C$. The first part applies with $m_0=2$. Finally, the complement of $\cB$ is the union over $m$ of the open sets $\{R_m>\max\{2,|a|,|b|\}\}$, so $\cB$ is closed. Since it is also bounded, $\cB$ is compact.
\end{proof}

\begin{theorem}\label{thm:components}
Let $q\in\{0,1,\dots,2^n-1\}$, $c\in\mM\mC(n)$, $\zeta_m=f^m_{q,c}(0)$, $x_{r,m}=\varphi_r(\zeta_m)$ and $c_r=\varphi_r(c)$. Then, for every $\vec r\in\Ftwo^n$ and $m\geq0$,
\begin{equation}\label{eq:componentdynamics}
x_{r,0}=0,\qquad x_{r,m+1}=x_{r\oplus q,m}^2+c_r .
\end{equation}
Consequently:
\begin{enumerate}[label=(\roman*),leftmargin=*]
\item if $q=0$, then $c\in\cM_n^{\ddagger_0}$ if and only if $c_r\in\cM_1^{\ddagger_0}$ for all $\vec r$;
\item if $q=2^n-1$, then $c\in\cM_n^{\Lambda_n}$ if and only if $c_r\in\cM_1^{\ddagger_1}$ for all $\vec r$;
\item otherwise, $c\in\cM_n^{\ddagger_q}$ if and only if $(c_r,c_{r\oplus q})\in\cB$ for all $\vec r$.
\end{enumerate}
\end{theorem}

\begin{proof}
Apply $\varphi_r$ to $\zeta_{m+1}=(\zeta_m^{\ddagger_q})^2+c$ and use Lemma~\ref{lem:conjchar}. By Lemma~\ref{lem:characters}(b), the sequence $(\zeta_m)$ is bounded if and only if all the sequences $(x_{r,m})_m$ are bounded. If $q=0$, every component follows $z\mapsto z^2+c_r$. If $q=2^n-1$, then $\vec r\oplus\vec q=\vec r\oplus\vec1$, and Lemma~\ref{lem:characters}(a) gives $x_{r,m+1}=\conj{x_{r,m}}^{\,2}+c_r$. Otherwise $q\notin\{0,2^n-1\}$, and $(\vec r\oplus\vec q)\oplus\vec q=\vec r$. The pair $(x_{r,m},x_{r\oplus q,m})$ then satisfies \eqref{eq:coupled} with $(a,b)=(c_r,c_{r\oplus q})$.
\end{proof}

\begin{remark}\label{rem:holoanti}
In case (iii) the four characters $\varphi_r$, $\varphi_{r\oplus q}$, $\varphi_{r\oplus\vec1}$ and $\varphi_{r\oplus q\oplus\vec1}$ are distinct, and the pair indexed by $\vec r\oplus\vec1,\vec r\oplus\vec q\oplus\vec1$ is the complex conjugate of the pair indexed by $\vec r,\vec r\oplus\vec q$. Hence $\cM_n^{\ddagger_q}$ is described by $2^{n-2}$ independent coupled systems. In the idempotent coordinates, indexed by the vectors $\vec r$ with $r_1=0$, the partner of $\vec r$ is $\vec r\oplus\vec q$ if $q_1=0$, and the system is holomorphic. If $q_1=1$, the partner is $\vec r\oplus\vec q\oplus\vec1$ and $x_{r\oplus q}=\conj{x_{r\oplus q\oplus\vec1}}$, so the system is antiholomorphic. Thus, in the idempotent coordinates, the coupled systems are holomorphic exactly when $\ddagger_q$ fixes $\im{1}$, while the recurrence \eqref{eq:componentdynamics}, written with all the characters, is holomorphic for every $q$. For $n=3$ this recovers Theorems~1--3 of \cite{DEO2026b}.
\end{remark}

\begin{corollary}\label{cor:products}
Let $n\geq2$ and $N=2^{n-1}$.
\begin{enumerate}[label=(\alph*),leftmargin=*]
\item The map $\zeta\mapsto 2^{(1-n)/2}\Phi(\zeta)$ is a real-linear isometry of $\mM\mC(n)$ onto $\mC^N$. It maps $\cM_n^{\ddagger_0}$ onto $2^{(1-n)/2}\big(\cM_1^{\ddagger_0}\big)^N$ and $\cM_n^{\Lambda_n}$ onto $2^{(1-n)/2}\big(\cM_1^{\ddagger_1}\big)^N$.
\item Let $0<q<2^n-1$ and let $\cR\subseteq\Ftwo^n$ contain exactly one element of each coset of the subgroup $\{\vec0,\vec q,\vec1,\vec q\oplus\vec1\}$. The map $c\mapsto 2^{(1-n)/2}\big(c_r,c_{r\oplus q}\big)_{\vec r\in\cR}$ is a real-linear isometry of $\mM\mC(n)$ onto $(\mC^2)^{2^{n-2}}$, and it maps $\cM_n^{\ddagger_q}$ onto $2^{(1-n)/2}\cB^{\,2^{n-2}}$.
\item The $2^n-2$ sets $\cM_n^{\ddagger_q}$ with $0<q<2^n-1$ are mutually isometric.
\item $\cM_n^{\ddagger_0}$ is connected, and $\cM_n^{\Lambda_n}$ is connected but not path connected.
\end{enumerate}
\end{corollary}

\begin{proof}
(a) follows from Lemma~\ref{lem:characters}(c) and Theorem~\ref{thm:components}, using $\cM_1^{\ddagger_0}=\conj{\cM_1^{\ddagger_0}}$ and $\cM_1^{\ddagger_1}=\conj{\cM_1^{\ddagger_1}}$. For (b), each coset $\{\vec r,\vec r\oplus\vec q,\vec r\oplus\vec1,\vec r\oplus\vec q\oplus\vec1\}$ contributes $2(|c_r|^2+|c_{r\oplus q}|^2)$ to the sum in Lemma~\ref{lem:characters}(b). Hence the map multiplies norms by $2^{(n-1)/2}\cdot2^{(1-n)/2}=1$. It is injective between spaces of the same real dimension $2^n$, hence bijective. The image of $\cM_n^{\ddagger_q}$ follows from Theorem~\ref{thm:components}(iii) and Lemma~\ref{lem:B}(a). Part (c) follows from (b). For (d), the Mandelbrot set and the tricorn are connected \cite{DouadyHubbard1982,Nakane1993}, and the tricorn is not path connected \cite{HubbardSchleicher2014}. A finite product of connected sets is connected, and a coordinate projection of a path-connected set is path connected.
\end{proof}

For $n=3$, parts (a)--(d) recover \cite[Theorem~1, Propositions~1--3, Corollaries~1 and~3]{DEO2026b} with a single argument. Part (a) is also the Mandelbar analogue of the decomposition of the multicomplex filled-in Julia sets into $\mM\mC(n)$-Cartesian products obtained in \cite{CharlesParise2026}. By (b), for $0<q<2^n-1$, the set $\cM_n^{\ddagger_q}$ is connected if and only if $\cB$ is connected, as observed in \cite{DEO2026b} for $n=3$. Our results do not decide whether $\cB$ is connected.

In the tricomplex case, the next proposition is due to Demir, Ersoy and \"Ozt\"urk \cite[Theorem~4 and Corollary~4]{DEO2026b}, and their argument extends to every order.

\begin{proposition}\label{prop:escape}
Let $q\in\{0,1,\dots,2^n-1\}$, $c\in\mM\mC(n)$, $C=\max_r|c_r|$ and $R_m=\max_r|x_{r,m}|$. If $R_{m_0}>\max\{2,C\}$ for some $m_0$, then $\Vert f_{q,c}^m(0)\Vert_n\to\infty$. Moreover $\cM_n^{\ddagger_q}$ is compact and contained in the closed ball of radius $2$. This bound is attained at $c=-2$.
\end{proposition}

\begin{proof}
Since $\vec r\mapsto\vec r\oplus\vec q$ is a bijection of $\Ftwo^n$, every component at step $m$ is squared in some component at step $m+1$. Hence $R_{m+1}\geq R_m^2-C$, and the argument of Lemma~\ref{lem:B}(c) gives $R_m\to\infty$. By Lemma~\ref{lem:characters}(b), $\Vert f_{q,c}^m(0)\Vert_n\geq2^{-n/2}R_m$, so $\Vert f_{q,c}^m(0)\Vert_n\to\infty$. If $c\in\cM_n^{\ddagger_q}$, then $|c_r|\leq2$ for all $\vec r$ (otherwise $R_1=C>2$ and $R_2>C$), so $\Vert c\Vert_n^2=2^{-n}\sum_{\vec r}|c_r|^2\leq4$. The complement of $\cM_n^{\ddagger_q}$ is the union over $m$ of the sets $\{c:\ R_m>\max\{2,C\}\}$, which are open since $R_m$ and $C$ depend continuously on $c$. Hence $\cM_n^{\ddagger_q}$ is closed. Every conjugation fixes $\mR$, and the orbit of $0$ for $c=-2$ is $0,-2,2,2,\dots$. Hence, the orbit of $0$ is bounded.
\end{proof}

\section{Principal 3D slices and dynamical equivalence}\label{sec:equivalence}

\subsection{Principal 3D slices}

\begin{definition}\label{def:slices}
Let $n\geq2$, and let $\um{1},\um{2},\um{3}\in\mI(n)$ be distinct. The \emph{principal 3D subspace} they span is $\mT(\um{1},\um{2},\um{3}):=\spn_\mR\{\um{1},\um{2},\um{3}\}$ \cite{BrouilletteRochon2019,CharlesParise2026}. For $q\in\{0,1,\dots,2^n-1\}$, the \emph{principal 3D slice} of $\cM_n^{\ddagger_q}$ is
\[
\cT^{\ddagger_q}(\um{1},\um{2},\um{3}):=\mT(\um{1},\um{2},\um{3})\cap\cM_n^{\ddagger_q}.
\]
\end{definition}

Since the units are orthonormal, $(t_1,t_2,t_3)\mapsto t_1\um{1}+t_2\um{2}+t_3\um{3}$ is an isometry from $\mR^3$ onto $\mT(\um{1},\um{2},\um{3})$. We use it to view slices as subsets of $\mR^3$. There are $\binom{2^n}{3}$ principal 3D subspaces and $2^n\binom{2^n}{3}$ pairs formed by a subspace and a conjugation. For $n=3$ there are $56$ subspaces and $448$ pairs, of which $392$ have $q\neq0$ \cite{DEO2026b}.

Several data may give the same point set (Corollary~\ref{cor:effective}(a)). For dynamical equivalence (Definition~\ref{def:equivalence}), a principal 3D slice is therefore understood together with the data that define it, namely the order $n$, the conjugation $\ddagger_q$ and the principal 3D subspace $\mT(\um{1},\um{2},\um{3})$; the set $\cT^{\ddagger_q}(\um{1},\um{2},\um{3})$ is its point set. Theorems~\ref{thm:fixed} and~\ref{thm:all} count the classes of slices in this sense.

From now on we write $\um{k}=\ib{\vec a_k}$ with $\vec a_k\in\Ftwo^n$, and we let $H$ be the subspace of $\Ftwo^n$ spanned by $\vec a_1,\vec a_2,\vec a_3$. Following \cite{CharlesParise2026}, let
\[
\mS(\um{1},\um{2},\um{3}):=\spn_\mR\{1,\um{1},\um{2},\um{3},\um{1}\um{2},\um{1}\um{3},\um{2}\um{3},\um{1}\um{2}\um{3}\}.
\]
By \eqref{eq:unitproduct}, these eight products are, up to sign, the units $\ib{\vec d}$ with $\vec d\in H$. Hence $\mS(\um{1},\um{2},\um{3})=\spn_\mR\{\ib{\vec d}:\ \vec d\in H\}$ is the real subalgebra of $\mM\mC(n)$ generated by $\um{1},\um{2},\um{3}$ \cite[Lemma~2]{BrouilletteRochon2019}. By \eqref{eq:conjunit}, it is stable under every conjugation $\ddagger_q$. When the units are fixed, we simply write $\mS$.

\begin{lemma}\label{lem:dim}
We have $\dim\mS=|H|\in\{4,8\}$. More precisely, $|H|=4$ if $1\in\{\um{1},\um{2},\um{3}\}$ or $\um{1}\um{2}\um{3}=\pm1$, and $|H|=8$ otherwise. Moreover, for every $q$, the space of iterates
\[
\iter^{\ddagger_q}(\um{1},\um{2},\um{3}):=\spn_{\mR}\big\{f^m_{q,c}(0):\ c\in\mT(\um{1},\um{2},\um{3}),\ m\geq1\big\}
\]
is equal to $\mS(\um{1},\um{2},\um{3})$.
\end{lemma}

\begin{proof}
If one of the vectors $\vec a_k$ is zero, say $\vec a_1=\vec0$ (the other cases are symmetric), then $\vec a_2\neq\vec a_3$ are nonzero and span a subspace with $4$ elements. If no $\vec a_k$ is zero, then $\vec a_3$ lies in the span $\{\vec0,\vec a_1,\vec a_2,\vec a_1\oplus\vec a_2\}$ of $\vec a_1$ and $\vec a_2$ if and only if $\vec a_3=\vec a_1\oplus\vec a_2$, that is, $\um{1}\um{2}\um{3}=\pm1$.

For the second claim, the space of iterates is contained in $\mS$ because $\mS$ is a $\ddagger_q$-stable subalgebra containing $c$. Conversely, the span $E$ of the values of a polynomial map $t\mapsto\sum_\alpha v_\alpha t^\alpha$ contains every coefficient vector $v_\alpha$. Indeed, if a real-linear form $\lambda$ vanishes on $E$, then the real polynomial $t\mapsto\sum_\alpha\lambda(v_\alpha)t^\alpha$ is identically zero, so $\lambda(v_\alpha)=0$ for every $\alpha$. Since $E$ is the intersection of the kernels of the linear forms that vanish on it, $v_\alpha\in E$. Write $\sigma_k=(-1)^{\vec q^\top\vec a_k}$, so that $\um{k}^{\ddagger_q}=\sigma_k\um{k}$, and $c=\sum_kt_k\um{k}$. Then
\[
f_{q,c}^{2}(0)=\sum_kt_k^2\ums{k}+2\sum_{k<l}\sigma_k\sigma_l t_kt_l\um{k}\um{l}+\sum_kt_k\um{k} ,
\]
so the span contains $1=\pm\ums{k}$, every $\um{k}$ and every product $\um{k}\um{l}$. In $f_{q,c}^{3}(0)=\big(f_{q,c}^{2}(0)^{\ddagger_q}\big)^2+c$, the coefficient of the monomial $t_1t_2t_3$ is $4(\sigma_1+\sigma_2+\sigma_3)\um{1}\um{2}\um{3}$. It is not zero, since a sum of three numbers $\pm1$ is odd. The elements $1$, $\um{k}$, $\um{k}\um{l}$ and $\um{1}\um{2}\um{3}$ span $\mS$.
\end{proof}

Thus $\mS(\um{1},\um{2},\um{3})$ is the space of iterates used by Brouillette and Rochon \cite[Theorem~4]{BrouilletteRochon2019}, now for every conjugation. In contrast, for the filled-in Julia sets considered in \cite{CharlesParise2026}, the space of iterates can be a proper subspace of $\mS(\um{1},\um{2},\um{3})$.

For a subspace $V$ of $\Ftwo^n$, let $V^\perp=\{\vec x\in\Ftwo^n:\ \vec x^\top\vec d=0\text{ for all }\vec d\in V\}$. It is a subspace of $\Ftwo^n$. We use it for $V=H$, and we write $\vec r\equiv_H\vec s$ when $\vec r\oplus\vec s\in H^\perp$, that is, when $\vec r$ and $\vec s$ lie in the same coset of $H^\perp$. For $\vec d\in H$ and $\vec q,\vec r\in\Ftwo^n$, \eqref{eq:conjunit} and Lemma~\ref{lem:characters} give
\begin{equation}\label{eq:onS}
(\ib{\vec d})^{\ddagger_q}=(-1)^{\vec q^\top\vec d}\,\ib{\vec d},\qquad\varphi_r(\ib{\vec d})=i^{|\vec d|}(-1)^{\vec r^\top\vec d}.
\end{equation}
Thus $\ddagger_q$ and $\varphi_r$ only see $\vec q$ and $\vec r$ through the numbers $\vec q^\top\vec d$ and $\vec r^\top\vec d$, $\vec d\in H$.

\begin{lemma}\label{lem:Hcharacters}
Let $\cR_H\subseteq\Ftwo^n$ contain exactly one element of each coset of $H^\perp$.
\begin{enumerate}[label=(\alph*),leftmargin=*]
\item For $\vec r,\vec s\in\Ftwo^n$, the characters $\varphi_r$ and $\varphi_s$ agree on $\mS$ if and only if $\vec r\equiv_H\vec s$. The same holds for the conjugations $\ddagger_r$ and $\ddagger_s$.
\item $H^\perp$ has $2^n/|H|$ elements, and $\cR_H$ has $|H|$ elements. Hence the $2^n$ characters have exactly $|H|$ distinct restrictions to $\mS$, namely the restrictions of the $\varphi_r$ with $\vec r\in\cR_H$.
\item For $\zeta\in\mS$, we have $\Vert\zeta\Vert_n^2=|H|^{-1}\sum_{\vec r\in\cR_H}|\varphi_r(\zeta)|^2$.
\item Every real-algebra homomorphism $\chi:\mS\to\mC$ with $\chi(1)=1$ is the restriction to $\mS$ of a character $\varphi_r$.
\end{enumerate}
\end{lemma}

\begin{proof}
(a) The maps $\varphi_r$ and $\varphi_s$ are real-linear, and the units $\ib{\vec d}$, $\vec d\in H$, form a basis of $\mS$. By \eqref{eq:onS}, $\varphi_r(\ib{\vec d})=\varphi_s(\ib{\vec d})$ if and only if $(\vec r\oplus\vec s)^\top\vec d=0$. Hence $\varphi_r=\varphi_s$ on $\mS$ if and only if $\vec r\oplus\vec s\in H^\perp$. The same argument applies to $\ddagger_r$ and $\ddagger_s$.

(b) Let $\vec b_1,\dots,\vec b_\ell$ be a basis of $H$. Since a vector space of dimension $m$ over $\Ftwo$ has $2^m$ elements, $|H|=2^\ell$. The linear map $\vec x\mapsto(\vec b_1^\top\vec x,\dots,\vec b_\ell^\top\vec x)$ from $\Ftwo^n$ to $\Ftwo^\ell$ has kernel $H^\perp$, because a vector orthogonal to $\vec b_1,\dots,\vec b_\ell$ is orthogonal to every element of $H$. Its matrix has the $\ell$ linearly independent rows $\vec b_1^\top,\dots,\vec b_\ell^\top$, so it has rank $\ell$ and the map is onto. By the rank--nullity theorem, $H^\perp$ has dimension $n-\ell$. Hence $|H^\perp|=2^{n-\ell}=2^n/|H|$. The cosets of $H^\perp$ partition $\Ftwo^n$ and have $|H^\perp|$ elements each, so there are $|H|$ of them. The last statement follows from (a).

(c) By Lemma~\ref{lem:characters}(b), $2^n\Vert\zeta\Vert_n^2=\sum_{\vec r\in\Ftwo^n}|\varphi_r(\zeta)|^2$. By (a), the terms with $\vec r$ in a given coset of $H^\perp$ are all equal to $|\varphi_s(\zeta)|^2$, where $\vec s$ is the element of $\cR_H$ in this coset. By (b), there are $2^n/|H|$ such terms. Dividing by $2^n/|H|$ gives (c).

(d) Let $\vec d\in H$. By \eqref{eq:unitproduct}, $(\ib{\vec d})^2=(-1)^{|\vec d|}$. Since $\chi$ is multiplicative and real-linear, and $\chi(1)=1$,
\[
\chi(\ib{\vec d})^2=\chi\big((\ib{\vec d})^2\big)=(-1)^{|\vec d|}\,\chi(1)=(-1)^{|\vec d|}=(i^{|\vec d|})^2 .
\]
Hence $\chi(\ib{\vec d})=g(\vec d)\,i^{|\vec d|}$ for a sign $g(\vec d)=\pm1$. By \eqref{eq:onS}, $i^{|\vec d|}=\varphi_0(\ib{\vec d})$, so the sign $g(\vec d)=\chi(\ib{\vec d})/\varphi_0(\ib{\vec d})$ compares $\chi$ with the character $\varphi_0$ on the unit $\ib{\vec d}$.

Now let $\vec d,\vec d\,'\in H$. Since $H$ is a subspace, $\vec d\oplus\vec d\,'\in H$. By \eqref{eq:unitproduct}, $\ib{\vec d}\,\ib{\vec d\,'}=(-1)^{\vec d^\top\vec d\,'}\,\ib{\vec d\oplus\vec d\,'}$. Applying $\chi$ to this identity gives the first line below, and applying $\varphi_0$ gives the second:
\begin{gather*}
g(\vec d)\,g(\vec d\,')\,i^{|\vec d|}\,i^{|\vec d\,'|}=(-1)^{\vec d^\top\vec d\,'}\,g(\vec d\oplus\vec d\,')\,i^{|\vec d\oplus\vec d\,'|},\\
i^{|\vec d|}\,i^{|\vec d\,'|}=(-1)^{\vec d^\top\vec d\,'}\,i^{|\vec d\oplus\vec d\,'|}.
\end{gather*}
The factors in the second line are nonzero. Dividing the first line by the second gives $g(\vec d\oplus\vec d\,')=g(\vec d)\,g(\vec d\,')$.

Let $\vec b_1,\dots,\vec b_\ell$ be a basis of $H$. By the proof of (b), the map $\vec x\mapsto(\vec b_1^\top\vec x,\dots,\vec b_\ell^\top\vec x)$ is onto, so there is $\vec r\in\Ftwo^n$ with $(-1)^{\vec r^\top\vec b_j}=g(\vec b_j)$ for $j=1,\dots,\ell$. Every $\vec d\in H$ is a sum $\vec b_{j_1}\oplus\dots\oplus\vec b_{j_m}$ of basis vectors. Since $g$ and $\vec d\mapsto(-1)^{\vec r^\top\vec d}$ both turn sums into products,
\[
g(\vec d)=g(\vec b_{j_1})\cdots g(\vec b_{j_m})=(-1)^{\vec r^\top\vec b_{j_1}}\cdots(-1)^{\vec r^\top\vec b_{j_m}}=(-1)^{\vec r^\top\vec d} .
\]
Hence, by \eqref{eq:onS}, $\chi(\ib{\vec d})=(-1)^{\vec r^\top\vec d}\,i^{|\vec d|}=\varphi_r(\ib{\vec d})$ for every $\vec d\in H$. By linearity, $\chi=\varphi_r$ on $\mS$.
\end{proof}

\begin{remark}\label{rem:subspaces}
The proof of Lemma~\ref{lem:Hcharacters} only uses that $H$ is a subspace of $\Ftwo^n$. For a subspace $V$ of $\Ftwo^n$, let $\mS_V=\spn_\mR\{\ib{\vec d}:\ \vec d\in V\}$. By \eqref{eq:unitproduct}, it is a real subalgebra of $\mM\mC(n)$. Lemma~\ref{lem:Hcharacters} holds for every such $V$, with $H$ replaced by $V$ and $\mS$ by $\mS_V$. Its proof also shows that, if $\vec b_1,\dots,\vec b_\ell$ is a basis of $V$, the map $\vec x\mapsto(\vec b_1^\top\vec x,\dots,\vec b_\ell^\top\vec x)$ from $\Ftwo^n$ to $\Ftwo^\ell$ is onto.
\end{remark}

\begin{corollary}\label{cor:effective}
Let $q,q'\in\{0,1,\dots,2^n-1\}$.
\begin{enumerate}[label=(\alph*),leftmargin=*]
\item If $\vec q\equiv_H\vec q\,'$, then $f_{q,c}=f_{q',c}$ on $\mS$ for every $c\in\mS$, and $\cT^{\ddagger_q}(\um{1},\um{2},\um{3})=\cT^{\ddagger_{q'}}(\um{1},\um{2},\um{3})$. Hence the $2^n$ conjugations give at most $|H|$ distinct principal 3D slices in the subspace $\mT(\um{1},\um{2},\um{3})$.
\item Let $c\in\mS$, and let $x_{r,m}$ be as in Theorem~\ref{thm:components}. Then $c\in\cM_n^{\ddagger_q}$ if and only if the $|H|$ sequences $(x_{r,m})_m$, $\vec r\in\cR_H$, are bounded.
\end{enumerate}
\end{corollary}

\begin{proof}
(a) By Lemma~\ref{lem:Hcharacters}(a), the conjugations $\ddagger_q$ and $\ddagger_{q'}$ agree on $\mS$. Hence $f_{q,c}=f_{q',c}$ on $\mS$ for every $c\in\mS$. If $c\in\mT(\um{1},\um{2},\um{3})$, the orbit of $0$ under $f_{q,c}$ stays in $\mS$ by Lemma~\ref{lem:dim}. Hence the orbits of $0$ under $f_{q,c}$ and $f_{q',c}$ are equal, and so are the two slices. The last statement follows from Lemma~\ref{lem:Hcharacters}(b).

(b) As in Theorem~\ref{thm:components}, $x_{r,m}=\varphi_r(\zeta_m)$ with $\zeta_m=f_{q,c}^m(0)$. Since $\mS$ is a $\ddagger_q$-stable subalgebra containing $c$, every $\zeta_m$ lies in $\mS$. By Lemma~\ref{lem:Hcharacters}(c), $\Vert\zeta_m\Vert_n^2=|H|^{-1}\sum_{\vec r\in\cR_H}|x_{r,m}|^2$ for every $m$. Hence the orbit of $0$ is bounded, that is, $c\in\cM_n^{\ddagger_q}$, if and only if the $|H|$ sequences $(x_{r,m})_m$, $\vec r\in\cR_H$, are bounded.
\end{proof}

This motivates the following classification of the slices, according to the action of $\ddagger_q$ on $\mS$.

\begin{definition}\label{def:types}
The slice $\cT^{\ddagger_q}(\um{1},\um{2},\um{3})$ is of
\begin{itemize}[leftmargin=*]
\item \emph{Mandelbrot type} if $\vec q\equiv_H\vec0$;
\item \emph{tricorn type} if $\vec q\equiv_H\vec1$ and $\vec q\not\equiv_H\vec0$;
\item \emph{coupled type} otherwise.
\end{itemize}
\end{definition}

By Lemma~\ref{lem:Hcharacters}(a), the slice is of Mandelbrot type when $\ddagger_q$ fixes $\mS$ pointwise, and of tricorn type when $\ddagger_q$ acts on $\mS$ as $\Lambda_n$ but not as the identity. The condition $\vec q\not\equiv_H\vec0$ only matters when $\vec1\in H^\perp$: then $\Lambda_n$ fixes $\mS$ pointwise, and the slice is of Mandelbrot type.

For $c\in\mS$, every iterate $\zeta_m=f^m_{q,c}(0)$ lies in $\mS$, so $x_{r,m}=\varphi_r(\zeta_m)$ and $c_r=\varphi_r(c)$ only depend on the coset of $\vec r$ modulo $H^\perp$, by Lemma~\ref{lem:Hcharacters}(a). Hence the recurrence \eqref{eq:componentdynamics} only involves $|H|$ components. For a slice of Mandelbrot type, $x_{r\oplus q,m}=x_{r,m}$, so the components follow $x\mapsto x^2+c_r$. For a slice of tricorn type, $x_{r\oplus q,m}=x_{r\oplus\vec1,m}=\conj{x_{r,m}}$ by Lemma~\ref{lem:characters}(a), so the components follow $x\mapsto\conj{x}^2+c_r$. For a slice of coupled type, the components form coupled pairs $(x_r,x_{r\oplus q})$ with parameters $(c_r,c_{r\oplus q})$, as in \eqref{eq:coupled}.

The canonical units of $\mS$, that is, the canonical units that belong to $\mS$, are the units $\ib{\vec d}$ with $\vec d\in H$. Since $(\ib{\vec d})^2=(-1)^{|\vec d|}=(-1)^{\vec1^\top\vec d}$, the unit $\ib{\vec d}$ is imaginary exactly when $\vec1^\top\vec d=1$. Hence $\vec1\in H^\perp$ exactly when $\mS$ contains no imaginary unit.

\begin{lemma}\label{lem:hypcomplex}
\begin{enumerate}[label=(\alph*),leftmargin=*]
\item If $\vec1\in H^\perp$, then every character $\varphi_r$ takes real values on $\mS$, and the map $\zeta\mapsto(\varphi_r(\zeta))_{\vec r\in\cR_H}$ is a real-algebra isomorphism from $\mS$ onto $\mR^{|H|}$, with componentwise operations.
\item If $\vec1\notin H^\perp$, then the $|H|$ restrictions $\varphi_r|_{\mS}$, $\vec r\in\cR_H$, form $|H|/2$ pairs of complex conjugate maps. Keeping one restriction from each pair gives a real-algebra isomorphism from $\mS$ onto $\mC^{|H|/2}$, with componentwise operations.
\end{enumerate}
\end{lemma}

\begin{proof}
(a) If $\vec1\in H^\perp$, then $\vec r\equiv_H\vec r\oplus\vec1$ for every $\vec r$. By Lemma~\ref{lem:Hcharacters}(a) and Lemma~\ref{lem:characters}(a), $\varphi_r$ and $\varphi_{r\oplus\vec1}=\conj{\varphi_r}$ agree on $\mS$, so $\varphi_r$ takes real values on $\mS$. By Lemma~\ref{lem:Hcharacters}(c), the map $\zeta\mapsto(\varphi_r(\zeta))_{\vec r\in\cR_H}$ is an injective real-algebra homomorphism from $\mS$ into $\mR^{|H|}$. Since $\dim\mS=|H|$ by Lemma~\ref{lem:dim}, it is an isomorphism.

(b) If $\vec1\notin H^\perp$, then $\vec r$ and $\vec r\oplus\vec1$ lie in different cosets of $H^\perp$. Hence the $|H|$ distinct restrictions of Lemma~\ref{lem:Hcharacters}(b) come in $|H|/2$ pairs $\{\varphi_r|_{\mS},\varphi_{r\oplus\vec1}|_{\mS}\}$, and the two restrictions in a pair are complex conjugate by Lemma~\ref{lem:characters}(a). Keeping one restriction from each pair gives a real-algebra homomorphism from $\mS$ into $\mC^{|H|/2}$. It is injective by Lemma~\ref{lem:Hcharacters}(c), because the other restrictions are the complex conjugates of the ones we keep. Since both spaces have real dimension $|H|$, it is an isomorphism.
\end{proof}

We call $\mS$ \emph{hyperbolic} in case (a) and \emph{complex} in case (b). If $\mS$ is hyperbolic and $c\in\mS$, all the components $x_{r,m}$ of the orbit of $0$ are real.

\subsection{Dynamical equivalence}

The following definition adapts Definition~5 of \cite{BrouilletteRochon2019} and the equivalence relation of \cite{CharlesParise2026} to the Mandelbar maps $f_{q,c}$. By Lemma~\ref{lem:dim}, the spaces of iterates are the algebras $\mS(\um{1},\um{2},\um{3})$.

\begin{definition}\label{def:equivalence}
Let $\cT_1=\cT^{\ddagger_q}(\um{1},\um{2},\um{3})\subseteq\mM\mC(n)$ and $\cT_2=\cT^{\ddagger_{q'}}(\vm{1},\vm{2},\vm{3})\subseteq\mM\mC(n')$, and let $\mS=\mS(\um{1},\um{2},\um{3})$ and $\mS'=\mS(\vm{1},\vm{2},\vm{3})$. We write $\cT_1\sim\cT_2$ if there is a real-linear bijection $\Psi:\mS\to\mS'$ such that $\Psi(\mT(\um{1},\um{2},\um{3}))=\mT(\vm{1},\vm{2},\vm{3})$ and
\[
\Psi\circ f_{q,c}=f_{q',\Psi(c)}\circ\Psi\quad\text{on }\mS,\ \text{for every }c\in\mT(\um{1},\um{2},\um{3}).
\]
\end{definition}

Equivalently, one may ask that for every $c\in\mT(\um{1},\um{2},\um{3})$ there is $c'\in\mT(\vm{1},\vm{2},\vm{3})$ with $\Psi\circ f_{q,c}=f_{q',c'}\circ\Psi$ on $\mS$. Evaluating at $0$ then forces $c'=\Psi(c)$, so $\Psi$ maps $\mT(\um{1},\um{2},\um{3})$ into, hence onto, $\mT(\vm{1},\vm{2},\vm{3})$.

We say that a map $\Psi$ as in Definition~\ref{def:equivalence} \emph{realizes} the equivalence $\cT_1\sim\cT_2$. As in \cite[Theorem~3]{BrouilletteRochon2019} and \cite{CharlesParise2026}, the relation $\sim$ is an equivalence relation. Indeed, the identity of $\mS$ realizes $\cT_1\sim\cT_1$. If $\Psi$ realizes $\cT_1\sim\cT_2$, then $\Psi^{-1}$ realizes $\cT_2\sim\cT_1$, as we see by composing the relation in Definition~\ref{def:equivalence} with $\Psi^{-1}$ on both sides. If, moreover, $\Psi'$ realizes $\cT_2\sim\cT_3$, then $\Psi'\circ\Psi$ realizes $\cT_1\sim\cT_3$, since $\Psi$ maps $\mT(\um{1},\um{2},\um{3})$ onto $\mT(\vm{1},\vm{2},\vm{3})$. A map $\Psi$ that realizes $\cT_1\sim\cT_2$ also sends $\cT_1$ onto $\cT_2$. Indeed, by induction on $m$, $\Psi(f^m_{q,c}(0))=f^m_{q',\Psi(c)}(0)$ for all $m$ and all $c\in\mT(\um{1},\um{2},\um{3})$, and the linear maps $\Psi$ and $\Psi^{-1}$ between finite-dimensional spaces map bounded sets to bounded sets. Hence $c\in\cT_1$ if and only if $\Psi(c)\in\cT_2$.

When $\vec q\equiv_H\vec q\,'$, we have $f_{q,c}=f_{q',c}$ on $\mS(\um{1},\um{2},\um{3})$ for every $c\in\mT(\um{1},\um{2},\um{3})$, by Corollary~\ref{cor:effective}(a). Hence the identity of $\mS(\um{1},\um{2},\um{3})$ realizes $\cT^{\ddagger_q}(\um{1},\um{2},\um{3})\sim\cT^{\ddagger_{q'}}(\um{1},\um{2},\um{3})$: equal restrictions of the conjugations give equivalent slices, and not only equal point sets. In general, every map $\Psi$ that realizes $\cT_1\sim\cT_2$ satisfies $\Psi\circ f_{q,0}=f_{q',0}\circ\Psi$ (take $c=0$ in Definition~\ref{def:equivalence}). The next theorem describes all the real-linear bijections $\Psi:\mS\to\mS'$ with this property. The condition $\Psi(\mT(\um{1},\um{2},\um{3}))=\mT(\vm{1},\vm{2},\vm{3})$ is not needed there; it is used in Theorem~\ref{thm:rigidity}.

\begin{theorem}\label{thm:structure}
Let $\mS=\mS(\um{1},\um{2},\um{3})\subseteq\mM\mC(n)$ and $\mS'=\mS(\vm{1},\vm{2},\vm{3})\subseteq\mM\mC(n')$, let $q\in\{0,\dots,2^n-1\}$ and $q'\in\{0,\dots,2^{n'}-1\}$, and let $\Psi:\mS\to\mS'$ be a real-linear bijection. The following are equivalent.
\begin{enumerate}[label=(\roman*),leftmargin=*]
\item $\Psi\circ f_{q,c}=f_{q',\Psi(c)}\circ\Psi$ on $\mS$ for every $c\in\mS$.
\item $\Psi\circ f_{q,0}=f_{q',0}\circ\Psi$.
\item There are a real-algebra isomorphism $L:\mS\to\mS'$ with $L\circ\ddagger_q=\ddagger_{q'}\circ L$, and an element $\xi\in\mS'$ with $\xi^3=1$ and $\xi^{\ddagger_{q'}}=\xi^2$, such that $\Psi(\zeta)=\xi\,L(\zeta)$ for all $\zeta\in\mS$.
\end{enumerate}
If these conditions hold, then $\Psi$ is an isometry.
\end{theorem}

\begin{proof}
(i)$\Rightarrow$(ii): take $c=0$. (ii)$\Rightarrow$(i): by linearity, $\Psi(f_{q,0}(\zeta)+c)=f_{q',0}(\Psi\zeta)+\Psi(c)$.

(iii)$\Rightarrow$(ii): since $L$ is multiplicative and intertwines the conjugations,
\[
f_{q',0}(\xi L\zeta)=(\xi^{\ddagger_{q'}})^2\,\big(L(\zeta)^{\ddagger_{q'}}\big)^2=\xi^4\,L\big((\zeta^{\ddagger_q})^2\big)=\xi\,L(f_{q,0}(\zeta)).
\]

(ii)$\Rightarrow$(iii): recall that $\ddagger_q$ is a real-algebra automorphism of $\mM\mC(n)$ with $\ddagger_q\circ\ddagger_q=\mathrm{id}$, and that it maps $\mS$ onto itself by \eqref{eq:onS}. The same holds for $\ddagger_{q'}$ and $\mS'$. Condition (ii) reads $\Psi\big((\zeta^{\ddagger_q})^2\big)=\big((\Psi\zeta)^{\ddagger_{q'}}\big)^2$ for $\zeta\in\mS$. Replacing $\zeta$ by $\zeta+\eta$ and expanding both squares, we get, since $\Psi$ is linear,
\begin{equation}\label{eq:polar}
\Psi(\zeta^{\ddagger_q}\eta^{\ddagger_q})=(\Psi\zeta)^{\ddagger_{q'}}(\Psi\eta)^{\ddagger_{q'}}\qquad(\zeta,\eta\in\mS).
\end{equation}
Let $\xi=\Psi(1)$. Taking $\eta=1$ in \eqref{eq:polar} gives
\begin{equation}\label{eq:polarone}
\Psi(\zeta^{\ddagger_q})=\xi^{\ddagger_{q'}}(\Psi\zeta)^{\ddagger_{q'}}\qquad(\zeta\in\mS).
\end{equation}
Since $\Psi$ and $\ddagger_q$ are bijective, the left side of \eqref{eq:polarone} takes every value in $\mS'$. In particular, $1=\xi^{\ddagger_{q'}}(\Psi\zeta)^{\ddagger_{q'}}$ for some $\zeta\in\mS$. Hence $\xi^{\ddagger_{q'}}$ is invertible, and so is $\xi=(\xi^{\ddagger_{q'}})^{\ddagger_{q'}}$. Taking $\zeta=1$ in \eqref{eq:polarone} gives $\xi=(\xi^{\ddagger_{q'}})^2$. Applying $\ddagger_{q'}$ gives $\xi^{\ddagger_{q'}}=\xi^2$. Hence $\xi=\xi^4$, and $\xi^3=1$ because $\xi$ is invertible.

Now let $L=\xi^2\Psi$, so that $\Psi=\xi L$. Since $(\xi^{\ddagger_{q'}})^{-1}=\xi^{-2}=\xi$, \eqref{eq:polarone} gives $(\Psi\zeta)^{\ddagger_{q'}}=\xi\,\Psi(\zeta^{\ddagger_q})$. Substituting this in \eqref{eq:polar} gives $\Psi(\zeta^{\ddagger_q}\eta^{\ddagger_q})=\xi^2\,\Psi(\zeta^{\ddagger_q})\,\Psi(\eta^{\ddagger_q})$. Replacing $\zeta$ and $\eta$ by $\zeta^{\ddagger_q}$ and $\eta^{\ddagger_q}$, we get $\Psi(\zeta\eta)=\xi^2\,\Psi(\zeta)\Psi(\eta)$ for all $\zeta,\eta\in\mS$. Multiplying by $\xi^2$ gives $L(\zeta\eta)=L(\zeta)L(\eta)$. Moreover $L(1)=\xi^3=1$, and $L$ is bijective, so $L$ is a real-algebra isomorphism. Finally, the relation $(\Psi\zeta)^{\ddagger_{q'}}=\xi\,\Psi(\zeta^{\ddagger_q})$ reads $\xi^2\,L(\zeta)^{\ddagger_{q'}}=\xi^2\,L(\zeta^{\ddagger_q})$. Since $\xi$ is invertible, $L\circ\ddagger_q=\ddagger_{q'}\circ L$.

It remains to prove that, under these conditions, the map $\Psi$ is an isometry. We may assume (iii). Let $H'\subseteq\Ftwo^{n'}$ be defined from $\vm{1},\vm{2},\vm{3}$ as $H$ is from $\um{1},\um{2},\um{3}$, let $\cR_{H'}$ be as in Lemma~\ref{lem:Hcharacters} for $H'$, and let $\varphi'_{r'}$, $\vec r\,'\in\Ftwo^{n'}$, be the characters of $\mM\mC(n')$. By Lemma~\ref{lem:Hcharacters}(a), (b) and (d), the real-algebra homomorphisms from $\mS$ to $\mC$ are exactly the $|H|$ distinct restrictions $\varphi_r|_{\mS}$ with $\vec r\in\cR_H$, and those from $\mS'$ to $\mC$ are exactly the $|H'|$ distinct restrictions $\varphi'_{r'}|_{\mS'}$ with $\vec r\,'\in\cR_{H'}$. Since $L:\mS\to\mS'$ is a real-algebra isomorphism, the map $\chi\mapsto\chi\circ L$ is a bijection from the second set of homomorphisms onto the first one, with inverse $\chi\mapsto\chi\circ L^{-1}$. Hence $|H'|=|H|$, and there is a bijection $\theta:\cR_{H'}\to\cR_H$ such that $\varphi'_{r'}\circ L=\varphi_{\theta(r')}$ on $\mS$ for every $\vec r\,'\in\cR_{H'}$. Moreover $|\varphi'_{r'}(\xi)|=1$, because $\varphi'_{r'}(\xi)^3=\varphi'_{r'}(\xi^3)=1$. Since $\Psi=\xi L$, Lemma~\ref{lem:Hcharacters}(c) in $\mS'$ and in $\mS$ gives
\[
|H|\,\Vert\Psi\zeta\Vert_{n'}^2=\sum_{\vec r\,'\in\cR_{H'}}|\varphi'_{r'}(\xi)|^2\,|\varphi_{\theta(r')}(\zeta)|^2=\sum_{\vec r\in\cR_H}|\varphi_r(\zeta)|^2=|H|\,\Vert\zeta\Vert_n^2 .
\]
\end{proof}

\begin{remark}\label{rem:structure}
(1) Suppose that $\ddagger_{q'}$ acts as the identity on $\mS'$. Then $\xi^{\ddagger_{q'}}=\xi$, so the condition $\xi^{\ddagger_{q'}}=\xi^2$ gives $\xi=\xi^2$, hence $\xi=1$ since $\xi$ is invertible. Moreover $L\circ\ddagger_q=\ddagger_{q'}\circ L=L$, so such maps exist only if $\ddagger_q$ also acts as the identity on $\mS$. If both $\ddagger_q$ and $\ddagger_{q'}$ act as the identity, the maps of Theorem~\ref{thm:structure} are exactly the real-algebra isomorphisms from $\mS$ onto $\mS'$; cf. \cite[Lemma~4]{BrouilletteRochon2019}.
(2) The computation (iii)$\Rightarrow$(ii) does not use the subspace $\mT$ and holds in $\mM\mC(n)$ itself. Hence $\cM_n^{\ddagger_q}$ is invariant under $\zeta\mapsto\xi\zeta$ whenever $\xi\in\mM\mC(n)$ satisfies $\xi^3=1$ and $\xi^{\ddagger_q}=\xi^2$. For $n=1$ and $q=1$ these are the three cube roots of unity, and we recover the three-fold rotational symmetry of the tricorn.
\end{remark}

For principal 3D slices the cube roots of unity disappear, and only signs remain. We write $\mu_2=\{-1,1\}$ for the group of real signs.

\begin{theorem}\label{thm:rigidity}
Let $\Psi$ realize $\cT^{\ddagger_q}(\um{1},\um{2},\um{3})\sim\cT^{\ddagger_{q'}}(\vm{1},\vm{2},\vm{3})$. Then $\Psi$ is a real-algebra isomorphism $\mS(\um{1},\um{2},\um{3})\to\mS(\vm{1},\vm{2},\vm{3})$ intertwining $\ddagger_q$ and $\ddagger_{q'}$. Moreover there are a permutation $\pi$ of $\{1,2,3\}$ and signs $\nu_k\in\mu_2$ such that $\Psi(\um{k})=\nu_k\vm{\pi(k)}$ for $k=1,2,3$.
\end{theorem}

\begin{proof}
Write $\Psi=\xi L$ as in Theorem~\ref{thm:structure}. Since $\Psi$ is an isometry, there is a real orthogonal $3\times3$ matrix $O$ with $\Psi(\sum_kt_k\um{k})=\sum_k(Ot)_k\vm{k}$, that is, $\Psi(\um{k})=\sum_jO_{jk}\vm{j}$. Since $L$ is a real-algebra homomorphism and $\ums{k}\in\mu_2$, we have $\Psi(\um{k})^2=\xi^2L(\ums{k})=\xi^2\,\ums{k}$. Summing over $k$ and using that $OO^{\mathsf T}$ is the identity matrix, we get
\[
\xi^2\sum_{k=1}^3\ums{k}=\sum_{k=1}^3\Psi(\um{k})^2=\sum_{j,l=1}^3(OO^{\mathsf T})_{jl}\,\vm{j}\vm{l}=\sum_{j=1}^3\vms{j} .
\]
The sums $\sum_k\ums{k}$ and $\sum_j\vms{j}$ are sums of three numbers $\pm1$, hence odd integers. So $\xi^2$ is a real number. Since $(\xi^2)^3=1$, we get $\xi^2=1$, and then $\xi=\xi^3\xi^{-2}=1$. Thus $\Psi=L$.

Now $L(\um{k})=\sum_jO_{jk}\vm{j}$ and $L(\um{k})^2=\ums{k}\in\mu_2$. Expanding,
\[
\sum_jO_{jk}^2\vms{j}+2\sum_{j<l}O_{jk}O_{lk}\vm{j}\vm{l}=\ums{k} .
\]
Write $\vm{j}=\ib{\vec b_j}$. By \eqref{eq:unitproduct}, $\vm{j}\vm{l}=\pm\ib{\vec b_j\oplus\vec b_l}$. Since $\vec b_1,\vec b_2,\vec b_3$ are distinct, the vectors $\vec0$, $\vec b_1\oplus\vec b_2$, $\vec b_1\oplus\vec b_3$ and $\vec b_2\oplus\vec b_3$ are distinct. Hence $1$, $\vm{1}\vm{2}$, $\vm{1}\vm{3}$ and $\vm{2}\vm{3}$ are, up to sign, four distinct canonical units, so they are linearly independent. The identity above then forces $O_{jk}O_{lk}=0$ for $j\neq l$. Thus each column of $O$ has at most one nonzero entry, that is, each $\Psi(\um{k})$ is a multiple of a single $\vm{j}$. Since $O$ is orthogonal, its columns have length $1$, so this entry is $\pm1$. Hence $\Psi(\um{k})=\nu_k\vm{\pi(k)}$ for some $\pi(k)\in\{1,2,3\}$ and $\nu_k\in\mu_2$. Finally, two distinct columns of $O$ are orthogonal, so $\pi(k)\neq\pi(k')$ for $k\neq k'$, and $\pi$ is a permutation of $\{1,2,3\}$.
\end{proof}

\section{Classification of the principal 3D slices}\label{sec:classification}

By Theorem~\ref{thm:rigidity}, a map that realizes an equivalence between two principal 3D slices is a real-algebra isomorphism that maps the units of the first slice to those of the second one, up to sign and order, and intertwines the conjugations. Such a map preserves the family of the subspace (Definition~\ref{def:family}). It also preserves the number of imaginary units and the number of hyperbolic units whose sign is changed by the conjugation. Theorem~\ref{thm:criterion} shows that these data determine the class of a slice, and counting them proves Theorem~\ref{thm:all}.

\subsection{Nine families of principal subspaces}

We say that three distinct units $\um{1},\um{2},\um{3}$ are \emph{dependent} if $\um{1}\um{2}\um{3}=\pm1$. This specific relation should not be confused with the linear dependence of their binary vectors: for instance, the vectors of $1$, $\im{1}$ and $\im{2}$ are linearly dependent, but these units are not dependent.

\begin{definition}\label{def:family}
Two principal 3D subspaces $\mT(\um{1},\um{2},\um{3})$ and $\mT(\vm{1},\vm{2},\vm{3})$, possibly of different orders, belong to the same \emph{family} if the following three conditions hold:
\begin{enumerate}[label=(\alph*),leftmargin=*]
\item $1$ is one of the units $\um{k}$ if and only if it is one of the units $\vm{k}$;
\item the units $\um{k}$ are dependent if and only if the units $\vm{k}$ are dependent;
\item the same number of units is imaginary among $\um{1},\um{2},\um{3}$ and among $\vm{1},\vm{2},\vm{3}$.
\end{enumerate}
\end{definition}

This is an equivalence relation on the principal 3D subspaces, and we call its classes the \emph{families}. Write $\um{k}=\ib{\vec a_k}$. By \eqref{eq:unitproduct}, the units are dependent exactly when $\vec a_3=\vec a_1\oplus\vec a_2$. Then none of them is $1$, since the vectors $\vec a_k$ are distinct, and the number of imaginary units is even, since $|\vec a_3|\equiv|\vec a_1|+|\vec a_2|\pmod2$. If $1$ is one of the units, the two other units are imaginary or hyperbolic, which gives three families. Dependent units give two families, with two or no imaginary units. In the remaining case, the vectors $\vec a_k$ are linearly independent, and $0$, $1$, $2$ or $3$ units are imaginary. Hence, across all orders $n\geq2$, there are exactly nine families. Table~\ref{tab:families} gives a representative of each family, taken in the smallest order in which the family occurs, and the number of its subspaces in $\mM\mC(n)$, where $I=2^{n-1}$ and $J=2^{n-1}-1$ are the numbers of imaginary and hyperbolic units of $\mM\mC(n)$. These counts are elementary, and a family occurs in $\mM\mC(n)$ exactly when its count is positive.

\begin{table}[ht]
\caption{The nine families of principal 3D subspaces of $\mM\mC(n)$: their name, whether $1$ is a unit, whether the units are dependent, the number of imaginary units, a representative subspace, taken in the smallest order in which the family occurs, the number of subspaces of the family in $\mM\mC(n)$ (with $I=2^{n-1}$ and $J=2^{n-1}-1$), and this number for $n=3$.}\label{tab:families}
\small
\renewcommand{\arraystretch}{1.35}
\begin{tabular}{ccccccc}
\toprule
Family & $1\in\{\um{k}\}$ & Dep. & Imag. & Representative & Number & $n=3$\\
\midrule
$\mathrm{1II}$ & yes & no & 2 & $\mT(1,\im{1},\im{2})$ & $\binom I2$ & 6\\
$\mathrm{1IH}$ & yes & no & 1 & $\mT(1,\im{1},\jm{1})$ & $IJ$ & 12\\
$\mathrm{1HH}$ & yes & no & 0 & $\mT(1,\jm{1},\jm{2})$ & $\binom J2$ & 3\\
$\mathrm{IIH}^*$ & no & yes & 2 & $\mT(\im{1},\im{2},\jm{1})$ & $\binom I2$ & 6\\
$\mathrm{HHH}^*$ & no & yes & 0 & $\mT(\jm{1},\jm{2},\jm{3})$ & $J(J-1)/6$ & 1\\
$\mathrm{III}$ & no & no & 3 & $\mT(\im{1},\im{2},\im{3})$ & $\binom I3$ & 4\\
$\mathrm{IIH}$ & no & no & 2 & $\mT(\im{1},\im{2},\jm{2})$ & $\binom I2(J-1)$ & 12\\
$\mathrm{IHH}$ & no & no & 1 & $\mT(\im{1},\jm{1},\jm{2})$ & $I\binom J2$ & 12\\
$\mathrm{HHH}$ & no & no & 0 & $\mT(\im{1}\im{2},\im{1}\im{3},\im{1}\im{4})$ & $\binom J3-\frac{J(J-1)}{6}$ & 0\\
\bottomrule
\end{tabular}
\end{table}

The name of a family lists the kind of each of its three units: the symbol $1$ stands for the unit $1$, the letter $\mathrm{I}$ for an imaginary unit and the letter $\mathrm{H}$ for a hyperbolic unit. A star indicates that the units are dependent. For instance, $\mT(\im{1},\im{2},\jm{1})$ belongs to the family $\mathrm{IIH}^*$, since $\im{1}$ and $\im{2}$ are imaginary, $\jm{1}=\im{1}\im{2}$ is hyperbolic, and $\im{1}\im{2}\jm{1}=1$. Thus the name of a family records the three data of Definition~\ref{def:family}, and the first column of Table~\ref{tab:families} gives the names of the nine families. For the identity conjugation, the first eight families correspond to the eight tricomplex slices of \cite{BrouilletteRochon2019,VallieresRochon2022}. In the order of Table~\ref{tab:families}, these slices are the Tetrabrot \cite{Rochon2000}, Arrowheadbrot, Airbrot, Mousebrot, Firebrot, Metabrot, Turtlebrot and Hourglassbrot. The family $\mathrm{HHH}$ only occurs for $n\geq4$, as Table~\ref{tab:families} shows. The slice $\cT^{\ddagger_0}(\im{1}\im{2},\im{1}\im{3},\im{1}\im{4})$ of this family is the regular octahedron of \cite[Lemma~5]{BrouilletteRochon2019}.

\subsection{A complete invariant}

By \eqref{eq:onS}, the conjugation $\ddagger_q$ multiplies each unit $\um{k}=\ib{\vec a_k}$ of $\mT(\um{1},\um{2},\um{3})$ by the sign $\sigma_k=(-1)^{\vec q^\top\vec a_k}$, that is, $\um{k}^{\ddagger_q}=\sigma_k\um{k}$. We say that $\ddagger_q$ \emph{negates} $\um{k}$ if $\sigma_k=-1$, and that it \emph{fixes} $\um{k}$ if $\sigma_k=1$. The unit $1$ is always fixed. In the terminology of \cite{DPV2022}, $(\ddagger_q,\um{k})$ is an elliptic-admissible pair exactly when $\um{k}$ is imaginary and negated by $\ddagger_q$, since this means that $\ums{k}=-1$ and $\um{k}^{\ddagger_q}=-\um{k}$. The type of the slice $\cT^{\ddagger_q}(\um{1},\um{2},\um{3})$ (Definition~\ref{def:types}) can be read on its units. Indeed, with $H:=\spn\{\vec a_1,\vec a_2,\vec a_3\}\subseteq\Ftwo^n$, we have $\vec q\in H^\perp$ exactly when $\sigma_1=\sigma_2=\sigma_3=1$, so the slice is of Mandelbrot type when $\ddagger_q$ fixes its three units. As noted after Definition~\ref{def:types}, the slice is of tricorn type when $\ddagger_q$ acts on $\mS(\um{1},\um{2},\um{3})$ as $\Lambda_n$ but not as the identity; since $\Lambda_n$ negates the generators $\im{1},\dots,\im{n}$, this means that $\ddagger_q$ negates every imaginary unit $\um{k}$ and fixes every hyperbolic unit $\um{k}$, and that at least one $\um{k}$ is imaginary.

To construct equivalences, we use the following lemma. For a subspace $H$ of $\Ftwo^n$, the subalgebra $\mS_H$ of $\mM\mC(n)$ is defined in Remark~\ref{rem:subspaces}. For a principal subspace, $\mS(\um{1},\um{2},\um{3})=\mS_H$, where $H$ is spanned by the binary vectors $\vec a_1,\vec a_2,\vec a_3$ of the units $\um{k}=\ib{\vec a_k}$.

\begin{lemma}\label{lem:construction}
Let $H\subseteq\Ftwo^n$ and $H'\subseteq\Ftwo^{n'}$ be subspaces, and let $h:H\to H'$ be a linear isomorphism with $|h(\vec d)|\equiv|\vec d|\pmod2$ for all $\vec d\in H$. There is a real-algebra isomorphism $L:\mS_H\to\mS_{H'}$ with $L(\ib{\vec d})=\pm\ib{h(\vec d)}$ for all $\vec d\in H$. Moreover, for every $\vec q\in\Ftwo^n$ there is $\vec q\,'\in\Ftwo^{n'}$ with $L\circ\ddagger_q=\ddagger_{q'}\circ L$ on $\mS_H$.
\end{lemma}

\begin{proof}
Let $\vec b_1,\dots,\vec b_\ell$ be a basis of $H$. Each $\vec d\in H$ is a linear combination of $\vec b_1,\dots,\vec b_\ell$ with coefficients in $\Ftwo=\{0,1\}$. Hence $\vec d$ is the sum, in $\Ftwo^n$, of the vectors $\vec b_j$ with $j\in A$, where $A\subseteq\{1,\dots,\ell\}$ is the set of indices with coefficient $1$; this set is unique since the $\vec b_j$ form a basis. Put $m_A=\prod_{j\in A}\ib{\vec b_j}$, with $m_\emptyset=1$. By \eqref{eq:unitproduct}, $m_A=\pm\ib{\vec d}$. The units $\ib{\vec d}$, $\vec d\in H$, form a basis of $\mS_H$, so the $2^\ell$ products $m_A$ also form a basis of $\mS_H$. Since $h(\vec b_1),\dots,h(\vec b_\ell)$ is a basis of $H'$, the products $m'_A=\prod_{j\in A}\ib{h(\vec b_j)}$, with $m'_\emptyset=1$, form a basis of $\mS_{H'}$, and $m'_A=\pm\ib{h(\vec d)}$. Let $L:\mS_H\to\mS_{H'}$ be the linear bijection with $L(m_A)=m'_A$ for every $A$. Then $L(\ib{\vec d})=\pm\ib{h(\vec d)}$ for all $\vec d\in H$, and $L(1)=1$. It remains to show that $L$ is multiplicative. Let $A,B\subseteq\{1,\dots,\ell\}$, and let $A\triangle B$ be the set of indices that belong to exactly one of $A$ and $B$. Since the units commute and $(\ib{\vec b_j})^2=(-1)^{|\vec b_j|}$,
\[
m_Am_B=(-1)^{\sum_{j\in A\cap B}|\vec b_j|}\,m_{A\triangle B}\qquad\text{and}\qquad m'_Am'_B=(-1)^{\sum_{j\in A\cap B}|h(\vec b_j)|}\,m'_{A\triangle B} .
\]
The two signs are equal, because $|h(\vec b_j)|\equiv|\vec b_j|\pmod2$ for every $j$. Hence $L(m_Am_B)=L(m_A)L(m_B)$ for all $A$ and $B$. Since the products $m_A$ form a basis of $\mS_H$, the map $L$ is multiplicative, and it is a real-algebra isomorphism.

By \eqref{eq:onS}, the conjugation $\ddagger_q$ acts on $\mS_H$ by $\ib{\vec d}\mapsto(-1)^{\vec q^\top\vec d}\ib{\vec d}$. Hence $L\circ\ddagger_q\circ L^{-1}$ acts on $\mS_{H'}$ by $\ib{\vec e}\mapsto(-1)^{\vec q^\top h^{-1}(\vec e)}\ib{\vec e}$. The linear form $\vec e\mapsto\vec q^\top h^{-1}(\vec e)$ on $H'$ extends to a linear form on $\Ftwo^{n'}$, which is of the form $\vec e\mapsto\vec q\,'^\top\vec e$. Thus $L\circ\ddagger_q\circ L^{-1}=\ddagger_{q'}$ on $\mS_{H'}$.
\end{proof}

\begin{theorem}\label{thm:criterion}
Let $\cT=\cT^{\ddagger_q}(\um{1},\um{2},\um{3})$ and $\cT'=\cT^{\ddagger_{q'}}(\vm{1},\vm{2},\vm{3})$ be principal 3D slices, possibly of different orders. Then $\cT\sim\cT'$ if and only if the subspaces $\mT(\um{1},\um{2},\um{3})$ and $\mT(\vm{1},\vm{2},\vm{3})$ belong to the same family, and $\ddagger_q$ negates as many imaginary units and as many hyperbolic units among $\um{1},\um{2},\um{3}$ as $\ddagger_{q'}$ among $\vm{1},\vm{2},\vm{3}$.
\end{theorem}

\begin{proof}
Let $\mS=\mS(\um{1},\um{2},\um{3})$ and $\mS'=\mS(\vm{1},\vm{2},\vm{3})$, and write $\um{k}^{\ddagger_q}=\sigma_k\um{k}$ and $\vm{k}^{\ddagger_{q'}}=\sigma'_k\vm{k}$.

Assume first that $\cT\sim\cT'$, and let $\Psi$ realize this equivalence. By Theorem~\ref{thm:rigidity}, $\Psi$ is a real-algebra isomorphism from $\mS$ onto $\mS'$ with $\Psi\circ\ddagger_q=\ddagger_{q'}\circ\Psi$, and there are a permutation $\pi$ of $\{1,2,3\}$ and signs $\nu_k\in\mu_2$ such that $\Psi(\um{k})=\nu_k\vm{\pi(k)}$ for $k=1,2,3$. Since $\Psi(1)=1$, the unit $\um{k}$ is equal to $1$ exactly when $\vm{\pi(k)}$ is. Since $\ums{k}=\pm1$, we get $\vm{\pi(k)}^2=\Psi(\um{k})^2=\Psi(\ums{k})=\ums{k}$. Hence $\um{k}$ and $\vm{\pi(k)}$ are both equal to $1$, both imaginary, or both hyperbolic. Moreover, $\sigma_k\nu_k\vm{\pi(k)}=\Psi(\um{k}^{\ddagger_q})=\Psi(\um{k})^{\ddagger_{q'}}=\nu_k\sigma'_{\pi(k)}\vm{\pi(k)}$, so $\sigma_k=\sigma'_{\pi(k)}$. Thus $\ddagger_q$ negates $\um{k}$ exactly when $\ddagger_{q'}$ negates $\vm{\pi(k)}$. Finally, $\Psi(\um{1}\um{2}\um{3})=\nu_1\nu_2\nu_3\vm{1}\vm{2}\vm{3}$, so the units of $\cT$ are dependent exactly when those of $\cT'$ are. This proves both conditions.

Conversely, assume that both conditions hold. Since the subspaces belong to the same family, $1$ is a unit of both or of neither, and they have the same number of imaginary units, hence also the same number of hyperbolic units. Thus there is a permutation $\pi$ of $\{1,2,3\}$ such that, for $k=1,2,3$, the units $\um{k}$ and $\vm{\pi(k)}$ are both equal to $1$, both imaginary, or both hyperbolic. Since $\ddagger_q$ and $\ddagger_{q'}$ negate as many imaginary units and as many hyperbolic units, we can choose $\pi$ so that, moreover, $\sigma_k=\sigma'_{\pi(k)}$ for $k=1,2,3$.

Write $\um{k}=\ib{\vec a_k}$ and $\vm{k}=\ib{\vec b_k}$. Let $H$ and $H'$ be the spans of the vectors $\vec a_1,\vec a_2,\vec a_3$ and $\vec b_1,\vec b_2,\vec b_3$, respectively, so that $\mS=\mS_H$ and $\mS'=\mS_{H'}$. We construct a linear isomorphism $h:H\to H'$ with $h(\vec a_k)=\vec b_{\pi(k)}$ for $k=1,2,3$. Since the subspaces belong to the same family, there are three cases.
\begin{itemize}[leftmargin=*]
\item $1$ is one of the units, say $\um{k_0}=1$. Then $\vm{\pi(k_0)}=1$, that is, $\vec a_{k_0}=\vec0$ and $\vec b_{\pi(k_0)}=\vec0$. The two other vectors $\vec a_k$ are distinct and nonzero, hence linearly independent, so they form a basis of $H$. Likewise, the two other vectors $\vec b_{\pi(k)}$ form a basis of $H'$.
\item The units are dependent. Then so are the units $\vm{k}$, that is, $\vec a_1\oplus\vec a_2\oplus\vec a_3=\vec0$ and $\vec b_1\oplus\vec b_2\oplus\vec b_3=\vec0$. Hence $\vec a_1,\vec a_2$ form a basis of $H$, the vectors $\vec b_{\pi(1)},\vec b_{\pi(2)}$ form a basis of $H'$, and $\vec a_3=\vec a_1\oplus\vec a_2$ and $\vec b_{\pi(3)}=\vec b_{\pi(1)}\oplus\vec b_{\pi(2)}$.
\item None of the units is $1$, and they are not dependent. The same holds for the units $\vm{k}$. By the proof of Lemma~\ref{lem:dim}, the vectors $\vec a_1,\vec a_2,\vec a_3$ form a basis of $H$, and $\vec b_1,\vec b_2,\vec b_3$ form a basis of $H'$.
\end{itemize}
In each case, let $h$ be the linear map that sends the vectors $\vec a_k$ of the chosen basis of $H$ to the vectors $\vec b_{\pi(k)}$. It maps a basis of $H$ onto a basis of $H'$, so it is an isomorphism, and the relations above give $h(\vec a_k)=\vec b_{\pi(k)}$ for $k=1,2,3$. Since $\um{k}$ and $\vm{\pi(k)}$ have the same square, $|\vec b_{\pi(k)}|\equiv|\vec a_k|\pmod2$. The parity $\vec d\mapsto|\vec d|\bmod2=\vec1^\top\vec d$ is linear, so $h$ preserves it on $H$. By Lemma~\ref{lem:construction}, there is a real-algebra isomorphism $L:\mS\to\mS'$ with $L(\um{k})=\nu_k\vm{\pi(k)}$ for some signs $\nu_k\in\mu_2$, $k=1,2,3$. In particular, $L$ maps $\mT(\um{1},\um{2},\um{3})$ onto $\mT(\vm{1},\vm{2},\vm{3})$. Moreover, $L(\um{k}^{\ddagger_q})=\sigma_k\nu_k\vm{\pi(k)}$ and $L(\um{k})^{\ddagger_{q'}}=\nu_k\sigma'_{\pi(k)}\vm{\pi(k)}$, and $\sigma_k=\sigma'_{\pi(k)}$ by the choice of $\pi$. Hence the algebra homomorphisms $L\circ\ddagger_q$ and $\ddagger_{q'}\circ L$ agree on the generators $\um{1},\um{2},\um{3}$ of $\mS$, so $L\circ\ddagger_q=\ddagger_{q'}\circ L$. By Theorem~\ref{thm:structure} with $\xi=1$, we have $L\circ f_{q,c}=f_{q',L(c)}\circ L$ for every $c\in\mS$. Since $L$ maps $\mT(\um{1},\um{2},\um{3})$ onto $\mT(\vm{1},\vm{2},\vm{3})$, it realizes $\cT\sim\cT'$.
\end{proof}

For the identity conjugation $\ddagger_0$, no unit is negated. Hence two slices of the multicomplex Mandelbrot sets are equivalent if and only if their subspaces belong to the same family.

We now have all the ingredients to prove Theorem~\ref{thm:all}.

\begin{proof}[Proof of Theorem~\ref{thm:all}]
Let $\cT^{\ddagger_q}(\um{1},\um{2},\um{3})$ be a principal 3D slice. We attach two pairs of integers to it.
\begin{itemize}[leftmargin=*]
\item The pair $(n_I,n_D)$: $n_I$ is the number of imaginary units and $n_D$ is the number of hyperbolic units among $\um{1},\um{2},\um{3}$. This pair does not depend on the conjugation $\ddagger_q$. It only depends on the family of the principal subspace $\mT(\um{1},\um{2},\um{3})$.
\item The pair $(x_I,x_D)$: $x_I$ is the number of imaginary units and $x_D$ is the number of hyperbolic units among $\um{1},\um{2},\um{3}$ whose sign is changed by the conjugation, that is, such that $\um{k}^{\ddagger_q}=-\um{k}$. This pair depends on $\ddagger_q$, and $0\leq x_I\leq n_I$ and $0\leq x_D\leq n_D$.
\end{itemize}
By Theorem~\ref{thm:criterion}, two principal 3D slices are equivalent if and only if their principal subspaces belong to the same family and they have the same pair $(x_I,x_D)$. Hence the classes of a given family correspond to the pairs $(x_I,x_D)$ that occur for the slices of this family. To count the classes, we determine these pairs in each family.

\emph{Step 1: the signs produced by the conjugations.} Fix a principal subspace $\mT(\um{1},\um{2},\um{3})$ of $\mM\mC(n)$, write $\um{k}=\ib{\vec a_k}$, and let $H$ be the span of $\vec a_1,\vec a_2,\vec a_3$. Recall that $\um{k}^{\ddagger_q}=\sigma_k\um{k}$ with $\sigma_k=(-1)^{\vec q^\top\vec a_k}$. The signs $\sigma_k$ are determined by $\vec q$, so we must find which signs occur. Prescribing $\sigma_k=(-1)^{\delta_k}$, with $\delta_k\in\Ftwo$, for some of the units amounts to solving the linear system $\vec q^\top\vec a_k=\delta_k$ in $\vec q\in\Ftwo^n$. If the vectors $\vec a_k$ involved are linearly independent, this system has a solution for every choice of the $\delta_k$, because its rows are linearly independent (see Remark~\ref{rem:subspaces}). There are three cases.
\begin{enumerate}[label=(\alph*),leftmargin=*]
\item $1$ is one of the units, say $\um{1}=1$. Then $\sigma_1=1$, the vectors $\vec a_2,\vec a_3$ form a basis of $H$, and $\sigma_2,\sigma_3$ can be prescribed freely.
\item The units are not dependent and $1$ is not one of them. Then $\vec a_1,\vec a_2,\vec a_3$ form a basis of $H$, and $\sigma_1,\sigma_2,\sigma_3$ can be prescribed freely.
\item The units are dependent, that is, $\vec a_3=\vec a_1\oplus\vec a_2$. Then none of the units is $1$: otherwise the two other vectors $\vec a_k$ would be equal. Hence $\vec a_1,\vec a_2$ form a basis of $H$, $\sigma_1,\sigma_2$ can be prescribed freely, and $\sigma_3=\sigma_1\sigma_2$. The sign patterns that occur are exactly those with an even number of negated units.
\end{enumerate}

\emph{Step 2: the number of classes in each family.} Fix a family of principal subspaces, and choose a principal subspace $\mT(\um{1},\um{2},\um{3})$ of some $\mM\mC(n)$ in this family. Let $(n_I,n_D)$ be its pair: $n_I$ and $n_D$ are the numbers of imaginary and of hyperbolic units among $\um{1},\um{2},\um{3}$. By Step 1, the pairs $(x_I,x_D)$ of the slices $\cT^{\ddagger_q}(\um{1},\um{2},\um{3})$, $\vec q\in\Ftwo^n$, only depend on $(n_I,n_D)$ and on the case (a), (b) or (c). Hence they are the same for all the subspaces of the family, and they correspond to the classes of the family. We now count these pairs in each of the three cases of Step 1.
\begin{enumerate}[label=(\alph*),leftmargin=*]
\item $1$ is one of the units. This case contains the first three families of Table~\ref{tab:families}. The unit $1$ is fixed by every conjugation. Since $\sigma_2,\sigma_3$ can be prescribed freely in Step 1, the conjugations can change the sign of any $x_I$ of the $n_I$ imaginary units and of any $x_D$ of the $n_D$ hyperbolic units. Hence every pair $(x_I,x_D)$ with $0\leq x_I\leq n_I$ and $0\leq x_D\leq n_D$ occurs, and the family contains $(n_I+1)(n_D+1)$ classes. Here $n_I+n_D=2$, so $(n_I,n_D)$ is $(2,0)$, $(1,1)$ or $(0,2)$, which gives $3$, $4$ and $3$ classes.
\item The units are not dependent and $1$ is not one of them. This case contains the last four families of Table~\ref{tab:families}. Since $\sigma_1,\sigma_2,\sigma_3$ can be prescribed freely, every pair $(x_I,x_D)$ with $0\leq x_I\leq n_I$ and $0\leq x_D\leq n_D$ occurs, and the family contains $(n_I+1)(n_D+1)$ classes. Here $n_I+n_D=3$, so $(n_I,n_D)$ is $(3,0)$, $(2,1)$, $(1,2)$ or $(0,3)$, which gives $4$, $6$, $6$ and $4$ classes.
\item The units are dependent. This case contains the fourth and fifth families of Table~\ref{tab:families}. By Step 1, none of the units is $1$. Moreover, $n_I$ is even, since $|\vec a_3|\equiv|\vec a_1|+|\vec a_2|\pmod2$. Hence $(n_I,n_D)$ is $(2,1)$ or $(0,3)$. Since the sign patterns that occur are those with an even number of negated units, the pairs $(x_I,x_D)$ that occur are those with $x_I+x_D$ even. They are $(0,0)$, $(1,1)$ and $(2,0)$ if $(n_I,n_D)=(2,1)$, and $(0,0)$ and $(0,2)$ if $(n_I,n_D)=(0,3)$. This gives $3$ and $2$ classes.
\end{enumerate}
This makes $10+20+5=35$ classes. They are listed in Table~\ref{tab:classes}.

\emph{Step 3: the classes met by the sets $\cM_n^{\ddagger_q}$.} By Step 2, the principal 3D slices of the Mandelbar sets $\cM_n^{\ddagger_q}$, $0\leq q<2^n$, meet all the classes of a family as soon as $\mM\mC(n)$ contains a principal subspace of this family, and they meet no other class.

For $n=2$, the units are $1$, $\im{1}$, $\im{2}$ and $\im{1}\im{2}$, so there are four principal subspaces: $\mT(1,\im{1},\im{2})$, $\mT(1,\im{1},\im{1}\im{2})$, $\mT(1,\im{2},\im{1}\im{2})$ and $\mT(\im{1},\im{2},\im{1}\im{2})$. The first one contains $1$ and has $(n_I,n_D)=(2,0)$. The next two contain $1$ and have $(n_I,n_D)=(1,1)$. The last one is dependent and has $(n_I,n_D)=(2,1)$. Hence the principal 3D slices of the sets $\cM_2^{\ddagger_q}$, $0\leq q\leq3$, meet $3+4+3=10$ classes, which proves part (1).

For $n=3$, the representatives of the first eight families in Table~\ref{tab:families} are principal subspaces of $\mM\mC(3)$. The ninth family consists of the subspaces spanned by three hyperbolic units whose product is not $\pm1$. It has no subspace in $\mM\mC(3)$, because the only hyperbolic units of $\mM\mC(3)$ are $\jm{1}$, $\jm{2}$ and $\jm{3}$, and they are dependent since $\jm{1}\jm{2}\jm{3}=-1$. Hence the principal 3D slices of the sets $\cM_3^{\ddagger_q}$, $0\leq q\leq7$, meet $35-4=31$ classes, which proves the first statement of part (2).

For $n\geq4$, the units of $\mM\mC(3)$ are also units of $\mM\mC(n)$, so the principal 3D slices of the sets $\cM_n^{\ddagger_q}$, $0\leq q<2^n$, meet the $31$ classes met by those of the sets $\cM_3^{\ddagger_q}$. Moreover, $\mT(\im{1}\im{2},\im{1}\im{3},\im{1}\im{4})$ is a principal subspace of $\mM\mC(n)$ in the ninth family, since its three units are hyperbolic and their product $-\im{1}\im{2}\im{3}\im{4}$ is not $\pm1$. Hence these slices meet all $35$ classes. All of them except the four classes of the ninth family are met by the principal 3D slices of the sets $\cM_3^{\ddagger_q}$, and these four classes are met by those of the sets $\cM_4^{\ddagger_q}$. This proves part (3).

\emph{Step 4: the classes met by the sets $\cM_3^{\ddagger_q}$ with $q\neq0$.} By Step 3, the principal 3D slices of the sets $\cM_3^{\ddagger_q}$, $0\leq q\leq7$, meet $31$ classes. We determine which of these classes contain a principal 3D slice $\cT^{\ddagger_q}(\um{1},\um{2},\um{3})$ of $\cM_3^{\ddagger_q}$ with $q\neq0$. Let $\cC$ be one of these $31$ classes, and choose a principal 3D slice $\cT^{\ddagger_{q_0}}(\um{1},\um{2},\um{3})$ of $\cM_3^{\ddagger_{q_0}}$ in $\cC$. As in Step 1, write $\um{k}=\ib{\vec a_k}$ and let $H\subseteq\Ftwo^3$ be the span of $\vec a_1,\vec a_2,\vec a_3$. By Lemma~\ref{lem:dim}, $|H|$ only depends on the family: $|H|=4$ if $1$ is one of the units or if the units are dependent, and $|H|=8$ otherwise.

If $|H|=4$, then $H^\perp$ has $2^3/4=2$ elements by Lemma~\ref{lem:Hcharacters}(b), so the coset $\vec q_0\oplus H^\perp$ contains a vector $\vec q\neq\vec0$. Since $\vec q\oplus\vec q_0\in H^\perp$, the conjugations $\ddagger_q$ and $\ddagger_{q_0}$ give the same signs $\sigma_k$. By Theorem~\ref{thm:criterion}, the slice $\cT^{\ddagger_q}(\um{1},\um{2},\um{3})$ also lies in $\cC$.

If $|H|=8$, then $H=\Ftwo^3$, hence $H^\perp=\{\vec0\}$. In that case, $\ddagger_q$ fixes $\um{1},\um{2},\um{3}$ if and only if $\vec q=\vec0$. Hence $\cC$ is met by a slice with $q\neq0$ if and only if the pair $(x_I,x_D)$ of its slices is not $(0,0)$, that is, if and only if the conjugation changes the sign of at least one unit in these slices. The classes with $|H|=8$ and $(x_I,x_D)=(0,0)$ among these $31$ classes are the classes of Mandelbrot type of the families $\mathrm{III}$, $\mathrm{IIH}$ and $\mathrm{IHH}$.

Therefore the principal 3D slices of the seven sets $\cM_3^{\ddagger_q}$ with $q\neq0$ meet exactly $31-3=28$ classes, which proves the second statement of part (2).
\end{proof}

\begin{table}[tbp]
\caption{The $35$ classes of principal 3D slices of the multicomplex Mandelbar sets. The conjugations are those of $\mM\mC(3)$, or of $\mM\mC(4)$ for the family $\mathrm{HHH}$, acting on the representative subspace of Table~\ref{tab:families}, with $q$ written in base ten; for instance $\ddagger_6=\dagger_2\circ\dagger_3$. Type: M = Mandelbrot, T = tricorn, C = coupled. Imag., Hyp.: numbers of imaginary and of hyperbolic units negated by these conjugations. $|\mathrm{Sym}|$: order of the group of dynamical self-equivalences (Proposition~\ref{prop:symmetries}). Pairs: number of the $448$ pairs (subspace, conjugation) of $\mM\mC(3)$ in the class, over all the subspaces of the family (none for $\mathrm{HHH}$).}\label{tab:classes}
\small
\renewcommand{\arraystretch}{0.9}
\begin{tabular}{clccccrr}
\toprule
No. & Family & Conjugations & Type & Imag. & Hyp. & $|\mathrm{Sym}|$ & Pairs\\
\midrule
1 & $\mathrm{1II}$ & $\ddagger_0,\ddagger_4$ & M & 0 & 0 & 8 & 12\\
2 & $\mathrm{1II}$ & $\ddagger_1,\ddagger_2,\ddagger_5,\ddagger_6$ & C & 1 & 0 & 4 & 24\\
3 & $\mathrm{1II}$ & $\ddagger_3,\ddagger_7$ & T & 2 & 0 & 8 & 12\\
\midrule
4 & $\mathrm{1IH}$ & $\ddagger_0,\ddagger_4$ & M & 0 & 0 & 4 & 24\\
5 & $\mathrm{1IH}$ & $\ddagger_1,\ddagger_5$ & C & 1 & 1 & 4 & 24\\
6 & $\mathrm{1IH}$ & $\ddagger_2,\ddagger_6$ & C & 0 & 1 & 4 & 24\\
7 & $\mathrm{1IH}$ & $\ddagger_3,\ddagger_7$ & T & 1 & 0 & 4 & 24\\
\midrule
8 & $\mathrm{IIH}^*$ & $\ddagger_0,\ddagger_4$ & M & 0 & 0 & 8 & 12\\
9 & $\mathrm{IIH}^*$ & $\ddagger_1,\ddagger_2,\ddagger_5,\ddagger_6$ & C & 1 & 1 & 4 & 24\\
10 & $\mathrm{IIH}^*$ & $\ddagger_3,\ddagger_7$ & T & 2 & 0 & 8 & 12\\
\midrule
11 & $\mathrm{IIH}$ & $\ddagger_0$ & M & 0 & 0 & 16 & 12\\
12 & $\mathrm{IIH}$ & $\ddagger_1,\ddagger_6$ & C & 1 & 1 & 8 & 24\\
13 & $\mathrm{IIH}$ & $\ddagger_2,\ddagger_5$ & C & 1 & 0 & 8 & 24\\
14 & $\mathrm{IIH}$ & $\ddagger_3$ & C & 2 & 1 & 16 & 12\\
15 & $\mathrm{IIH}$ & $\ddagger_4$ & C & 0 & 1 & 16 & 12\\
16 & $\mathrm{IIH}$ & $\ddagger_7$ & T & 2 & 0 & 16 & 12\\
\midrule
17 & $\mathrm{IHH}$ & $\ddagger_0$ & M & 0 & 0 & 16 & 12\\
18 & $\mathrm{IHH}$ & $\ddagger_1$ & C & 1 & 2 & 16 & 12\\
19 & $\mathrm{IHH}$ & $\ddagger_2,\ddagger_4$ & C & 0 & 1 & 8 & 24\\
20 & $\mathrm{IHH}$ & $\ddagger_3,\ddagger_5$ & C & 1 & 1 & 8 & 24\\
21 & $\mathrm{IHH}$ & $\ddagger_6$ & C & 0 & 2 & 16 & 12\\
22 & $\mathrm{IHH}$ & $\ddagger_7$ & T & 1 & 0 & 16 & 12\\
\midrule
23 & $\mathrm{III}$ & $\ddagger_0$ & M & 0 & 0 & 48 & 4\\
24 & $\mathrm{III}$ & $\ddagger_1,\ddagger_2,\ddagger_4$ & C & 1 & 0 & 16 & 12\\
25 & $\mathrm{III}$ & $\ddagger_3,\ddagger_5,\ddagger_6$ & C & 2 & 0 & 16 & 12\\
26 & $\mathrm{III}$ & $\ddagger_7$ & T & 3 & 0 & 48 & 4\\
\midrule
27 & $\mathrm{1HH}$ & $\ddagger_0,\ddagger_7$ & M & 0 & 0 & 8 & 6\\
28 & $\mathrm{1HH}$ & $\ddagger_1,\ddagger_6$ & C & 0 & 2 & 8 & 6\\
29 & $\mathrm{1HH}$ & $\ddagger_2,\ddagger_3,\ddagger_4,\ddagger_5$ & C & 0 & 1 & 4 & 12\\
\midrule
30 & $\mathrm{HHH}^*$ & $\ddagger_0,\ddagger_7$ & M & 0 & 0 & 24 & 2\\
31 & $\mathrm{HHH}^*$ & $\ddagger_1,\dots,\ddagger_6$ & C & 0 & 2 & 8 & 6\\
\midrule
32 & $\mathrm{HHH}$ & $\ddagger_0,\ddagger_{15}$ & M & 0 & 0 & 48 & --\\
33 & $\mathrm{HHH}$ & $\ddagger_1,\ddagger_{14}$ & C & 0 & 3 & 48 & --\\
34 & $\mathrm{HHH}$ & $\ddagger_2,\ddagger_4,\ddagger_7,\ddagger_8,\ddagger_{11},\ddagger_{13}$ & C & 0 & 1 & 16 & --\\
35 & $\mathrm{HHH}$ & $\ddagger_3,\ddagger_5,\ddagger_6,\ddagger_9,\ddagger_{10},\ddagger_{12}$ & C & 0 & 2 & 16 & --\\
\bottomrule
\end{tabular}
\end{table}

\begin{corollary}\label{cor:DEO}
The $28$ representative slices of \cite[Corollary~5]{DEO2026b} are pairwise dynamically inequivalent, and their grouping of the conjugations in \cite[Table~4]{DEO2026b} is exactly the partition into dynamical equivalence classes.
\end{corollary}

\begin{proof}
By Theorem~\ref{thm:all}(2), the $392$ pairs formed by a principal 3D subspace of $\mM\mC(3)$ and a conjugation $\ddagger_q$, $q\neq0$, fall into exactly $28$ classes. As noted in Section~\ref{sec:prelim}, the conjugation $\dagger_S$ of \cite{DEO2026b}, which changes the sign of the generators $\im{s}$ with $s\in S$, is $\ddagger_q$ with $q=\sum_{s\in S}2^{s-1}$. Thus $\dagger_1$, $\dagger_2$, $\dagger_{12}$, $\dagger_3$, $\dagger_{13}$, $\dagger_{23}$ and $\dagger_{123}$ are $\ddagger_1,\dots,\ddagger_7$. The representative subspaces of \cite[Table~3]{DEO2026b} are those of the eight families of Table~\ref{tab:families} other than $\mathrm{HHH}$. In the conjugation lists of Table~\ref{tab:classes}, delete $\ddagger_0$, and omit the classes 11, 17 and 23, which only contain $\ddagger_0$, and the classes 32--35 of the family $\mathrm{HHH}$. The remaining $28$ lists are exactly the $28$ groups of \cite[Table~4]{DEO2026b}, written with the conjugations $\ddagger_q$. Hence each group of \cite{DEO2026b} lies in a single class, and distinct groups lie in distinct classes. In particular, the $28$ representatives of \cite[Corollary~5]{DEO2026b}, one in each group, lie in distinct classes.
\end{proof}

\begin{remark}\label{rem:isometry}
Dynamical equivalence is finer than similarity of the point sets. Let $\cT=\cT^{\ddagger_q}(\um{1},\um{2},\um{3})$ be a slice of Mandelbrot type whose algebra $\mS$ is hyperbolic, and write $c=t_1\um{1}+t_2\um{2}+t_3\um{3}$. By Lemma~\ref{lem:hypcomplex}(a), the components of the orbit of $0$ are real and follow $x\mapsto x^2+c_r$, with $c_r=\varphi_r(c)$ real. Since the Mandelbrot set meets the real line in $[-2,1/4]$, the point $(t_1,t_2,t_3)$ lies in $\cT$ if and only if $\varphi_r(c)\in[-2,1/4]$ for every $\vec r$. For instance, the Airbrot $\cT^{\ddagger_0}(1,\jm{1},\jm{2})$ of class 27 is the regular octahedron $|t_1+7/8|+|t_2|+|t_3|\leq9/8$ \cite{GarantPelletierRochon2009}, and the slice $\cT^{\ddagger_0}(\im{1}\im{2},\im{1}\im{3},\im{1}\im{4})$ of class 32 is the regular octahedron $|t_1|+|t_2|+|t_3|\leq1/4$ \cite[Lemma~5]{BrouilletteRochon2019}. These two slices are similar, but they are neither isometric nor dynamically equivalent. In the same way, the coupled slice $\cT^{\ddagger_1}(\im{1}\im{2},\im{1}\im{3},\im{1}\im{4})$ of class 33 is the set of the points $(t_1,t_2,t_3)$ such that $(s,-s)\in\cB$ for every $s=\pm t_1\pm t_2\pm t_3$. Numerically, the real numbers $s$ with $(s,-s)\in\cB$ form an interval $[-s_0,s_0]$ with $s_0\approx0.6956$, so this slice looks like a third regular octahedron, $|t_1|+|t_2|+|t_3|\leq s_0$ (Figure~\ref{fig:octobrot}(b)). Our results do not decide whether two inequivalent slices can be isometric.
\end{remark}

A \emph{dynamical self-equivalence} of a principal 3D slice $\cT=\cT^{\ddagger_q}(\um{1},\um{2},\um{3})$ is a map that realizes $\cT\sim\cT$. These maps form a group under composition. By Theorem~\ref{thm:rigidity}, each of them acts on $\mT(\um{1},\um{2},\um{3})$ by a signed permutation matrix in the basis $\um{1},\um{2},\um{3}$. Thus they are the symmetries of $\cT$ that respect the dynamics. Let $\Pi$ be the group of the permutations $\pi$ of $\{1,2,3\}$ such that, for $k=1,2,3$, the units $\um{k}$ and $\um{\pi(k)}$ are both equal to $1$, both imaginary, or both hyperbolic, and $\ddagger_q$ negates both of them or neither. The proof of Theorem~\ref{thm:criterion} also determines the group of dynamical self-equivalences of $\cT$.

\begin{proposition}\label{prop:symmetries}
The dynamical self-equivalences of $\cT$ form a finite group of signed permutation matrices of order $|H|\cdot|\Pi|$. They all commute with $\ddagger_q$.
\end{proposition}

\begin{proof}
Let $G$ be the set of the dynamical self-equivalences of $\cT$. By Theorem~\ref{thm:rigidity}, every $L\in G$ is a real-algebra automorphism of $\mS$ with $L\circ\ddagger_q=\ddagger_q\circ L$, and $L(\um{k})=\nu_k\um{\pi_L(k)}$ for a permutation $\pi_L$ of $\{1,2,3\}$ and signs $\nu_k\in\mu_2$. Since $\um{1},\um{2},\um{3}$ generate the algebra $\mS$, an element of $G$ is determined by its restriction to $\mT(\um{1},\um{2},\um{3})$, that is, by its signed permutation matrix. Hence $G$ is a finite group of signed permutation matrices, and the map $L\mapsto\pi_L$ is a group homomorphism. Applied with $\cT'=\cT$, the first part of the proof of Theorem~\ref{thm:criterion} shows that $\pi_L\in\Pi$ for every $L\in G$, and its second part gives, for every $\pi\in\Pi$, an element $L\in G$ with $\pi_L=\pi$. Hence $L\mapsto\pi_L$ maps $G$ onto $\Pi$. Its kernel consists of the elements $L\in G$ that map each $\ib{\vec d}$, $\vec d\in H$, to $\pm\ib{\vec d}$. Such an automorphism is determined by these signs on a basis $\vec b_1,\dots,\vec b_\ell$ of $H$. Every choice of these signs is realized by the restriction to $\mS$ of a conjugation $\ddagger_r$, since $\vec x\mapsto(\vec b_1^\top\vec x,\dots,\vec b_\ell^\top\vec x)$ is onto (see Remark~\ref{rem:subspaces}). These restrictions belong to $G$: they are real-algebra automorphisms of $\mS$ that map $\mT(\um{1},\um{2},\um{3})$ onto itself and commute with $\ddagger_q$, so they realize $\cT\sim\cT$ by Theorem~\ref{thm:structure} with $\xi=1$. Hence the kernel has $2^\ell=|H|$ elements, and $G$ has $|H|\cdot|\Pi|$ elements. Every element of $G$ commutes with $\ddagger_q$.
\end{proof}

\subsection{Classes for a fixed conjugation}\label{subsec:fixed}

We now fix $n\geq2$ and $q$, and we determine the classes met by the principal 3D slices of the single set $\cM_n^{\ddagger_q}$. By Theorem~\ref{thm:criterion}, all the slices of a class have subspaces of the same family, and their conjugations negate the same numbers of imaginary and hyperbolic units. Hence they have the same type, as we saw before Lemma~\ref{lem:construction}. Their algebras $\mS$ have the same dimension, by Lemma~\ref{lem:dim}, and they are all hyperbolic or all complex, since $\mS(\um{1},\um{2},\um{3})$ is hyperbolic exactly when none of the units $\um{k}$ is imaginary. We may therefore speak of the family and the type of a class, and of the dimension of its algebras $\mS$, and say that the class is hyperbolic or complex. In Proposition~\ref{prop:fixed}, $\mS$ denotes the algebra of any slice of the class under consideration. Let $W_n=\{\vec d\in\Ftwo^n:\ |\vec d|\text{ is even}\}$. It is the kernel of the nonzero linear form $\vec d\mapsto\vec1^\top\vec d$, so it is a subspace of $\Ftwo^n$ with $2^{n-1}$ elements, and $\mS$ is hyperbolic exactly when $H\subseteq W_n$. Moreover $W_n^\perp=\{\vec0,\vec1\}$, since $W_n^\perp$ contains $\vec0$ and $\vec1$ and has $2^n/|W_n|=2$ elements by Lemma~\ref{lem:Hcharacters}(b) applied to $V=W_n$ (Remark~\ref{rem:subspaces}).

We first show that all the conjugations other than $\ddagger_0$ and $\Lambda_n$ play the same role. A linear automorphism $h$ of $\Ftwo^n$ is called \emph{parity preserving} if $|h(\vec d)|\equiv|\vec d|\pmod2$ for all $\vec d\in\Ftwo^n$, that is, if $h^\top\vec1=\vec1$.

\begin{lemma}\label{lem:transport}
Let $h$ be a parity-preserving linear automorphism of $\Ftwo^n$, and define $q'$ by $\vec q\,'=(h^{-1})^\top\vec q$. There is a real-algebra automorphism $L_h$ of $\mM\mC(n)$ such that $L_h(\ib{\vec d})=\pm\ib{h(\vec d)}$ for all $\vec d\in\Ftwo^n$ and $L_h\circ\ddagger_q=\ddagger_{q'}\circ L_h$. Moreover, $L_h$ is an isometry, $L_h(\cM_n^{\ddagger_q})=\cM_n^{\ddagger_{q'}}$, and, for every principal 3D subspace $\mT(\um{1},\um{2},\um{3})$ with $\um{k}=\ib{\vec a_k}$,
\[
\cT^{\ddagger_q}(\um{1},\um{2},\um{3})\sim\cT^{\ddagger_{q'}}\big(\ib{h(\vec a_1)},\ib{h(\vec a_2)},\ib{h(\vec a_3)}\big).
\]
\end{lemma}

\begin{proof}
Lemma~\ref{lem:construction}, with $H=H'=\Ftwo^n$, gives an algebra automorphism $L_h$ of $\mM\mC(n)$ with $L_h(\ib{\vec d})=\pm\ib{h(\vec d)}$ for all $\vec d\in\Ftwo^n$. Thus $L_h$ permutes the orthonormal basis $\mI(n)$ up to signs, and it is an isometry. Let $\vec e\in\Ftwo^n$, put $\vec d=h^{-1}(\vec e)$, and write $L_h(\ib{\vec d})=\tau\,\ib{\vec e}$ with $\tau\in\mu_2$. Then $L_h^{-1}(\ib{\vec e})=\tau\,\ib{\vec d}$, so, by \eqref{eq:conjunit},
\[
(L_h\circ\ddagger_q\circ L_h^{-1})(\ib{\vec e})=\tau(-1)^{\vec q^\top\vec d}L_h(\ib{\vec d})=\tau^2(-1)^{\vec q^\top\vec d}\,\ib{\vec e}=(-1)^{\vec q\,'^\top\vec e}\,\ib{\vec e},
\]
since $\vec q^\top h^{-1}(\vec e)=\big((h^{-1})^\top\vec q\big)^\top\vec e=\vec q\,'^\top\vec e$. Hence $L_h\circ\ddagger_q\circ L_h^{-1}$ and $\ddagger_{q'}$ agree on the basis $\mI(n)$, so $L_h\circ\ddagger_q=\ddagger_{q'}\circ L_h$. The implications (iii)$\Rightarrow$(ii)$\Rightarrow$(i) in the proof of Theorem~\ref{thm:structure}, with $\xi=1$, hold on $\mM\mC(n)$ itself (Remark~\ref{rem:structure}(2)), and give $L_h\circ f_{q,c}=f_{q',L_h(c)}\circ L_h$ for every $c\in\mM\mC(n)$. Hence $L_h(f^m_{q,c}(0))=f^m_{q',L_h(c)}(0)$ for all $m$, and $L_h(\cM_n^{\ddagger_q})=\cM_n^{\ddagger_{q'}}$. Finally, $L_h$ maps $\mS(\um{1},\um{2},\um{3})$ onto $\mS\big(\ib{h(\vec a_1)},\ib{h(\vec a_2)},\ib{h(\vec a_3)}\big)$ and $\mT(\um{1},\um{2},\um{3})$ onto the corresponding principal 3D subspace. By Theorem~\ref{thm:structure}, its restriction realizes the equivalence.
\end{proof}

\begin{corollary}\label{cor:samecount}
Let $0<q,q'<2^n-1$. There is a parity-preserving linear automorphism $h$ of $\Ftwo^n$ with $(h^{-1})^\top\vec q=\vec q\,'$. Consequently, the principal 3D slices of $\cM_n^{\ddagger_q}$ and those of $\cM_n^{\ddagger_{q'}}$ meet the same classes.
\end{corollary}

\begin{proof}
\emph{Construction of $h$.} Since $0<q<2^n-1$, the vector $\vec q$ is different from $\vec0$ and $\vec1$. Hence $\vec1$ and $\vec q$ are linearly independent, because two distinct nonzero vectors of $\Ftwo^n$ are always linearly independent. The same holds for $\vec1$ and $\vec q\,'$. Extend $(\vec1,\vec q)$ and $(\vec1,\vec q\,')$ to two bases of $\Ftwo^n$, and let $g$ be the linear automorphism of $\Ftwo^n$ that maps the $k$-th vector of the first basis to the $k$-th vector of the second one, for every $k$. Then $g(\vec1)=\vec1$ and $g(\vec q)=\vec q\,'$. Let $h=(g^{-1})^\top$ be the linear automorphism whose matrix is the transpose of the matrix of $g^{-1}$. Then $h^\top=g^{-1}$, so $h^\top\vec1=g^{-1}(\vec1)=\vec1$. Hence $h$ is parity preserving. Indeed, $|\vec x|\equiv\vec1^\top\vec x\pmod2$ for every $\vec x\in\Ftwo^n$, so, for every $\vec d\in\Ftwo^n$,
\[
|h(\vec d)|\equiv\vec1^\top h(\vec d)=(h^\top\vec1)^\top\vec d=\vec1^\top\vec d\equiv|\vec d|\pmod2.
\]
Moreover, $(h^{-1})^\top=(h^\top)^{-1}=g$, so $(h^{-1})^\top\vec q=g(\vec q)=\vec q\,'$. This proves the first statement.

\emph{Slices of $\cM_n^{\ddagger_q}$.} Let $\cT^{\ddagger_q}(\um{1},\um{2},\um{3})$ be a principal 3D slice of $\cM_n^{\ddagger_q}$, with $\um{k}=\ib{\vec a_k}$. The vectors $\vec a_1,\vec a_2,\vec a_3$ are distinct and $h$ is injective, so $h(\vec a_1),h(\vec a_2),h(\vec a_3)$ are distinct. Hence $\cT^{\ddagger_{q'}}\big(\ib{h(\vec a_1)},\ib{h(\vec a_2)},\ib{h(\vec a_3)}\big)$ is a principal 3D slice of $\cM_n^{\ddagger_{q'}}$, and it is equivalent to $\cT^{\ddagger_q}(\um{1},\um{2},\um{3})$ by Lemma~\ref{lem:transport}. Thus every class met by the principal 3D slices of $\cM_n^{\ddagger_q}$ is met by those of $\cM_n^{\ddagger_{q'}}$.

\emph{Slices of $\cM_n^{\ddagger_{q'}}$.} The automorphism $h^{-1}$ is also parity preserving, since $|h^{-1}(\vec d)|\equiv|h(h^{-1}(\vec d))|=|\vec d|\pmod2$ for every $\vec d\in\Ftwo^n$. Moreover, $\big((h^{-1})^{-1}\big)^\top\vec q\,'=h^\top\vec q\,'=g^{-1}(\vec q\,')=\vec q$. Let $\cT^{\ddagger_{q'}}(\vm{1},\vm{2},\vm{3})$ be a principal 3D slice of $\cM_n^{\ddagger_{q'}}$, with $\vm{k}=\ib{\vec b_k}$. As above, Lemma~\ref{lem:transport}, applied to $h^{-1}$ and $q'$, shows that it is equivalent to the principal 3D slice $\cT^{\ddagger_q}\big(\ib{h^{-1}(\vec b_1)},\ib{h^{-1}(\vec b_2)},\ib{h^{-1}(\vec b_3)}\big)$ of $\cM_n^{\ddagger_q}$. Thus every class met by the principal 3D slices of $\cM_n^{\ddagger_{q'}}$ is met by those of $\cM_n^{\ddagger_q}$, which proves the second statement.
\end{proof}

Like the involutions of \cite{DPV2022}, the automorphisms $L_h$ map every unit to a unit, up to sign. Lemma~\ref{lem:transport} also gives a second proof of Corollary~\ref{cor:products}(c), with isometries that are algebra automorphisms.

\begin{proposition}\label{prop:fixed}
Let $n\geq2$, and let $\cC$ be a class of Table~\ref{tab:classes} that contains a principal 3D slice of one of the Mandelbar sets $\cM_n^{\ddagger_q}$, $0\leq q<2^n$.
\begin{enumerate}[label=(\alph*),leftmargin=*]
\item The class $\cC$ is met by the slices of $\cM_n^{\ddagger_0}$ if and only if no unit is negated in the slices of $\cC$.
\item The class $\cC$ is met by the slices of $\cM_n^{\Lambda_n}$ if and only if exactly the imaginary units are negated in the slices of $\cC$.
\item Let $0<q<2^n-1$. The class $\cC$ is not met by the slices of $\cM_n^{\ddagger_q}$ if and only if $\cC$ is of Mandelbrot or tricorn type and either $\dim\mS=2^n$, or $\mS$ is hyperbolic and $\dim\mS=2^{n-1}$.
\end{enumerate}
\end{proposition}

\begin{proof}
By assumption, $\cC$ contains a principal 3D slice $\cT^{\ddagger_{q_0}}(\um{1},\um{2},\um{3})$ of the set $\cM_n^{\ddagger_{q_0}}$ for some $0\leq q_0<2^n$. We fix this slice, write $\um{k}=\ib{\vec a_k}$, and let $H\subseteq\Ftwo^n$ be the span of $\vec a_1,\vec a_2,\vec a_3$. By Theorem~\ref{thm:criterion}, the subspaces of all the slices of $\cC$ belong to the same family, and their conjugations negate the same numbers of imaginary and of hyperbolic units.

(a) By \eqref{eq:conjunit}, the conjugation $\ddagger_0$ fixes every unit. Assume first that $\cC$ contains a principal 3D slice of $\cM_n^{\ddagger_0}$. No unit is negated in this slice. Since all the slices of $\cC$ negate the same numbers of units, no unit is negated in any slice of $\cC$. Conversely, assume that no unit is negated in the slices of $\cC$. The slices $\cT^{\ddagger_0}(\um{1},\um{2},\um{3})$ and $\cT^{\ddagger_{q_0}}(\um{1},\um{2},\um{3})$ have the same subspace, and neither $\ddagger_0$ nor $\ddagger_{q_0}$ negates one of the units $\um{1},\um{2},\um{3}$. By Theorem~\ref{thm:criterion}, these two slices are equivalent. Hence the slice $\cT^{\ddagger_0}(\um{1},\um{2},\um{3})$ of $\cM_n^{\ddagger_0}$ lies in $\cC$.

(b) By \eqref{eq:conjunit}, $(\ib{\vec b})^{\Lambda_n}=(-1)^{|\vec b|}\ib{\vec b}$, so $\Lambda_n$ negates every imaginary unit and fixes every hyperbolic unit. Assume first that $\cC$ contains a principal 3D slice of $\cM_n^{\Lambda_n}$. In this slice, exactly the imaginary units are negated. The slices of $\cC$ have the same numbers of imaginary and of hyperbolic units, since their subspaces belong to the same family, and their conjugations negate the same numbers of imaginary and of hyperbolic units. Hence exactly the imaginary units are negated in every slice of $\cC$. Conversely, assume that exactly the imaginary units are negated in the slices of $\cC$. Then $\Lambda_n$ and $\ddagger_{q_0}$ both negate exactly the imaginary units among $\um{1},\um{2},\um{3}$. By Theorem~\ref{thm:criterion}, the slices $\cT^{\Lambda_n}(\um{1},\um{2},\um{3})$ and $\cT^{\ddagger_{q_0}}(\um{1},\um{2},\um{3})$ are equivalent. Hence the slice $\cT^{\Lambda_n}(\um{1},\um{2},\um{3})$ of $\cM_n^{\Lambda_n}$ lies in $\cC$.

(c) We say that $\cC$ is \emph{exceptional} if $\cC$ is of Mandelbrot or tricorn type and either $\dim\mS=2^n$, or $\mS$ is hyperbolic and $\dim\mS=2^{n-1}$. We show that $\cC$ is met by the slices of $\cM_n^{\ddagger_q}$ if and only if $\cC$ is not exceptional. Recall that $|H|=\dim\mS$ by Lemma~\ref{lem:dim}, and that $0<q'<2^n-1$ means that $\vec q\,'\notin\{\vec0,\vec1\}$.

\emph{If $\cC$ is not exceptional, then $\cC$ is met.} For every $\vec q\,'$ in the coset $\vec q_0\oplus H^\perp$, the identity of $\mS$ realizes $\cT^{\ddagger_{q'}}(\um{1},\um{2},\um{3})\sim\cT^{\ddagger_{q_0}}(\um{1},\um{2},\um{3})$, as noted after Definition~\ref{def:equivalence}, so these slices lie in $\cC$. By Lemma~\ref{lem:Hcharacters}(b), this coset has $2^n/|H|$ elements. We show that it contains a vector $\vec q\,'\notin\{\vec0,\vec1\}$. Then $\cC$ contains the slice $\cT^{\ddagger_{q'}}(\um{1},\um{2},\um{3})$ of $\cM_n^{\ddagger_{q'}}$, with $0<q'<2^n-1$, and Corollary~\ref{cor:samecount} shows that $\cC$ is met by the slices of $\cM_n^{\ddagger_q}$. We distinguish three cases, according to the value of $|H|$. Since $|H|\in\{4,8\}$, the case $|H|=2^n$ occurs only for $n\in\{2,3\}$, the case $|H|=2^{n-1}$ only for $n\in\{3,4\}$, and for $n\geq5$ only the case $|H|\leq2^{n-2}$ occurs.
\begin{itemize}
\item If $|H|\leq2^{n-2}$, the coset has at least $4$ elements, so it is not contained in $\{\vec0,\vec1\}$.
\item If $|H|=2^{n-1}$, then $H^\perp=\{\vec0,\vec x\}$ with $\vec x\neq\vec0$, and the coset is $\{\vec q_0,\vec q_0\oplus\vec x\}$. Assume that it is contained in $\{\vec0,\vec1\}$. Its two elements are distinct, so it is equal to $\{\vec0,\vec1\}$. Hence $\vec x=\vec1$ and $\vec q_0\in\{\vec0,\vec1\}=H^\perp$. Since $\vec1\in H^\perp$, every $\vec d\in H$ satisfies $\vec1^\top\vec d=0$, that is, $H\subseteq W_n$. Both have $2^{n-1}$ elements, so $H=W_n$, and $\mS$ is hyperbolic of dimension $2^{n-1}$. Moreover, $\vec q_0\in H^\perp$, so $\cC$ is of Mandelbrot type. Thus $\cC$ is exceptional, which is excluded.
\item If $|H|=2^n$, then $H=\Ftwo^n$ and $H^\perp=\{\vec0\}$, so the coset is $\{\vec q_0\}$. If $\vec q_0=\vec0$, then $\cC$ is of Mandelbrot type. If $\vec q_0=\vec1$, then $\vec q_0\notin H^\perp$, so $\cC$ is of tricorn type. In both cases $\cC$ is exceptional, which is excluded. Hence $\vec q_0\notin\{\vec0,\vec1\}$.
\end{itemize}

\emph{If $\cC$ is exceptional, then $\cC$ is not met.} Let $\cT^{\ddagger_{q'}}(\vm{1},\vm{2},\vm{3})$ be a principal 3D slice of some set $\cM_n^{\ddagger_{q'}}$ in $\cC$. We show that $\vec q\,'\in\{\vec0,\vec1\}$, so that no slice of $\cM_n^{\ddagger_q}$ lies in $\cC$. Write $\vm{k}=\ib{\vec b_k}$, and let $H'$ be the span of $\vec b_1,\vec b_2,\vec b_3$, so that $|H'|=\dim\mS$. Since $\cC$ is of Mandelbrot or tricorn type, Definition~\ref{def:types} gives $\vec q\,'\in H'^\perp$ or $\vec q\,'\oplus\vec1\in H'^\perp$.
\begin{itemize}
\item If $\dim\mS=2^n$, then $H'=\Ftwo^n$, so $H'^\perp=\{\vec0\}$.
\item If $\mS$ is hyperbolic and $\dim\mS=2^{n-1}$, then $H'\subseteq W_n$, and both have $2^{n-1}$ elements. Hence $H'=W_n$, so $H'^\perp=W_n^\perp=\{\vec0,\vec1\}$.
\end{itemize}
In both cases $H'^\perp\subseteq\{\vec0,\vec1\}$, so $\vec q\,'\in\{\vec0,\vec1\}$.
\end{proof}

We now have all the tools to prove Theorem~\ref{thm:fixed}.

\begin{proof}[Proof of Theorem~\ref{thm:fixed}]
(1) By Proposition~\ref{prop:fixed}(a) and~(b), together with Theorem~\ref{thm:criterion}, the slices of $\cM_n^{\ddagger_0}$, and those of $\cM_n^{\Lambda_n}$, meet exactly one class in each family present in $\mM\mC(n)$. By Table~\ref{tab:families}, there are $3$ such families for $n=2$, $8$ for $n=3$ and $9$ for $n\geq4$.

(2) By Theorem~\ref{thm:all}, the principal 3D slices of the Mandelbar sets $\cM_n^{\ddagger_q}$, $0\leq q<2^n$, meet $10$ classes for $n=2$, $31$ for $n=3$ and $35$ for $n\geq4$. We remove the classes described in Proposition~\ref{prop:fixed}(c), using the types of Table~\ref{tab:classes} and Lemma~\ref{lem:dim}: $\dim\mS=4$ if $1$ is a unit or if the units are dependent, and $\dim\mS=8$ otherwise. For $n=2$, every slice has $\dim\mS=4=2^n$, and the six classes 1, 3, 4, 7, 8 and 10 are of Mandelbrot or tricorn type. This leaves $4$ classes. For $n=3$, the classes of Mandelbrot or tricorn type with $\dim\mS=8$ are the classes 11, 16, 17, 22, 23 and 26, and the classes of Mandelbrot type with $\mS$ hyperbolic and $\dim\mS=4$ are the classes 27 and 30. This leaves $23$ classes. For $n=4$, no algebra $\mS$ has dimension $16$, and class 32 is the only class of Mandelbrot type with $\mS$ hyperbolic and $\dim\mS=8$. This leaves $34$ classes. For $n\geq5$, we have $\dim\mS\leq8<2^{n-1}$, so no class is removed, and all $35$ classes are met.
\end{proof}

Table~\ref{tab:fixed} lists the classes met by each conjugation.

\begin{table}[tbp]
\caption{The classes of Table~\ref{tab:classes} met by the principal 3D slices of a single Mandelbar set $\cM_n^{\ddagger_q}$, and their number.}\label{tab:fixed}
\small
\begin{tabular}{clll}
\toprule
$n$ & Conjugations & Classes & Number\\
\midrule
$2$ & $\ddagger_0$ & 1, 4, 8 & 3\\
 & $\Lambda_2=\ddagger_3$ & 3, 7, 10 & 3\\
 & $\ddagger_1,\ddagger_2$ & 2, 5, 6, 9 & 4\\
\midrule
$3$ & $\ddagger_0$ & 1, 4, 8, 11, 17, 23, 27, 30 & 8\\
 & $\Lambda_3=\ddagger_7$ & 3, 7, 10, 16, 22, 26, 27, 30 & 8\\
 & $\ddagger_1,\dots,\ddagger_6$ & 1--31, except 11, 16, 17, 22, 23, 26, 27, 30 & 23\\
\midrule
$4$ & $\ddagger_0$ & 1, 4, 8, 11, 17, 23, 27, 30, 32 & 9\\
 & $\Lambda_4=\ddagger_{15}$ & 3, 7, 10, 16, 22, 26, 27, 30, 32 & 9\\
 & $\ddagger_1,\dots,\ddagger_{14}$ & 1--35, except 32 & 34\\
\midrule
$\geq5$ & $\ddagger_0$ & 1, 4, 8, 11, 17, 23, 27, 30, 32 & 9\\
 & $\Lambda_n=\ddagger_{2^n-1}$ & 3, 7, 10, 16, 22, 26, 27, 30, 32 & 9\\
 & $\ddagger_1,\dots,\ddagger_{2^n-2}$ & 1--35 & 35\\
\bottomrule
\end{tabular}
\end{table}

\section{Visualization of the 35 classes}\label{sec:figures}

Figures~\ref{fig:tetrabrot}--\ref{fig:octobrot} show one representative of each class of Table~\ref{tab:classes}, family by family. The images are numerical renderings, obtained by distance-estimated ray marching \cite{HartSandinKauffman1989,MartineauRochon2005,BPR2019} applied to the component recurrences \eqref{eq:componentdynamics}. We use the ray-marching algorithm and the distance estimate of \cite{Parise2026}, to which we refer for the details. The surfaces are drawn at a small fixed distance from the slices, so that their thin parts remain visible; this also rounds the edges of the polyhedral slices. In the spirit of the pictures of \cite{BPR2019}, the colors depend on the orbit of $0$ at each point of the surface. As noted in Section~\ref{sec:equivalence}, its components $x_{r,m}$ only depend on $\vec r$ modulo $H^\perp$. They split into independent blocks, one for each coset of the subgroup of $\Ftwo^n$ generated by $H^\perp$, $\vec q$ and $\vec1$. Each block is a component of Mandelbrot type, a component of tricorn type, or a coupled pair. When there are several blocks, the surface is metallic gray where exactly one block is detected to escape before the iteration cutoff, and colored where several blocks are. When there is only one block (classes 2, 5, 6 and 9), the surface is colored everywhere. On the colored parts, the shades follow the escape times. The hue gives the type of the slice: green for the Mandelbrot type, blue for the tricorn type and violet for the coupled types. All slices are viewed from the azimuth $35^\circ$, measured from the $t_1$-axis towards the $t_2$-axis, and the elevation $25^\circ$ above the $(t_1,t_2)$-plane, except where stated. The panels are scaled individually, so their sizes should not be compared.

Several features suggested by the component decomposition can be seen in the figures. The tricorn-type slices inherit the arms of the tricorn (Figures~\ref{fig:tetrabrot}(c) and~\ref{fig:mousebrot}(c)). On several surfaces, the metallic regions are bounded by distorted copies of the Mandelbrot set (Figures~\ref{fig:arrowheadbrot}(a) and~\ref{fig:hourglassbrot}(a)). There, one block is detected to escape, while another block, of Mandelbrot type, is not detected to escape before the iteration cutoff; this is consistent with its parameter $c_r$ lying in the Mandelbrot set. Many coupled slices look twisted or sheared, as two components with different linear parameters are mixed at each step. The slices whose algebra $\mS$ is hyperbolic (classes 27--35, Figures~\ref{fig:airbrot}--\ref{fig:octobrot}) are intersections of preimages of the interval $[-2,1/4]$ and of the set $\cB\cap\mR^2$ under linear maps, by Lemma~\ref{lem:hypcomplex}(a). They look like convex bodies, and they are convex if $\cB\cap\mR^2$ is convex, as numerical experiments suggest. Those of Mandelbrot type are the regular octahedra and the regular tetrahedron of \cite{GarantPelletierRochon2009,BrouilletteRochon2019,VallieresRochon2022}, and the coupled slice of class 33 also looks like a regular octahedron (Remark~\ref{rem:isometry}).

\newcommand{\panel}[1]{\includegraphics[width=0.315\textwidth]{panels/#1.jpg}}
\newcommand{\panelq}[1]{\includegraphics[width=0.238\textwidth]{panels/#1.jpg}}
\setlength{\tabcolsep}{1.5pt}

\begin{figure}[ht]
\centering
\begin{tabular}{ccc}
\panel{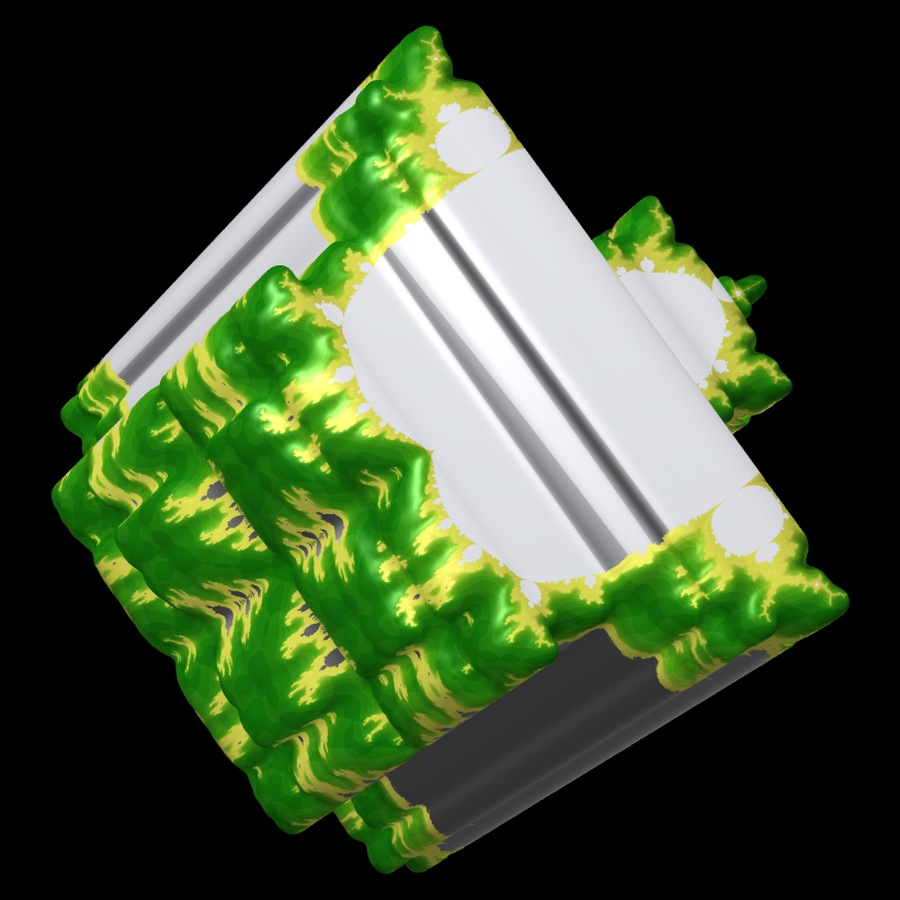} & \panel{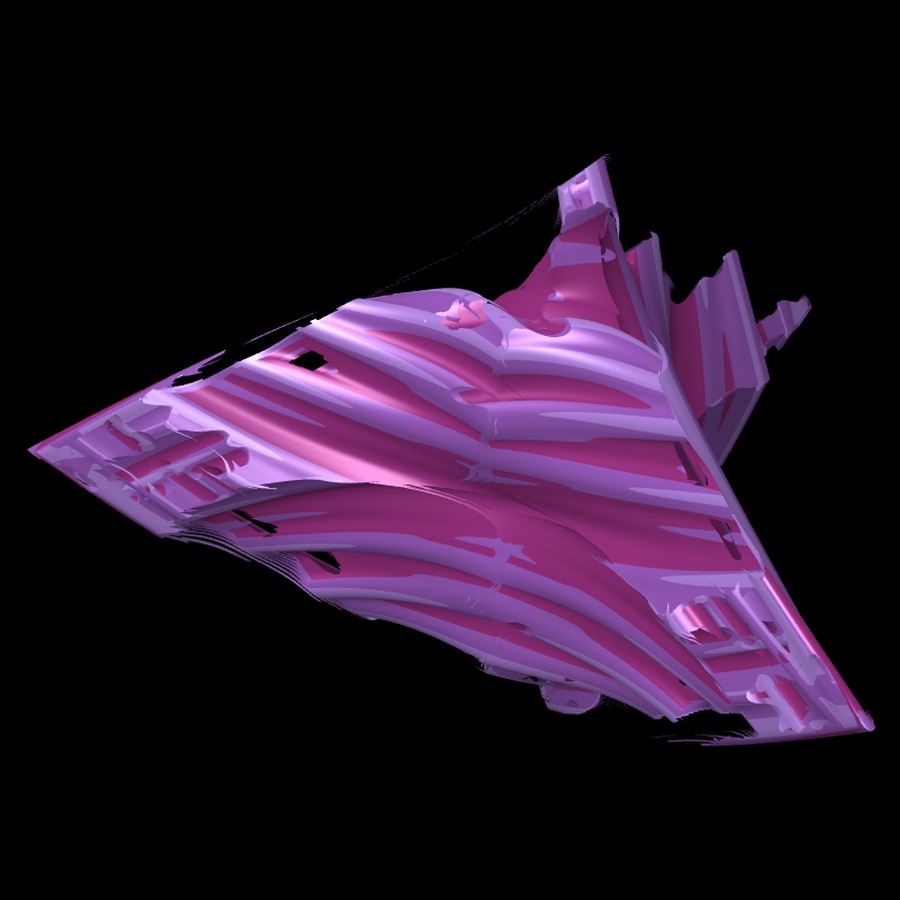} & \panel{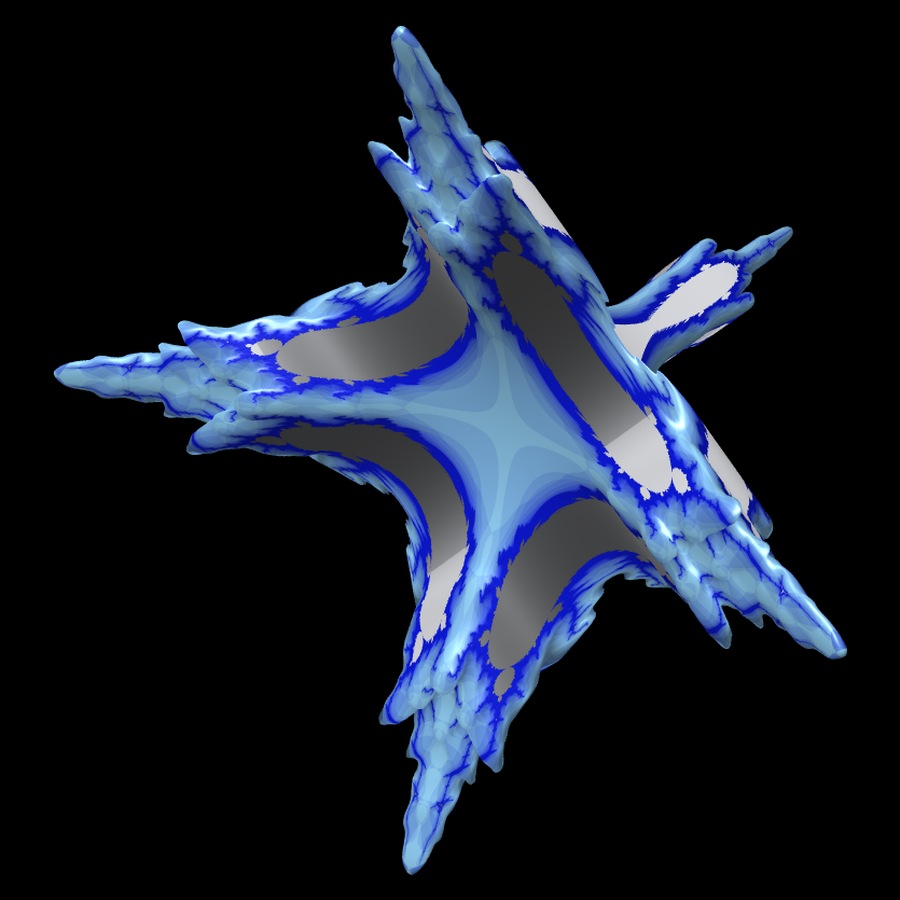}\\
(a) & (b) & (c)
\end{tabular}
\caption{Family $\mathrm{1II}$, with representative $\mT(1,\im{1},\im{2})$. (a) Class 1, Mandelbrot type ($\ddagger_0$, the Tetrabrot \cite{Rochon2000}). (b) Class 2, coupled ($\ddagger_1$). (c) Class 3, tricorn type ($\ddagger_3$), viewed from the elevation $30^\circ$.}\label{fig:tetrabrot}
\end{figure}

\begin{figure}[ht]
\centering
\begin{tabular}{cccc}
\panelq{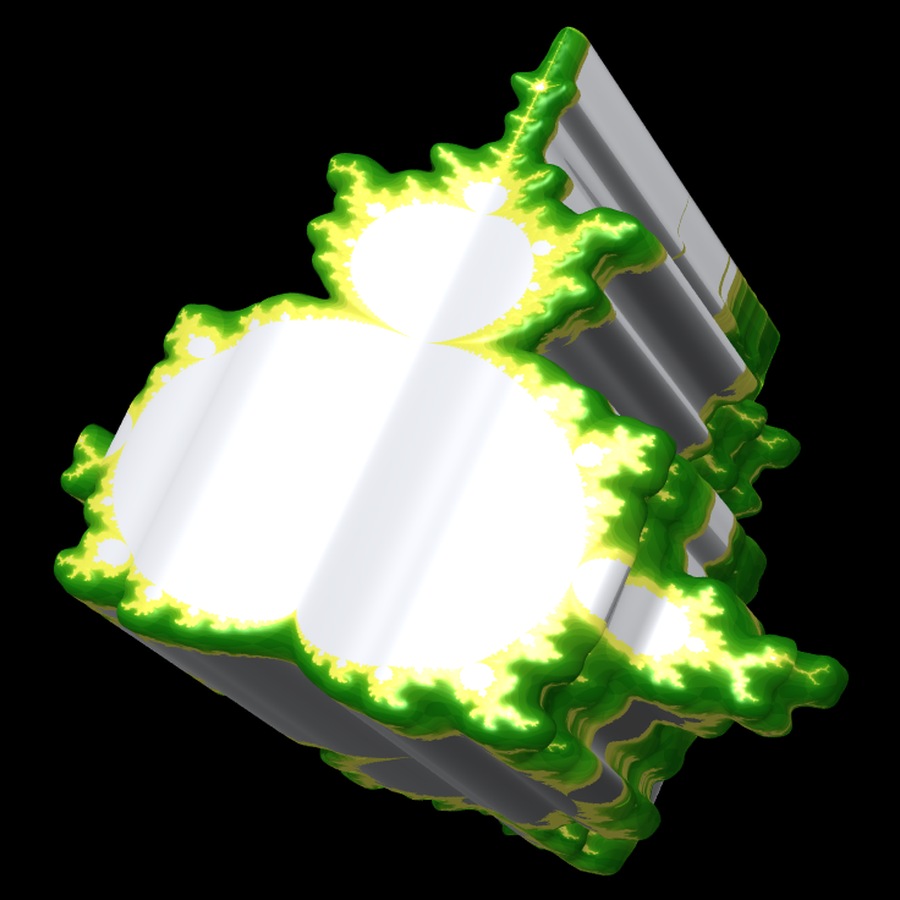} & \panelq{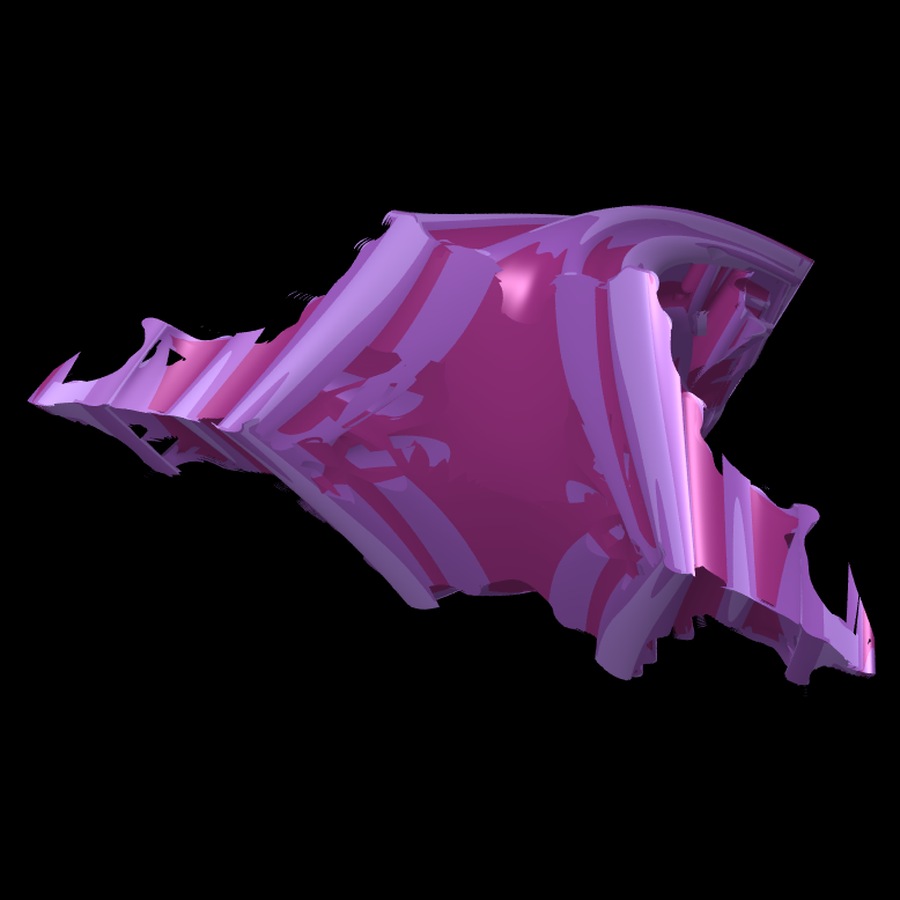} & \panelq{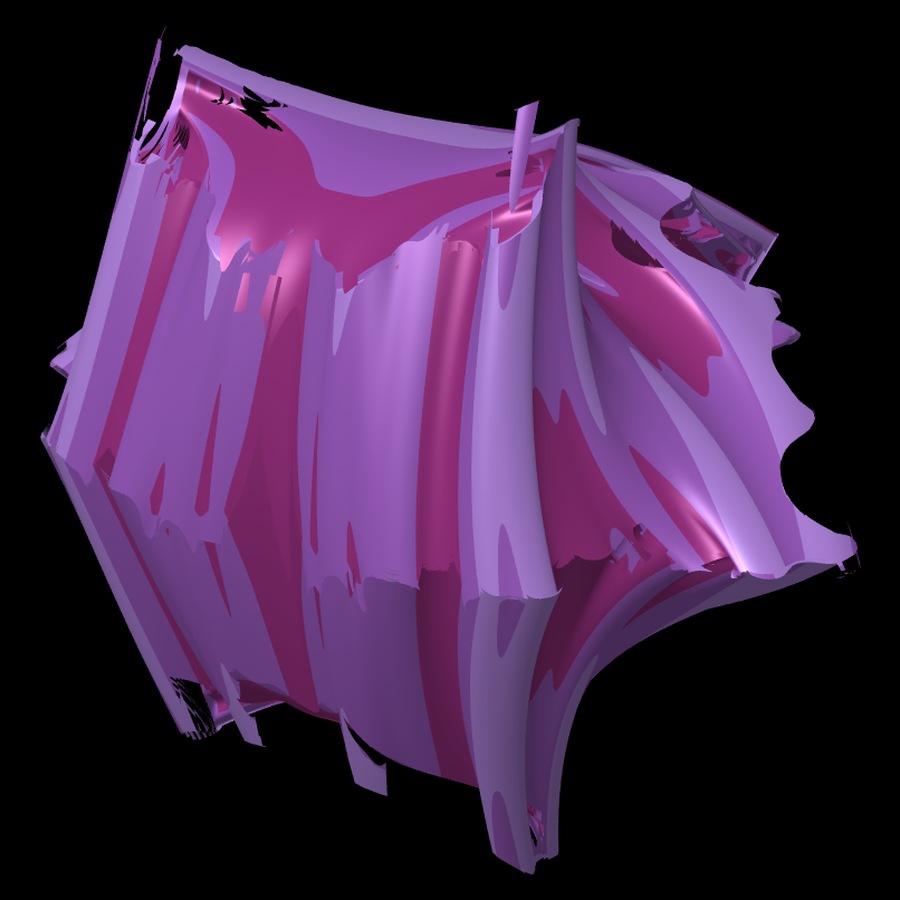} & \panelq{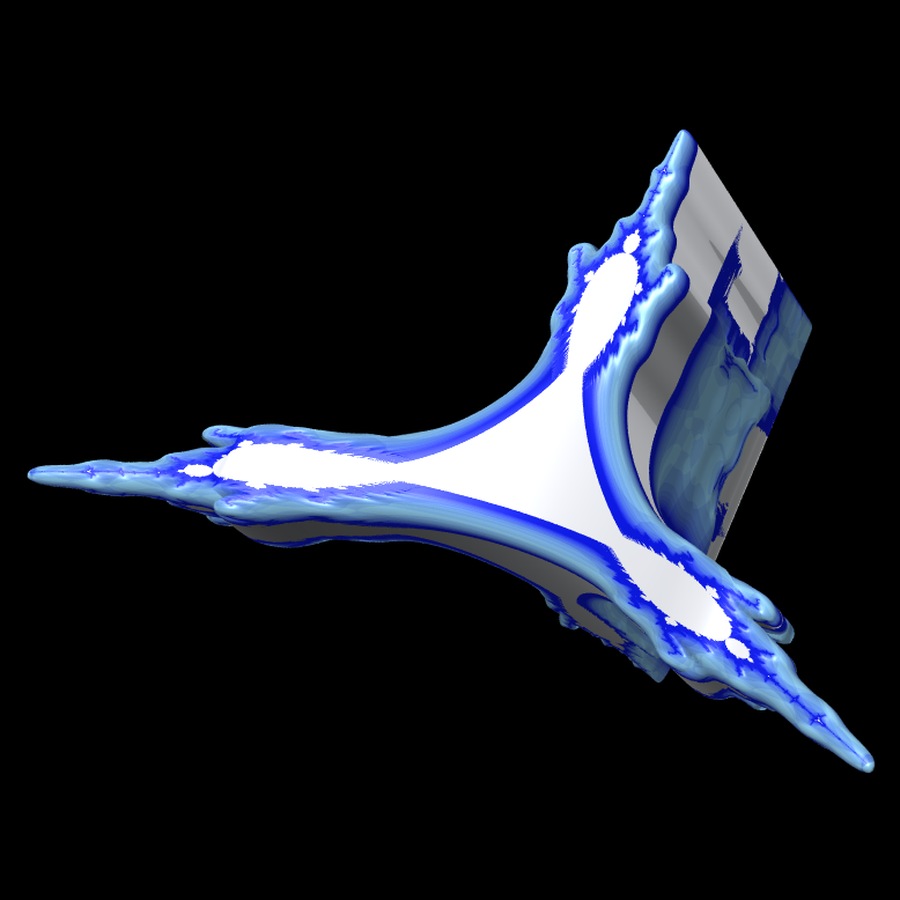}\\
(a) & (b) & (c) & (d)
\end{tabular}
\caption{Family $\mathrm{1IH}$, with representative $\mT(1,\im{1},\jm{1})$. (a) Class 4, Mandelbrot type ($\ddagger_0$). (b) Class 5, coupled ($\ddagger_1$). (c) Class 6, coupled ($\ddagger_2$). (d) Class 7, tricorn type ($\ddagger_3$).}\label{fig:arrowheadbrot}
\end{figure}

\begin{figure}[ht]
\centering
\begin{tabular}{ccc}
\panel{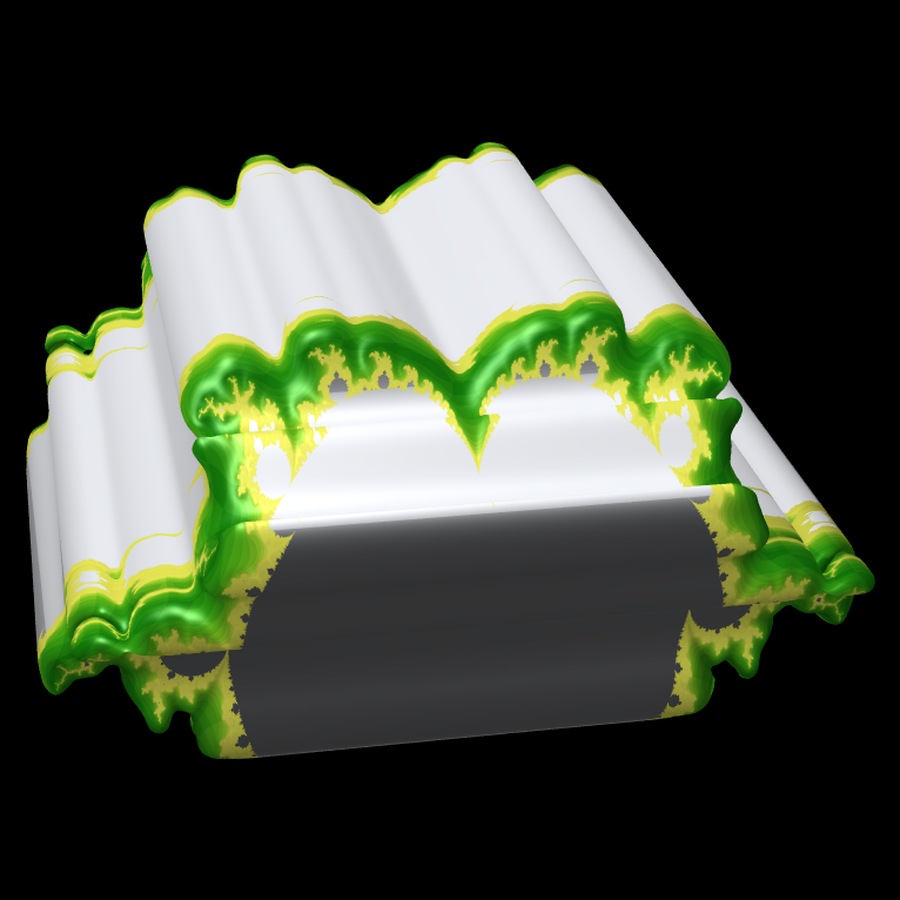} & \panel{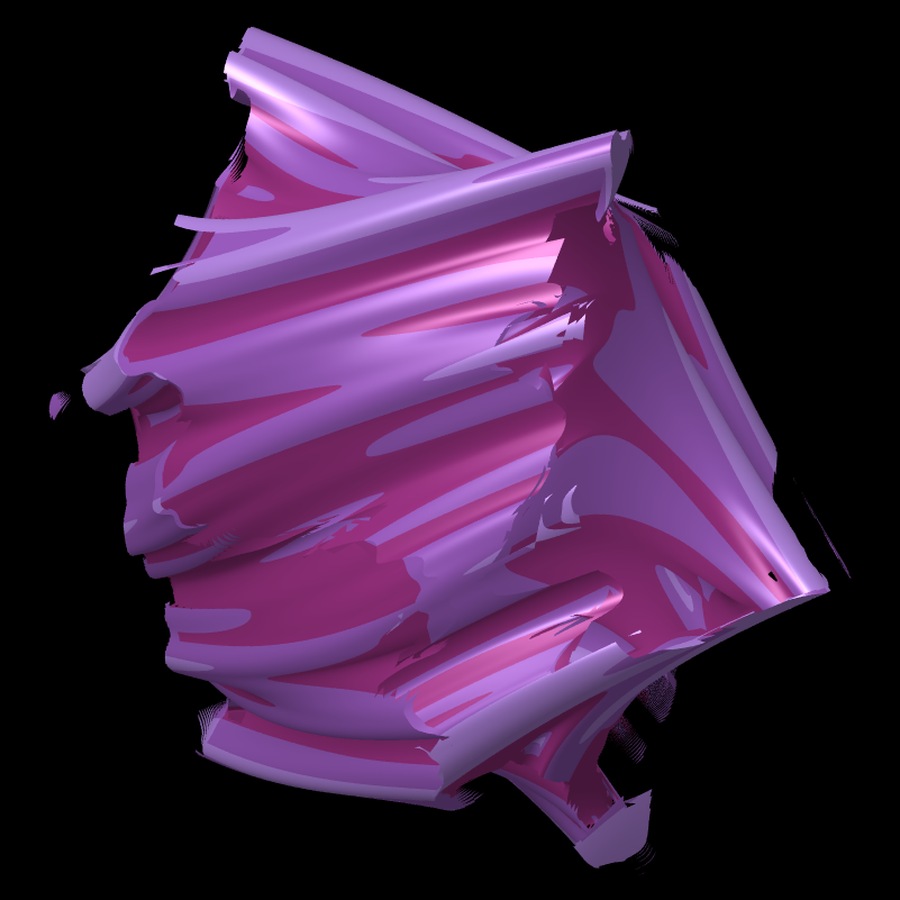} & \panel{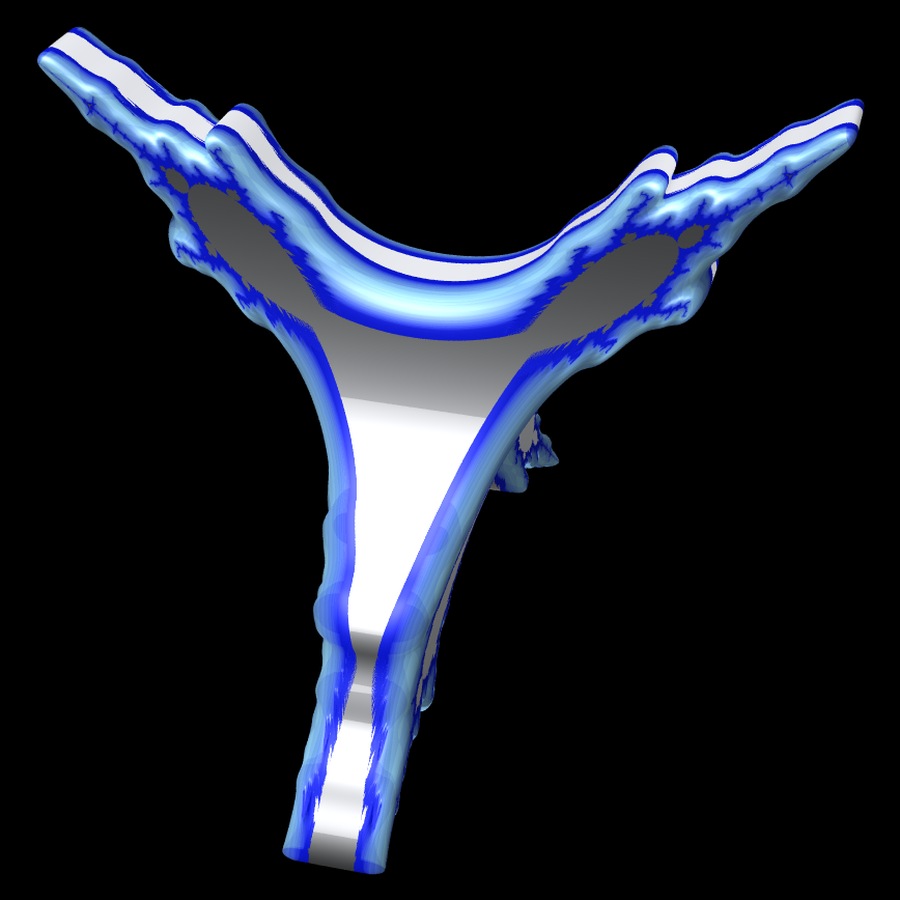}\\
(a) & (b) & (c)
\end{tabular}
\caption{Family $\mathrm{IIH}^*$, with representative $\mT(\im{1},\im{2},\jm{1})$. (a) Class 8, Mandelbrot type ($\ddagger_0$). (b) Class 9, coupled ($\ddagger_1$). (c) Class 10, tricorn type ($\ddagger_3$), viewed from the azimuth $60^\circ$ and the elevation $30^\circ$.}\label{fig:mousebrot}
\end{figure}

\begin{figure}[ht]
\centering
\begin{tabular}{ccc}
\panel{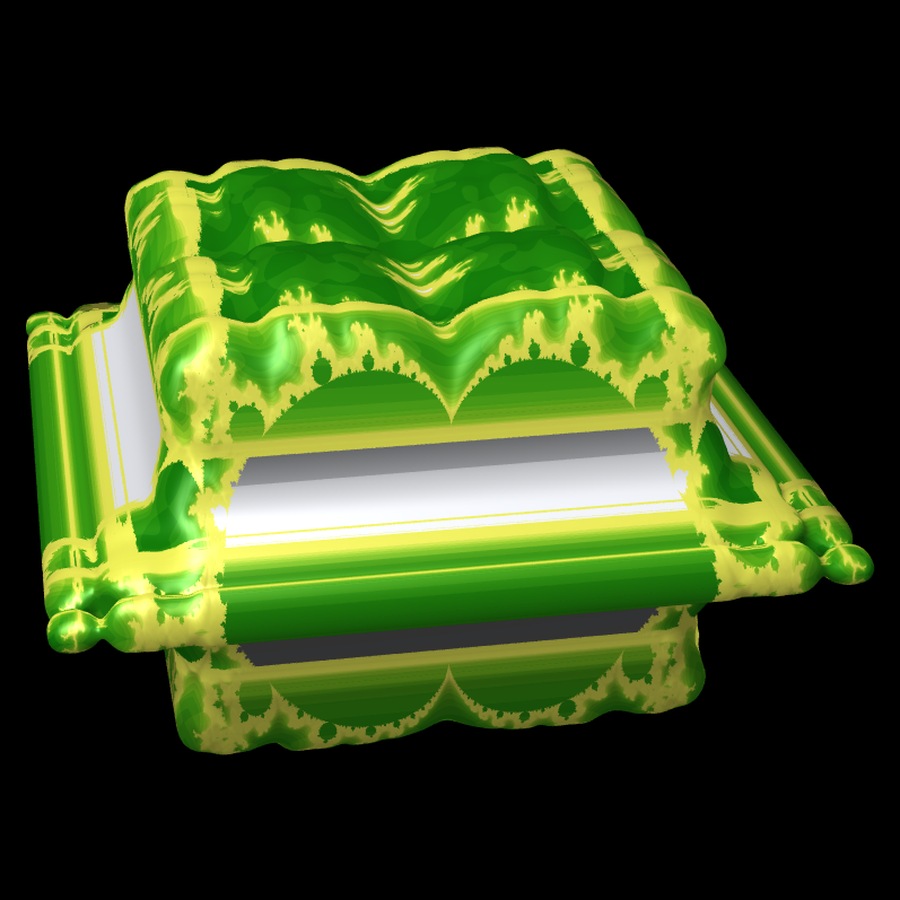} & \panel{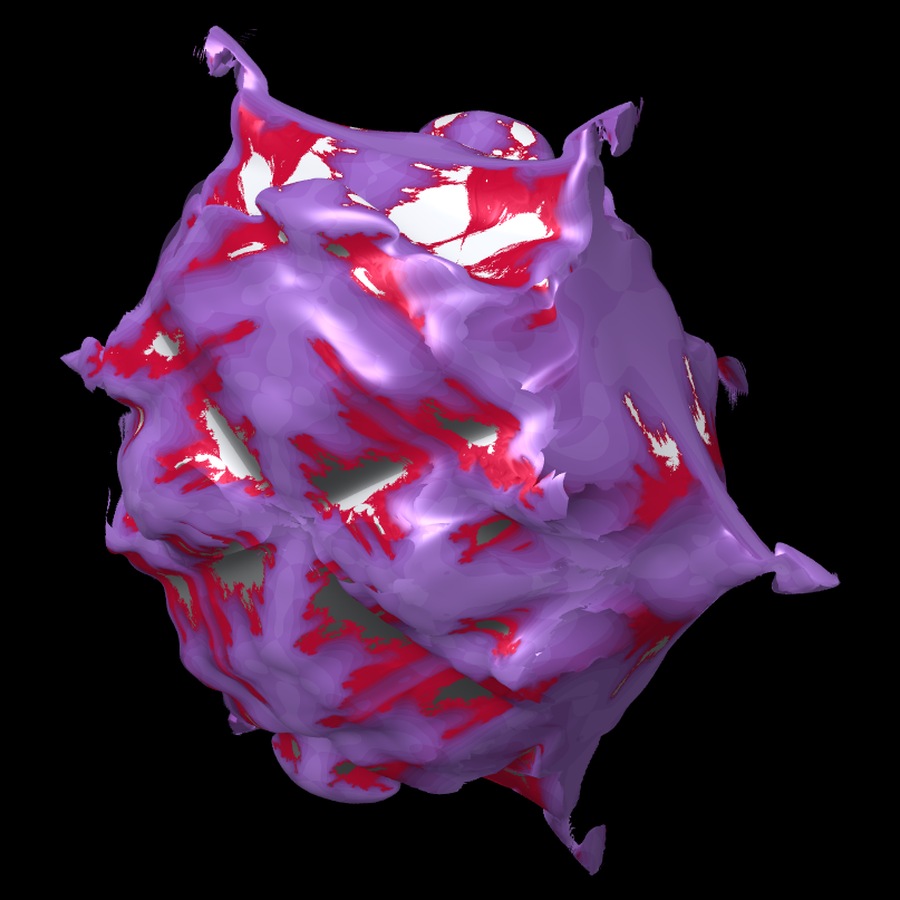} & \panel{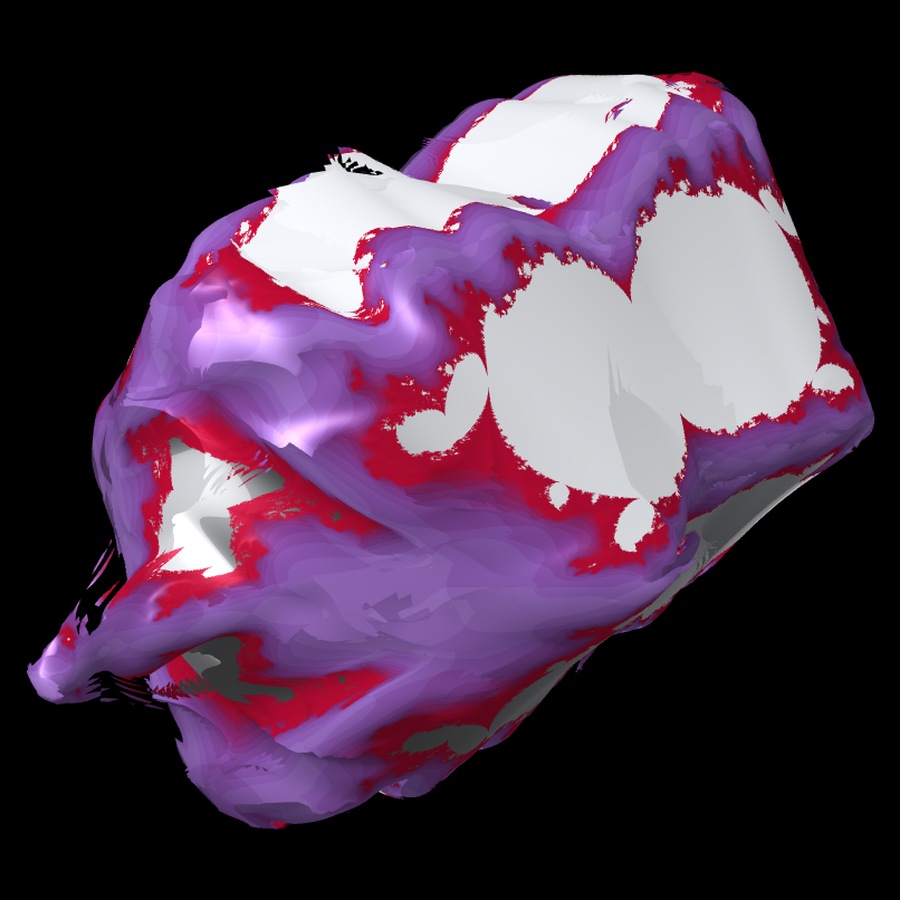}\\
(a) & (b) & (c)\\
\panel{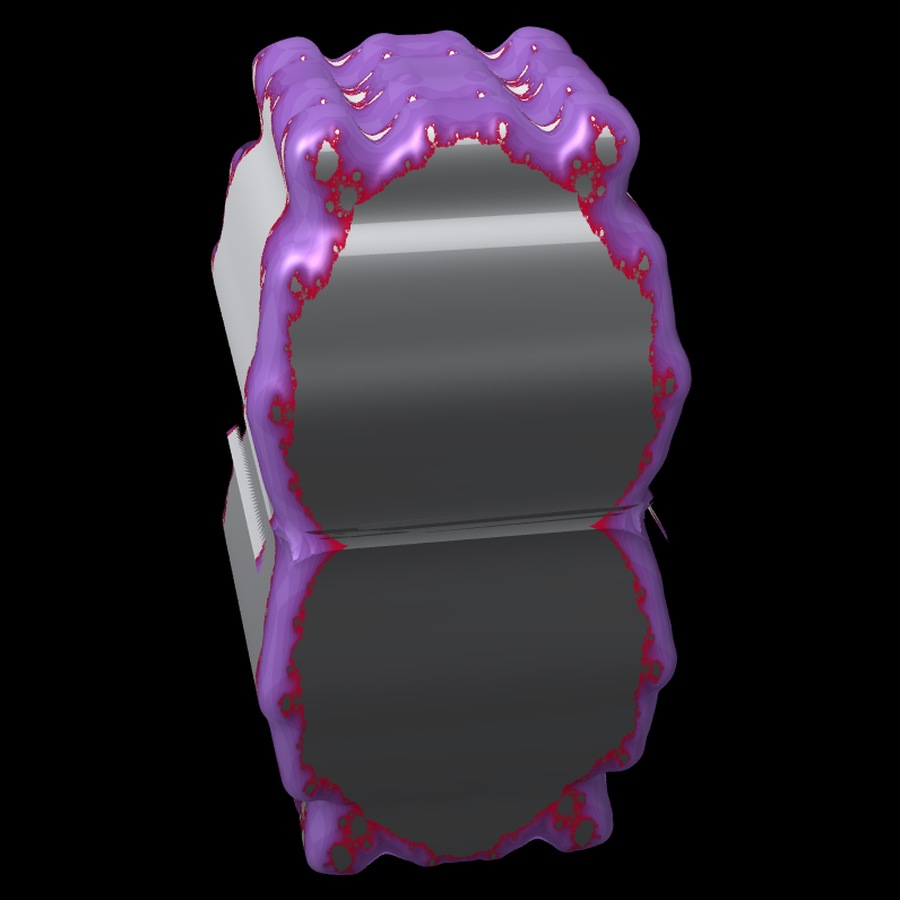} & \panel{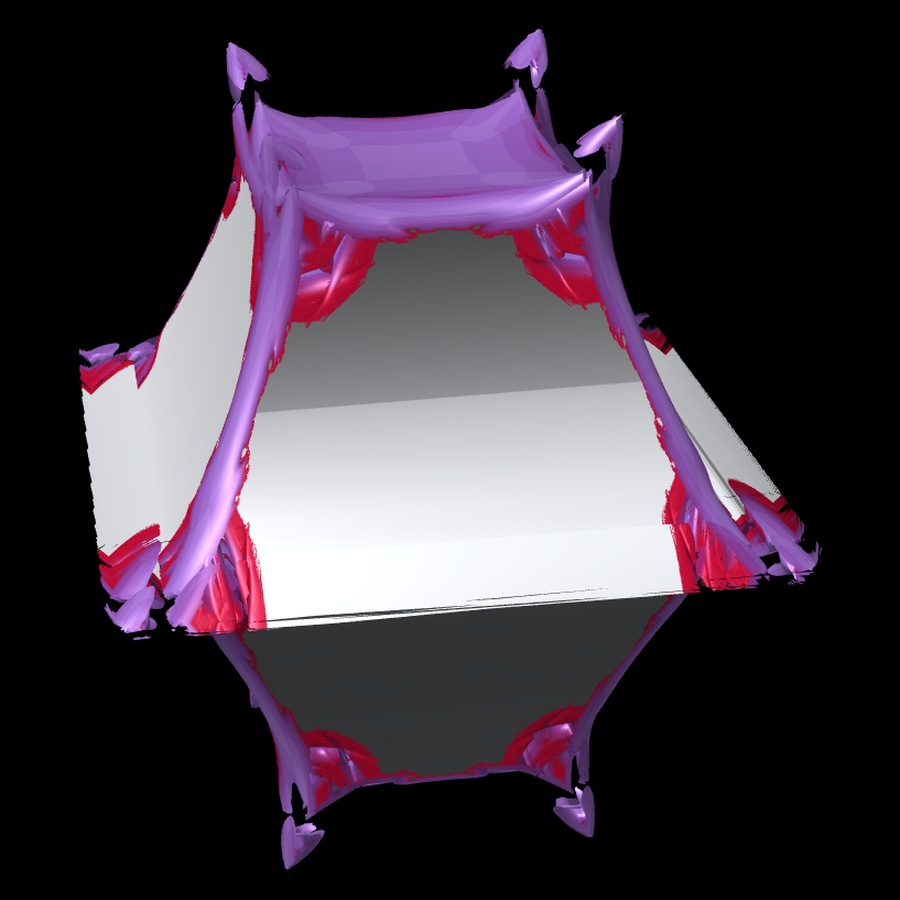} & \panel{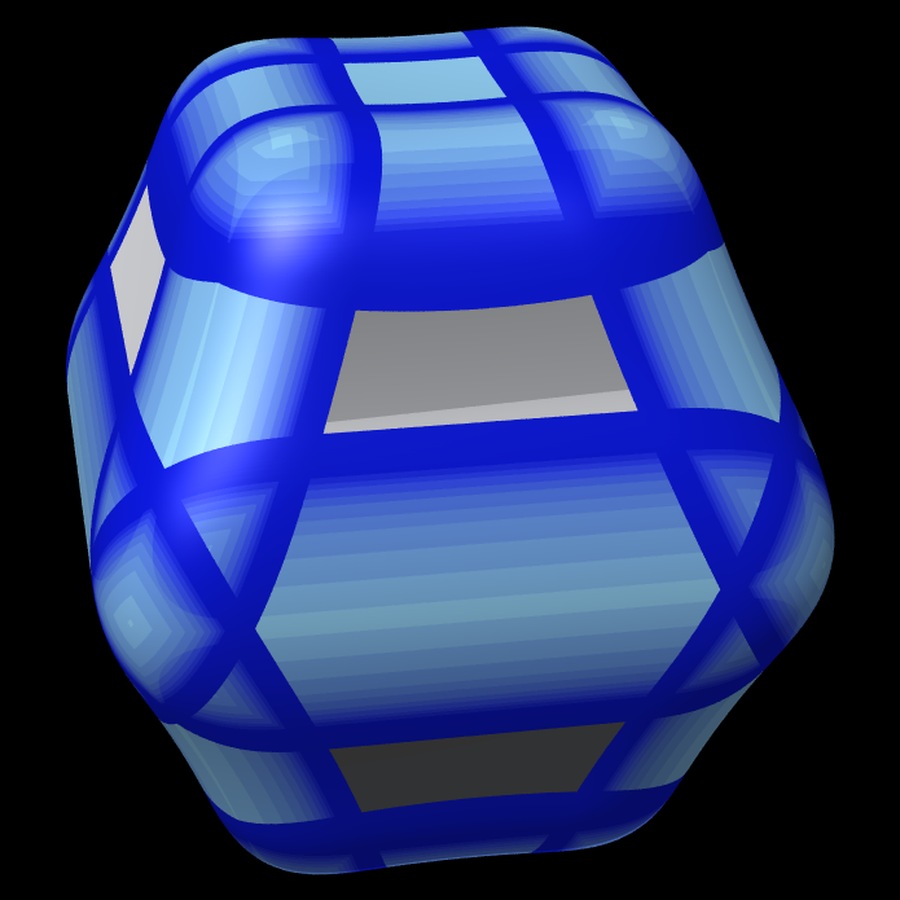}\\
(d) & (e) & (f)
\end{tabular}
\caption{Family $\mathrm{IIH}$, with representative $\mT(\im{1},\im{2},\jm{2})$. (a) Class 11, Mandelbrot type ($\ddagger_0$). (b) Class 12, coupled ($\ddagger_1$). (c) Class 13, coupled ($\ddagger_2$). (d) Class 14, coupled ($\ddagger_3$). (e) Class 15, coupled ($\ddagger_4$). (f) Class 16, tricorn type ($\ddagger_7$).}\label{fig:turtlebrot}
\end{figure}

\begin{figure}[ht]
\centering
\begin{tabular}{ccc}
\panel{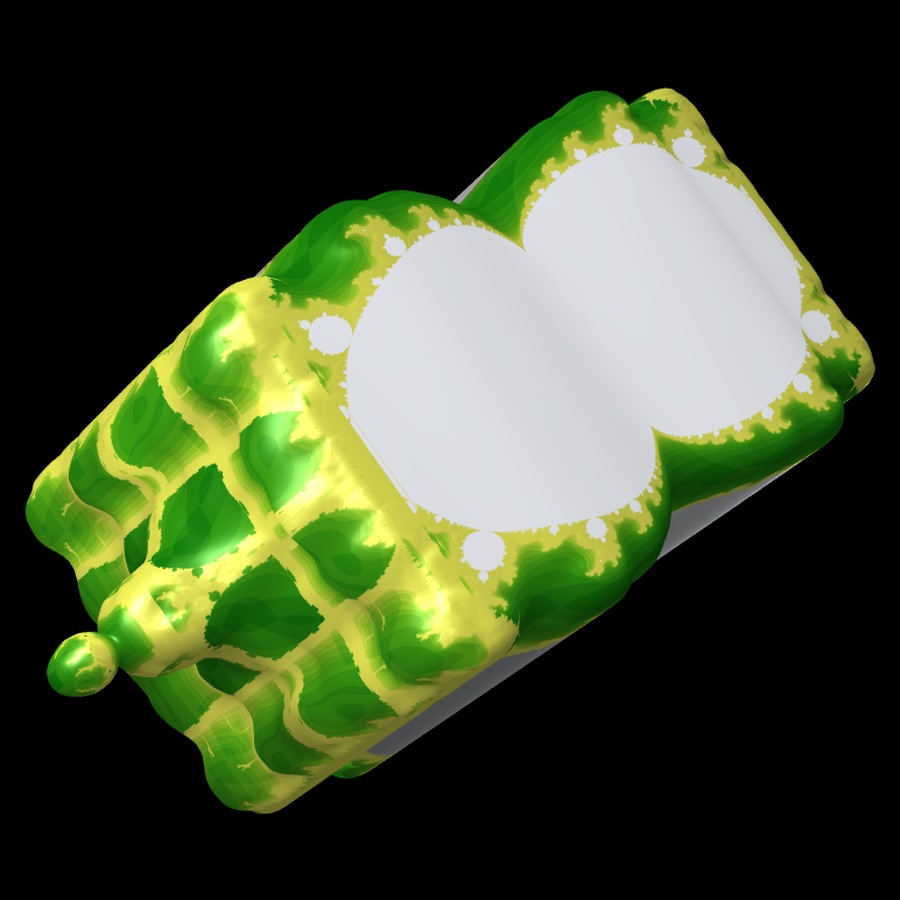} & \panel{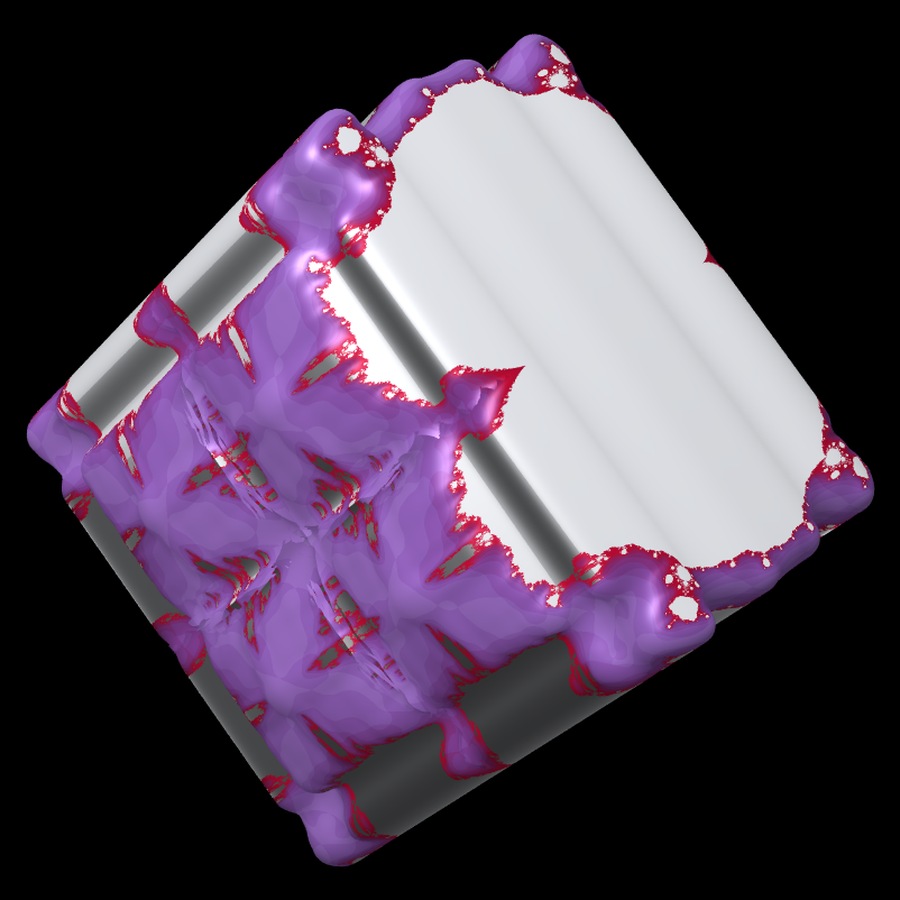} & \panel{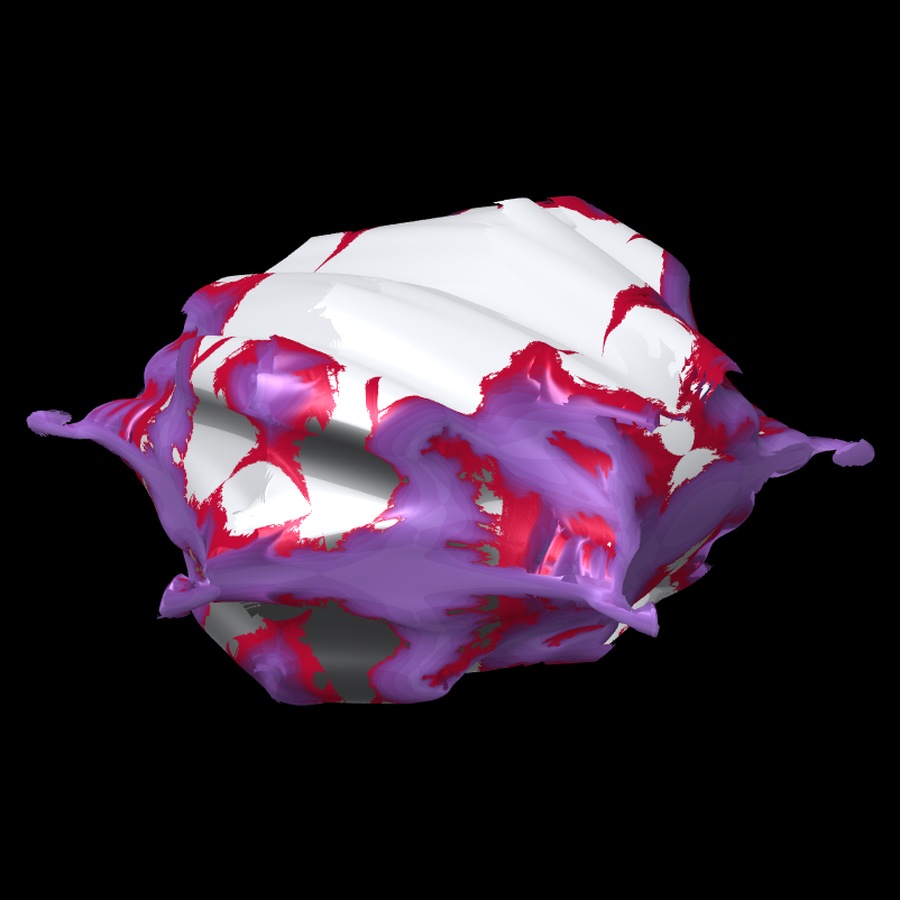}\\
(a) & (b) & (c)\\
\panel{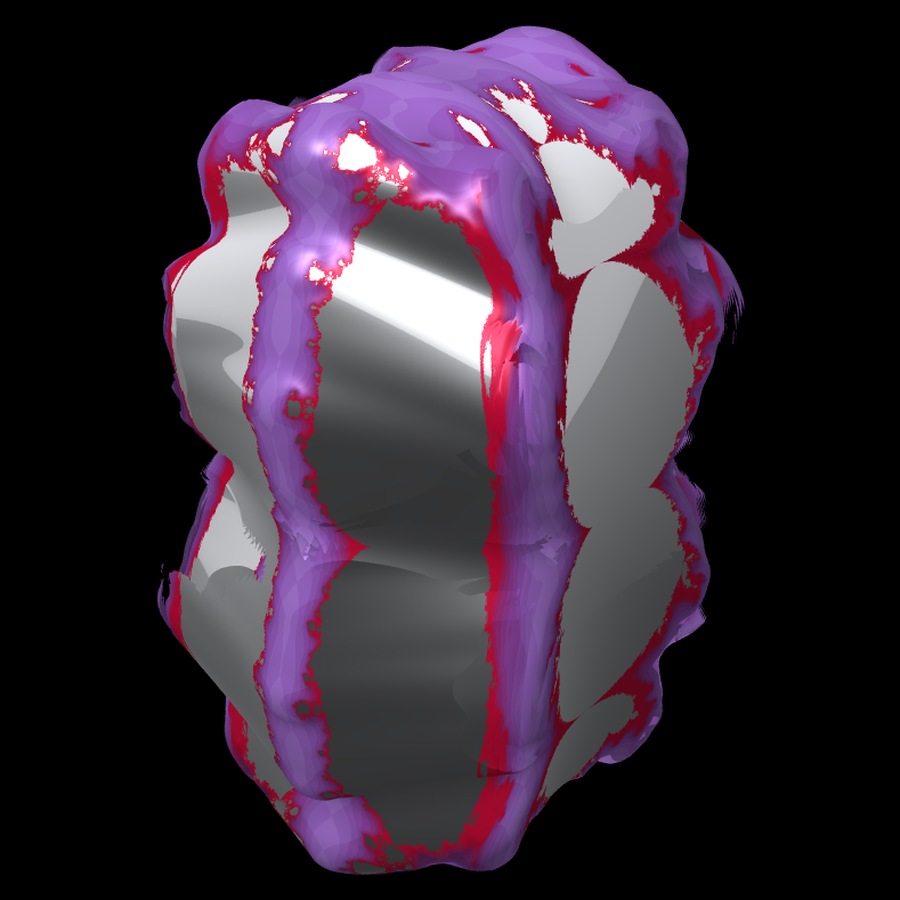} & \panel{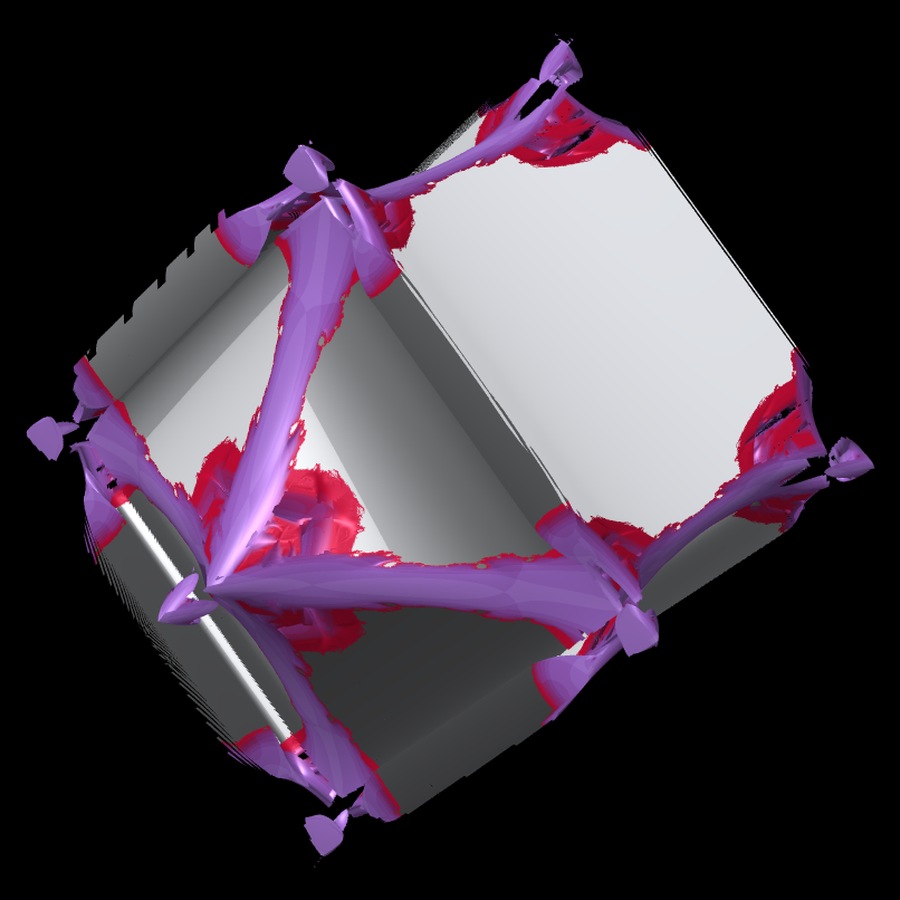} & \panel{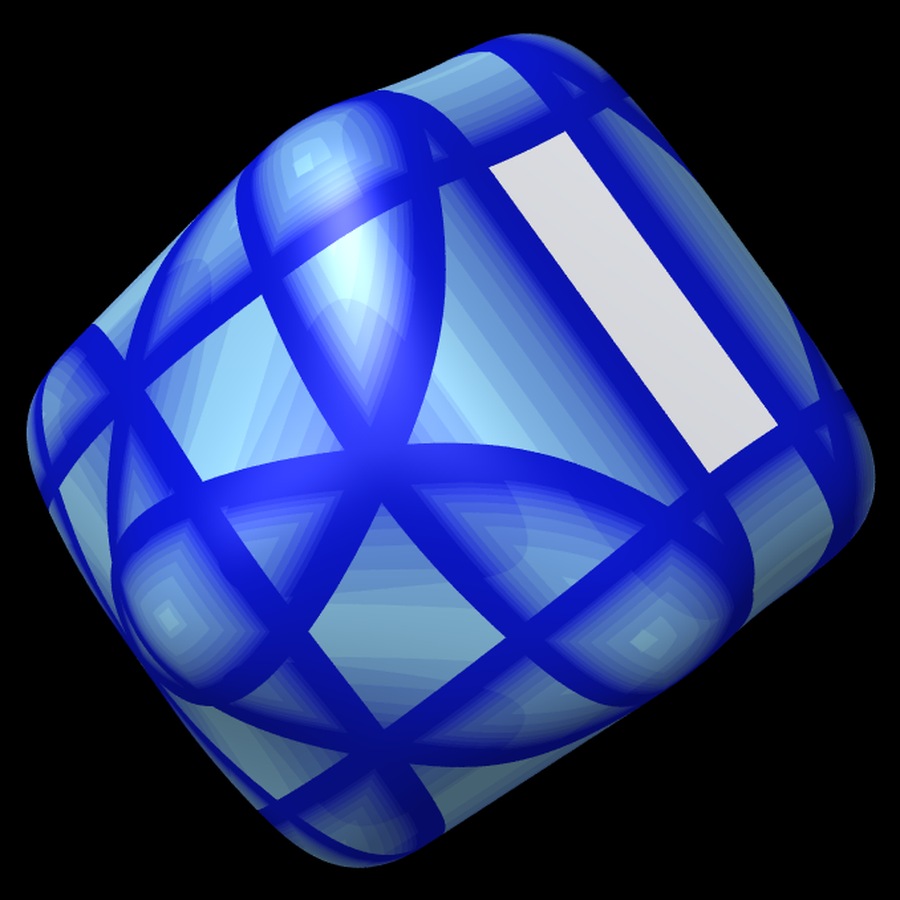}\\
(d) & (e) & (f)
\end{tabular}
\caption{Family $\mathrm{IHH}$, with representative $\mT(\im{1},\jm{1},\jm{2})$. (a) Class 17, Mandelbrot type ($\ddagger_0$). (b) Class 18, coupled ($\ddagger_1$). (c) Class 19, coupled ($\ddagger_2$). (d) Class 20, coupled ($\ddagger_3$). (e) Class 21, coupled ($\ddagger_6$). (f) Class 22, tricorn type ($\ddagger_7$).}\label{fig:hourglassbrot}
\end{figure}

\begin{figure}[ht]
\centering
\begin{tabular}{cccc}
\panelq{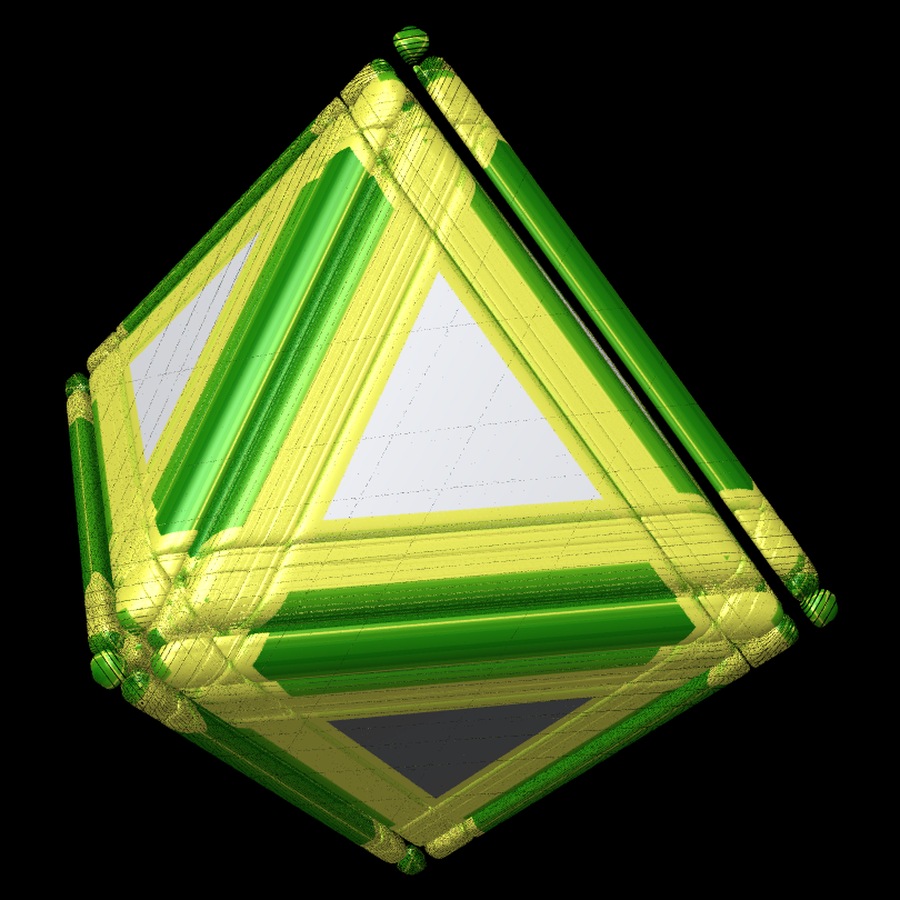} & \panelq{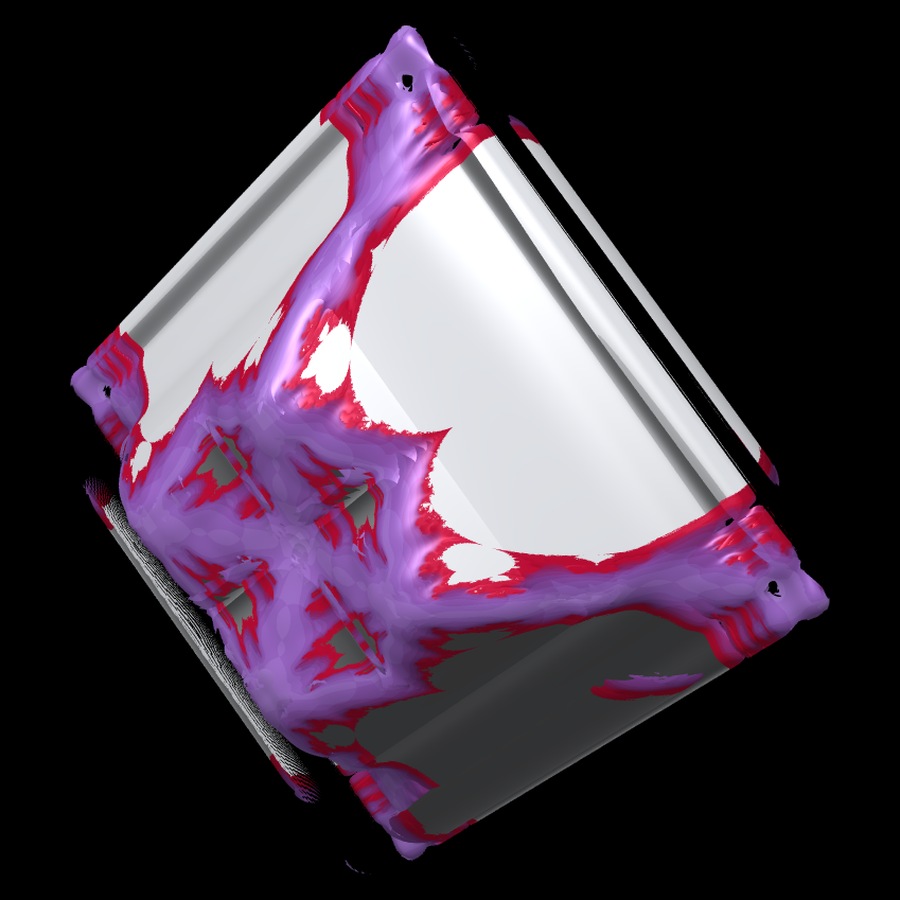} & \panelq{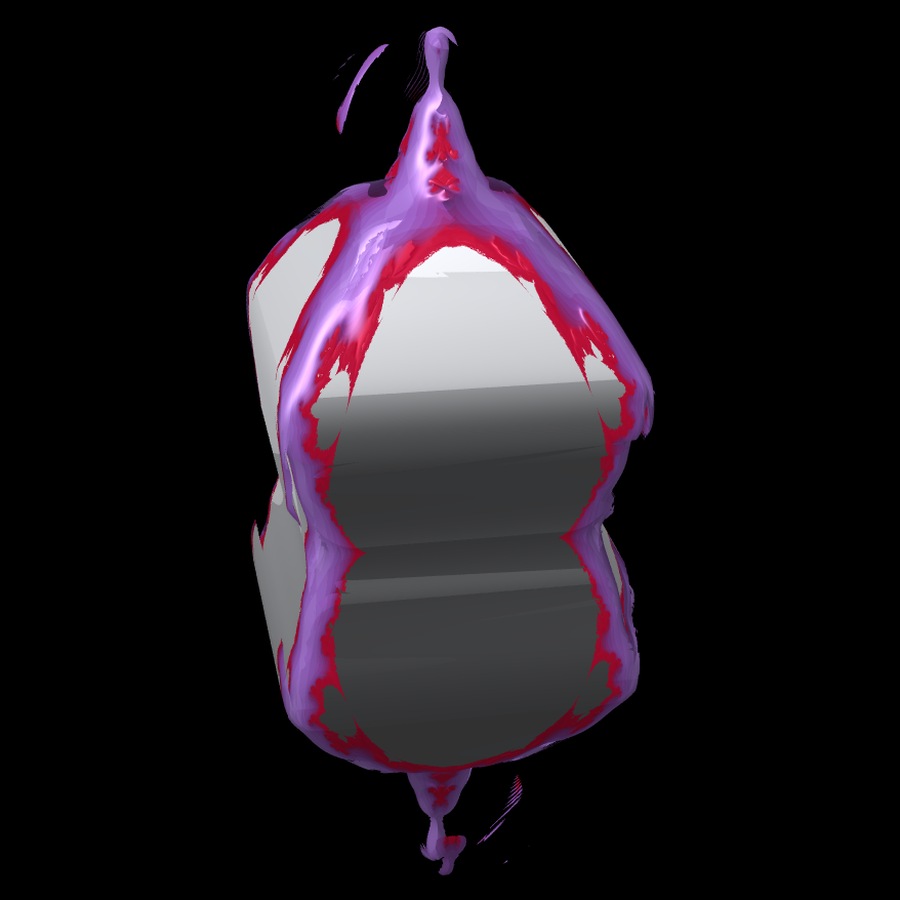} & \panelq{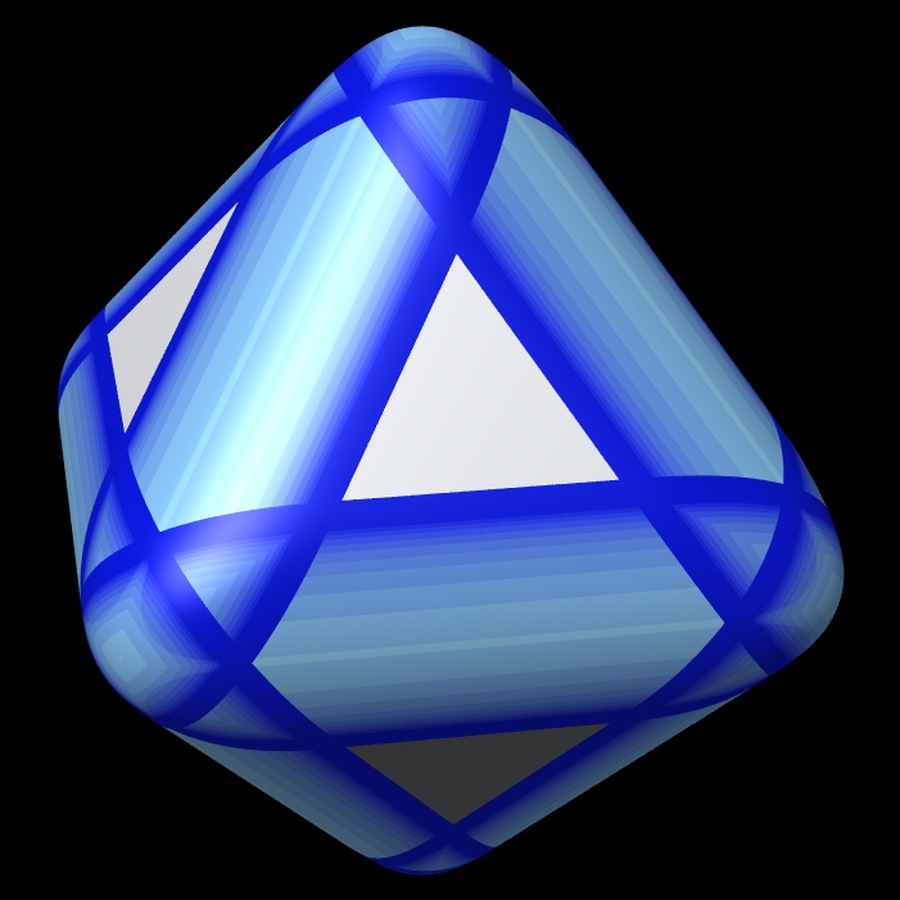}\\
(a) & (b) & (c) & (d)
\end{tabular}
\caption{Family $\mathrm{III}$, with representative $\mT(\im{1},\im{2},\im{3})$. (a) Class 23, Mandelbrot type ($\ddagger_0$). (b) Class 24, coupled ($\ddagger_1$). (c) Class 25, coupled ($\ddagger_3$). (d) Class 26, tricorn type ($\ddagger_7$).}\label{fig:metabrot}
\end{figure}

\begin{figure}[ht]
\centering
\begin{tabular}{ccc}
\panel{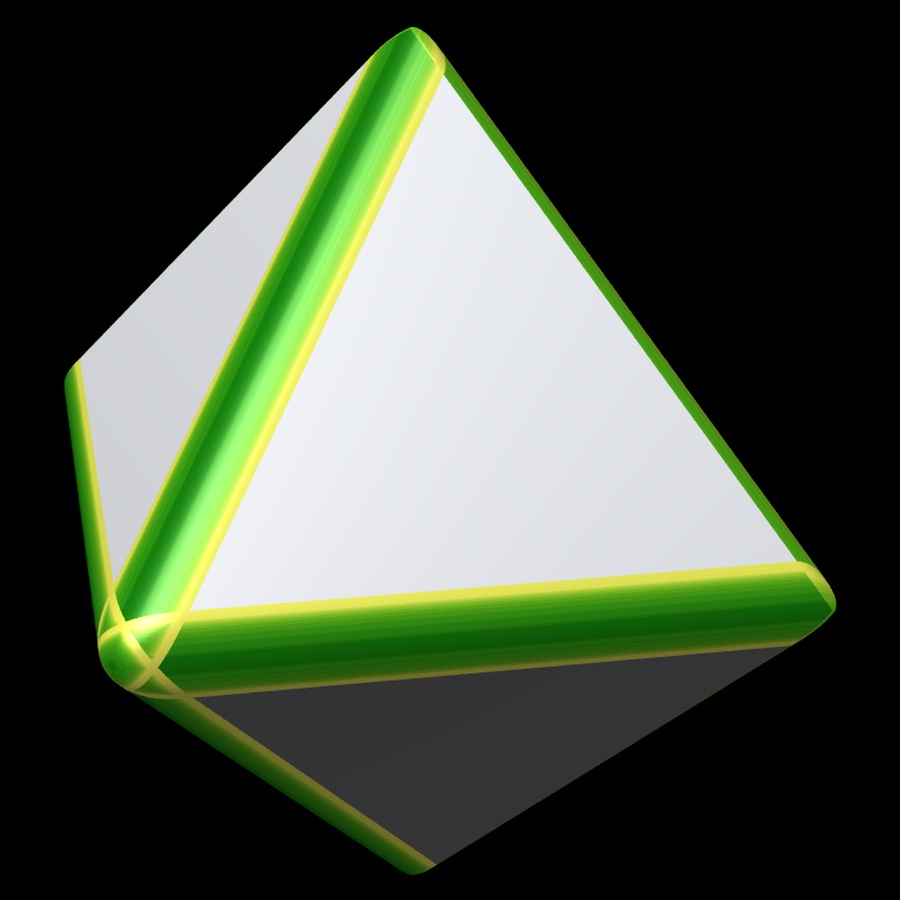} & \panel{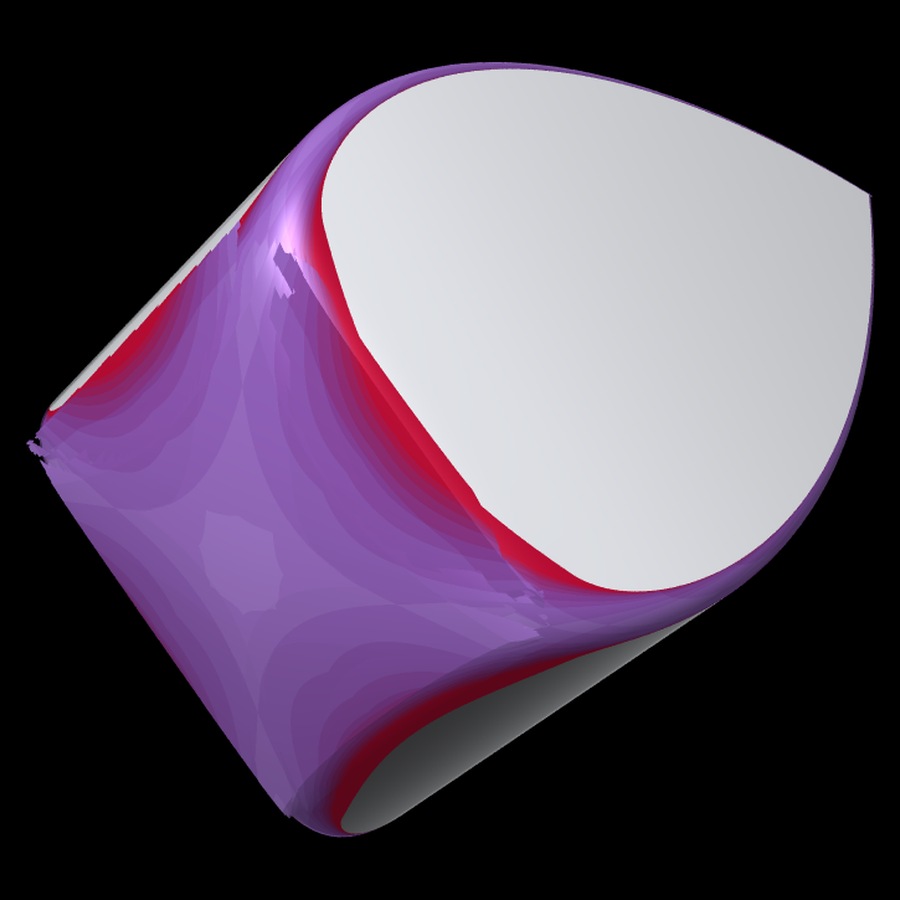} & \panel{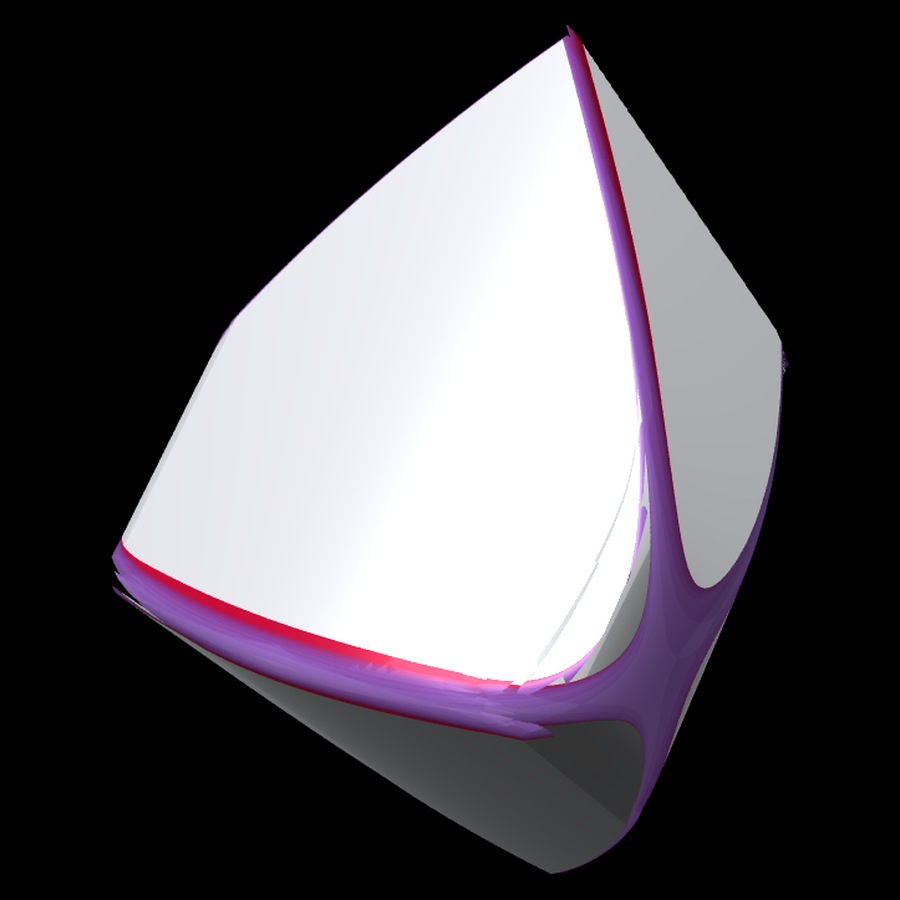}\\
(a) & (b) & (c)
\end{tabular}
\caption{Family $\mathrm{1HH}$, with representative $\mT(1,\jm{1},\jm{2})$. (a) Class 27, Mandelbrot type ($\ddagger_0$): the Airbrot, a regular octahedron \cite{GarantPelletierRochon2009}. (b) Class 28, coupled ($\ddagger_1$). (c) Class 29, coupled ($\ddagger_2$).}\label{fig:airbrot}
\end{figure}

\begin{figure}[ht]
\centering
\begin{tabular}{cc}
\panel{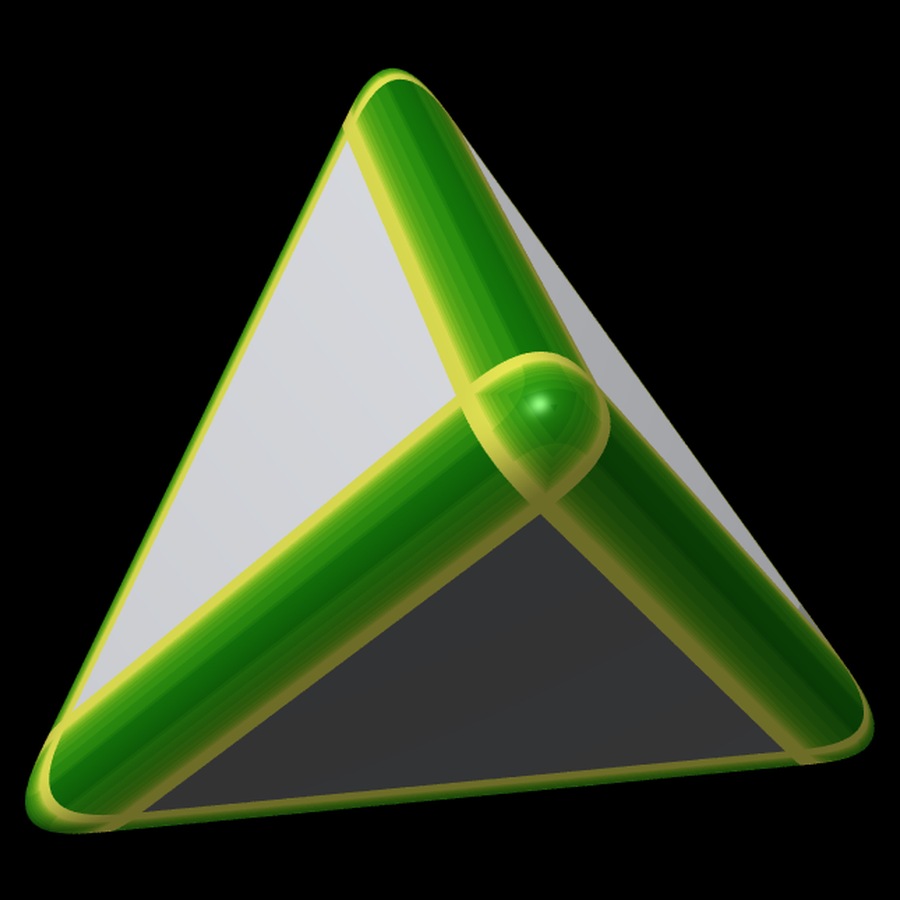} & \panel{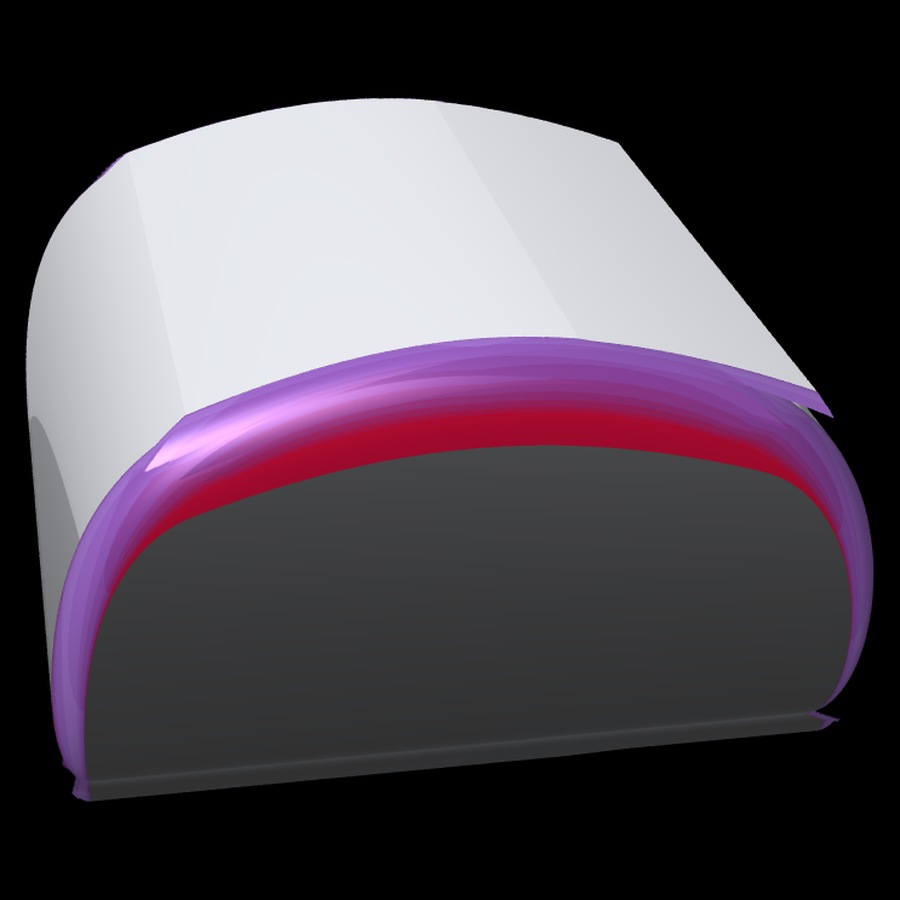}\\
(a) & (b)
\end{tabular}
\caption{Family $\mathrm{HHH}^*$, with representative $\mT(\jm{1},\jm{2},\jm{3})$. (a) Class 30, Mandelbrot type ($\ddagger_0$): the regular tetrahedron of \cite{VallieresRochon2022}. (b) Class 31, coupled ($\ddagger_1$).}\label{fig:firebrot}
\end{figure}

\begin{figure}[ht]
\centering
\renewcommand{\panelq}[1]{\includegraphics[width=0.225\textwidth]{panels/#1.jpg}}
\begin{tabular}{cccc}
\panelq{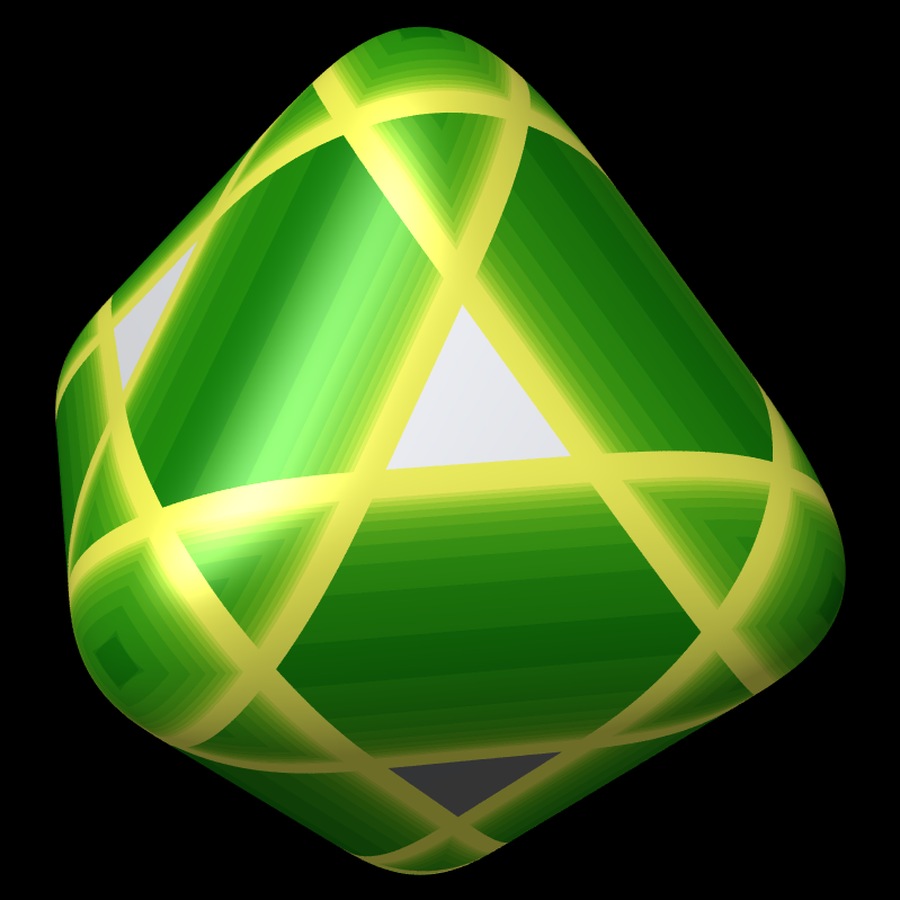} & \panelq{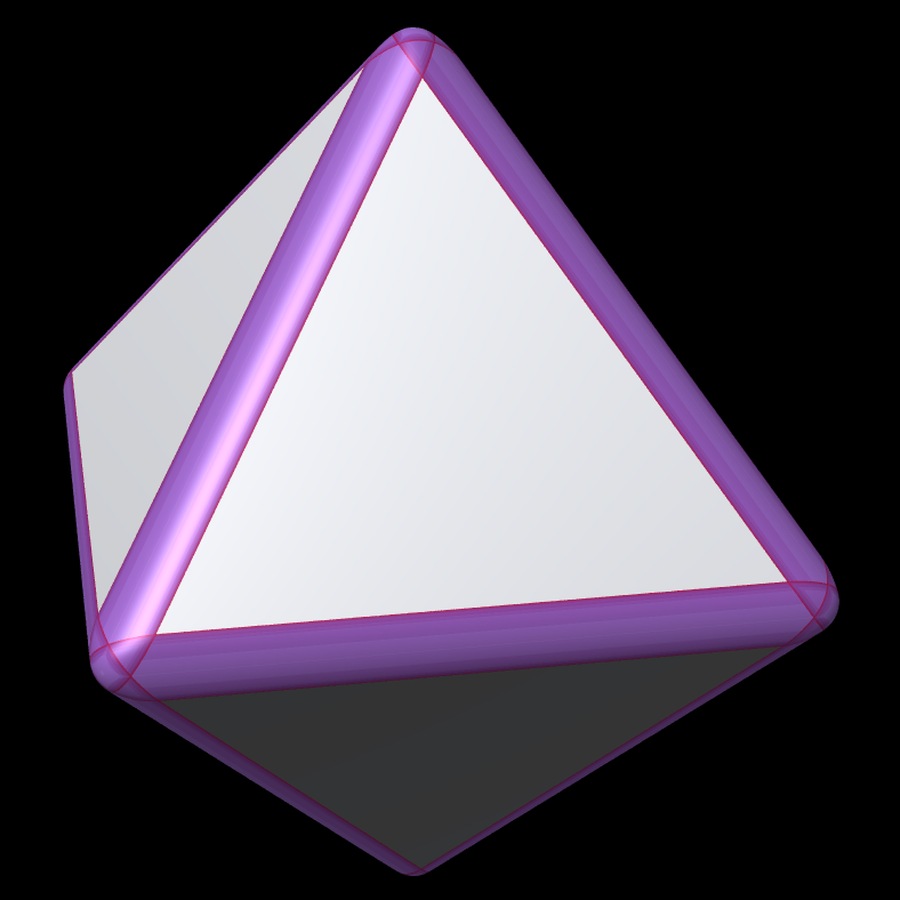} & \panelq{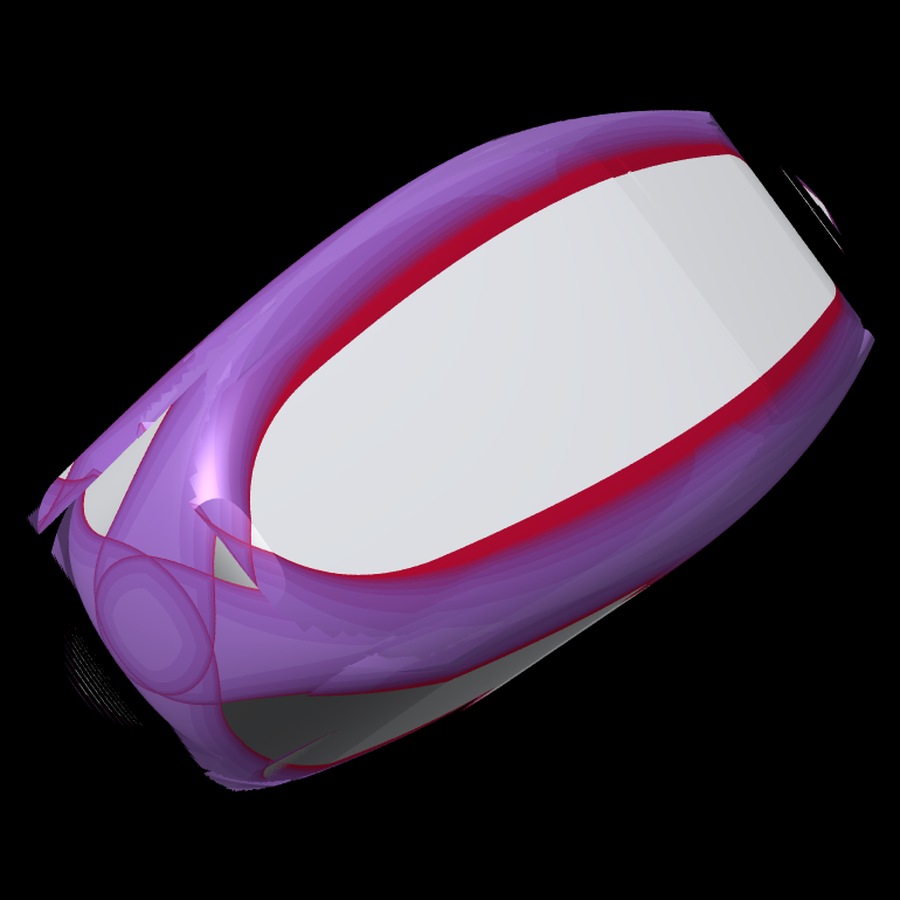} & \panelq{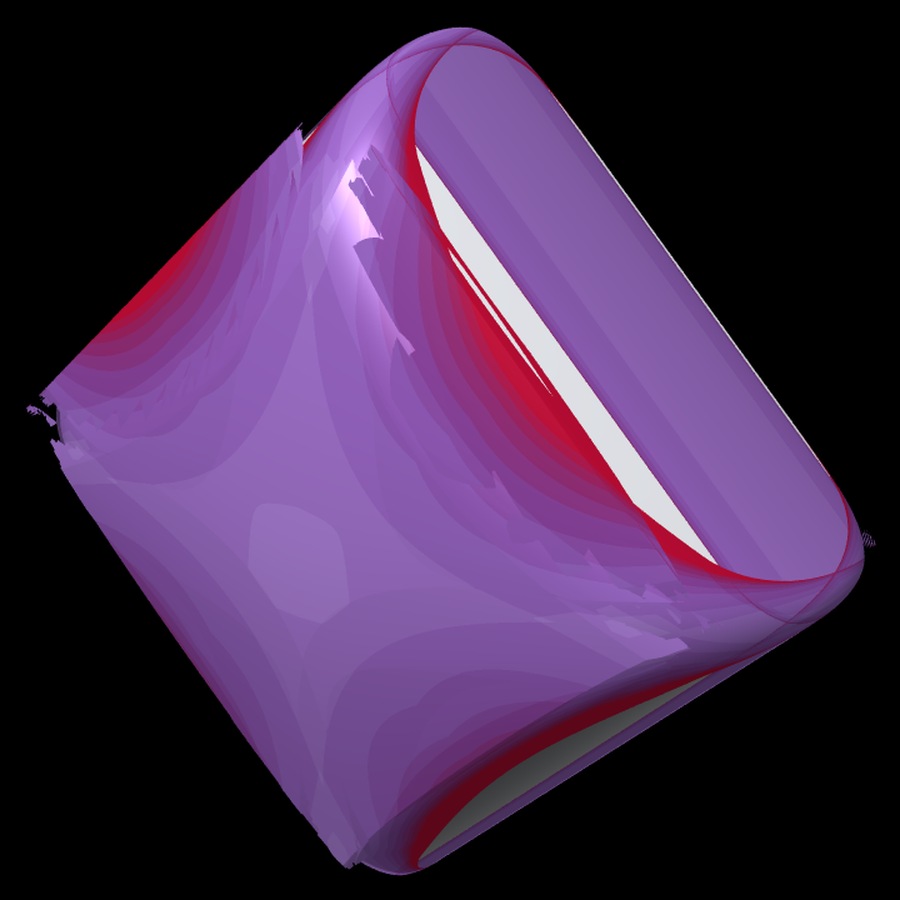}\\
(a) & (b) & (c) & (d)
\end{tabular}
\caption{Family $\mathrm{HHH}$, with representative $\mT(\im{1}\im{2},\im{1}\im{3},\im{1}\im{4})\subseteq\mM\mC(4)$. (a) Class 32, Mandelbrot type ($\ddagger_0$): the regular octahedron of \cite[Lemma~5]{BrouilletteRochon2019}. (b) Class 33, coupled ($\ddagger_1$); see Remark~\ref{rem:isometry}. (c) Class 34, coupled ($\ddagger_2$). (d) Class 35, coupled ($\ddagger_3$).}\label{fig:octobrot}
\end{figure}

\section{Concluding remarks}\label{sec:conclusion}

We studied the Mandelbar sets of $\zeta\mapsto(\zeta^{\ddagger_q})^2+c$ for all multicomplex algebras $\mM\mC(n)$ and all $2^n$ conjugations $\ddagger_q$. In the binary notation of Courchesne and Tremblay, each conjugation acts on the $2^n$ characters of $\mM\mC(n)$ by a translation, and this makes the component dynamics uniform. We showed that the dynamical equivalences are algebra isomorphisms twisted by cube roots of unity compatible with the target conjugation, and that only algebra isomorphisms relate principal 3D slices. This led to a complete invariant: the family of the subspace, together with the numbers of imaginary and of hyperbolic units negated by the conjugation. The resulting counts are given in Theorems~\ref{thm:fixed} and~\ref{thm:all}, and the classes are listed in Tables~\ref{tab:classes} and~\ref{tab:fixed}. In particular, the $28$ tricomplex representatives of \cite{DEO2026b} are pairwise dynamically inequivalent, and exactly four dynamical classes have no tricomplex representative.


\subsection*{Statement of AI use} Claude (Anthropic), in its Opus~5.5 version, was used to develop the proofs and draft the text, and to write the ray-marching program used for the figures. The author reviewed and edited the content as needed and takes full responsibility for the content of the article.

\bibliographystyle{amsplain}
\bibliography{Biblio}

@book{Milnor2006,
  author    = {Milnor, J.},
  title     = {Dynamics in One Complex Variable},
  edition   = {Third},
  series    = {Annals of Mathematics Studies},
  volume    = {160},
  publisher = {Princeton University Press},
  address   = {Princeton, NJ},
  year      = {2006},
}

@article{DouadyHubbard1982,
  author  = {Douady, A. and Hubbard, J. H.},
  title   = {It\'{e}ration des polyn\^{o}mes quadratiques complexes},
  journal = {C. R. Acad. Sci. Paris S\'{e}r. I Math.},
  volume  = {294},
  year    = {1982},
  pages   = {123--126},
}

@article{Crowe1989,
  author  = {Crowe, W. D. and Hasson, R. and Rippon, P. J. and Strain-Clark, P. E. D.},
  title   = {On the structure of the {M}andelbar set},
  journal = {Nonlinearity},
  volume  = {2},
  year    = {1989},
  pages   = {541--553},
}

@article{Nakane1993,
  author  = {Nakane, S.},
  title   = {Connectedness of the tricorn},
  journal = {Ergodic Theory Dynam. Systems},
  volume  = {13},
  year    = {1993},
  pages   = {349--356},
}

@incollection{HubbardSchleicher2014,
  author    = {Hubbard, J. H. and Schleicher, D.},
  title     = {Multicorns are not path connected},
  booktitle = {Frontiers in Complex Dynamics: In Celebration of {J}ohn {M}ilnor's 80th Birthday},
  editor    = {Bonifant, A. and Lyubich, M. and Sutherland, S.},
  publisher = {Princeton University Press},
  address   = {Princeton, NJ},
  year      = {2014},
  pages     = {73--102},
}

@article{NakaneSchleicher2003,
  author  = {Nakane, S. and Schleicher, D.},
  title   = {On multicorns and unicorns. {I}. {A}ntiholomorphic dynamics, hyperbolic components and real cubic polynomials},
  journal = {Internat. J. Bifur. Chaos Appl. Sci. Engrg.},
  volume  = {13},
  year    = {2003},
  pages   = {2825--2844},
}

@article{MNS2017,
  author  = {Mukherjee, S. and Nakane, S. and Schleicher, D.},
  title   = {On multicorns and unicorns {II}: bifurcations in spaces of antiholomorphic polynomials},
  journal = {Ergodic Theory Dynam. Systems},
  volume  = {37},
  year    = {2017},
  pages   = {859--899},
}

@article{Segre1892,
  author  = {Segre, C.},
  title   = {Le rappresentazioni reali delle forme complesse e gli enti iperalgebrici},
  journal = {Math. Ann.},
  volume  = {40},
  year    = {1892},
  pages   = {413--467},
}

@book{Price1991,
  author    = {Price, G. B.},
  title     = {An Introduction to Multicomplex Spaces and Functions},
  series    = {Monographs and Textbooks in Pure and Applied Mathematics},
  volume    = {140},
  publisher = {Marcel Dekker, Inc.},
  address   = {New York},
  year      = {1991},
}

@article{Rochon2000,
  author  = {Rochon, D.},
  title   = {A generalized {M}andelbrot set for bicomplex numbers},
  journal = {Fractals},
  volume  = {8},
  year    = {2000},
  pages   = {355--368},
}

@article{Rochon2003,
  author  = {Rochon, D.},
  title   = {On a generalized {F}atou--{J}ulia theorem},
  journal = {Fractals},
  volume  = {11},
  year    = {2003},
  pages   = {213--219},
}

@article{GarantPelletierRochon2009,
  author  = {Garant-Pelletier, V. and Rochon, D.},
  title   = {On a generalized {F}atou--{J}ulia theorem in multicomplex spaces},
  journal = {Fractals},
  volume  = {17},
  year    = {2009},
  pages   = {241--255},
}

@article{PariseRochon2015,
  author  = {Paris\'{e}, P.-O. and Rochon, D.},
  title   = {A study of dynamics of the tricomplex polynomial $\eta^p+c$},
  journal = {Nonlinear Dynam.},
  volume  = {82},
  year    = {2015},
  pages   = {157--171},
}

@article{PRR2017,
  author  = {Paris\'{e}, P.-O. and Ransford, T. and Rochon, D.},
  title   = {Tricomplex dynamical systems generated by polynomials of even degree},
  journal = {Chaotic Model. Simul.},
  volume  = {1},
  year    = {2017},
  pages   = {37--48},
}

@article{PariseRochon2017,
  author  = {Paris\'{e}, P.-O. and Rochon, D.},
  title   = {Tricomplex dynamical systems generated by polynomials of odd degree},
  journal = {Fractals},
  volume  = {25},
  year    = {2017},
  pages   = {1750026},
}

@article{MartineauRochon2005,
  author  = {Martineau, \'{E}. and Rochon, D.},
  title   = {On a bicomplex distance estimation for the {T}etrabrot},
  journal = {Internat. J. Bifur. Chaos Appl. Sci. Engrg.},
  volume  = {15},
  year    = {2005},
  pages   = {3039--3050},
}

@article{BPR2019,
  author  = {Brouillette, G. and Paris\'{e}, P.-O. and Rochon, D.},
  title   = {Tricomplex distance estimation for filled-in {J}ulia sets and multibrot sets},
  journal = {Internat. J. Bifur. Chaos Appl. Sci. Engrg.},
  volume  = {29},
  year    = {2019},
  pages   = {1950085},
}

@article{BrouilletteRochon2019,
  author  = {Brouillette, G. and Rochon, D.},
  title   = {Characterization of the principal {3D} slices related to the multicomplex {M}andelbrot set},
  journal = {Adv. Appl. Clifford Algebr.},
  volume  = {29},
  year    = {2019},
  pages   = {Paper No. 39},
}

@article{VallieresRochon2022,
  author  = {Valli\`{e}res, A. and Rochon, D.},
  title   = {Relationship between the {M}andelbrot algorithm and the {P}latonic solids},
  journal = {Mathematics},
  volume  = {10},
  year    = {2022},
  pages   = {482},
}

@article{CharlesParise2026,
  author  = {Charles, Q. and Paris\'{e}, P.-O.},
  title   = {Classification of principle {3D} slices of filled-in {J}ulia sets in multicomplex spaces},
  journal = {Aequationes Math.},
  volume  = {100},
  year    = {2026},
  pages   = {Paper No. 19},
}

@misc{DPV2022,
  author       = {Doyon, N. and Paris\'{e}, P.-O. and Verreault, W.},
  title        = {Classes of holomorphic multicomplex-valued functions generated by elliptic-admissible involutions},
  howpublished = {arXiv:2211.13875},
  year         = {2022},
}

@misc{Parise2022,
  author       = {Paris\'{e}, P.-O.},
  title        = {Involutions of bicomplex numbers},
  howpublished = {arXiv:2207.06636},
  year         = {2022},
}

@misc{Parise2026,
  author       = {Paris\'{e}, P.-O. and Rochon, D.},
  title        = {A generalized {M}andelbar set for bicomplex numbers},
  howpublished = {Preprint},
  year         = {2026},
}

@article{RochonTremblay2004,
  author  = {Rochon, D. and Tremblay, S.},
  title   = {Bicomplex quantum mechanics. {I}. {T}he generalized {S}chr\"{o}dinger equation},
  journal = {Adv. Appl. Clifford Algebr.},
  volume  = {14},
  year    = {2004},
  pages   = {231--248},
}

@article{CourchesneTremblay2025,
  author  = {Courchesne, D. and Tremblay, S.},
  title   = {Multicomplex ideals, modules and {H}ilbert spaces},
  journal = {Adv. Appl. Clifford Algebr.},
  volume  = {35},
  year    = {2025},
  pages   = {Paper No. 9},
}

@misc{CourchesneTremblay2025b,
  author       = {Courchesne, D. and Tremblay, S.},
  title        = {Binary representation in multicomplex and {C}lifford algebras},
  howpublished = {arXiv:2509.23369},
  year         = {2025},
}

@article{DEO2026a,
  author  = {Demir, \.{I}. and Ersoy, S. and \"{O}zt\"{u}rk, M.},
  title   = {Bicomplex {M}andelbar dynamics associated with three conjugations},
  journal = {Mathematics},
  volume  = {14},
  year    = {2026},
  pages   = {3209},
}

@article{DEO2026b,
  author  = {Demir, \.{I}. and Ersoy, S. and \"{O}zt\"{u}rk, M.},
  title   = {Tricomplex {M}andelbar fractal sets under seven conjugations},
  journal = {Fractal Fract.},
  volume  = {10},
  year    = {2026},
  pages   = {823},
}

@article{DancaRomeraPastor2009,
  author  = {Danca, M.-F. and Romera, M. and Pastor, G.},
  title   = {Alternated {J}ulia sets and connectivity properties},
  journal = {Internat. J. Bifur. Chaos Appl. Sci. Engrg.},
  volume  = {19},
  year    = {2009},
  pages   = {2123--2129},
}

@article{SunYin2007,
  author  = {Sun, Y. and Yin, Y.},
  title   = {The connectedness locus of a family of real biquadratic polynomials},
  journal = {Internat. J. Bifur. Chaos Appl. Sci. Engrg.},
  volume  = {17},
  year    = {2007},
  pages   = {4219--4222},
}

@article{HartSandinKauffman1989,
  author  = {Hart, J. C. and Sandin, D. J. and Kauffman, L. H.},
  title   = {Ray tracing deterministic {3-D} fractals},
  journal = {Comput. Graph.},
  volume  = {23},
  year    = {1989},
  pages   = {289--296},
}

\end{document}